\documentclass[11pt]{article}
\usepackage{graphicx, comment}
\usepackage{amsmath}\usepackage{mathrsfs,amsfonts}
\usepackage{amsmath,amssymb,amsfonts}
\usepackage{amssymb}
\usepackage{amsthm}
\usepackage{cases}
 
\IfFileExists{bbm.sty}{\usepackage{bbm}\def\1{{\mathbbm 1}}}{\def\1{{\mathbf 1}}}

\newtheorem{theorem}{Theorem}[section]
\newtheorem{lemma}[theorem]{Lemma}
\newtheorem{prop}[theorem]{Proposition}
\newtheorem{corollary}[theorem]{Corollary}
\theoremstyle{definition}
\newtheorem{remark}[theorem]{Remark}
\newtheorem{definition}[theorem]{Definition}

\newtheorem{hypothesis}[theorem]{Hypothesis}

\numberwithin{equation}{section}

\def\al{{\alpha}}\def\be{{\beta}}\def\de{{\delta}}\def\De{{\Delta}}
\def\ka{{\kappa}}
\def\ga{{\gamma}}\def\la{{\lambda}}\def\La{{\Lambda}}\def\om{{\omega}}
\def\si{{\sigma}}\def\th{{\theta}}\def\ze{{\zeta}}\def\va{{\varepsilon}}

\def\Om{{\Omega}}
\def\<{\langle}
\def\>{\rangle}

\def\EE{\mathbb E}

\def\PP{\mathbb P}

\def\RR{\mathbb R}
\def\SS{\mathbb S}

\def\wt{\widetilde}
\def\wh{\widehat}

\def\sA{{\mathcal A}}
\def\sB{{\mathcal B}}
\def\sF{{\mathcal F}}
\def\sG{{\mathcal G}}
\def\sI{{\mathcal I}}
\def\sJ{{\mathcal J}}
\def\sM{{\mathcal M}}
\def\sP{{\mathcal P}}
\def\sR{{\mathcal R}}
\def\sH{{\mathcal H}}
\def\sS{{\mathcal S}}
\def\sT{{\mathcal T}}
\def\sU{{\mathcal U}}
\def\tr{\operatorname{tr}}
 
\def\tp{{\scriptscriptstyle\top}}
\def\norm#1{\|#1\|_\infty}

\begin{document}
\title{Stochastic maximum principle for multi-dimensional sub-diffusions with general subordinators}
\author{Shuaiqi Zhang \quad \hbox{and} \quad Zhen-Qing Chen}
\date{December 26, 2026}
\maketitle

\begin{abstract}
We study optimal stochastic control problems for systems in $\RR^n$ driven by an anomalous
sub-diffusion $B_{L_t}$, where $B$ is a Brownian motion on $\RR^d$ and $L$ is the inverse of an
independent subordinator with drift $\ka \ge 0$ that is not a compound Poisson process. The drift
of the state equation and the running cost may contain a part with respect to $dt$ and a part with
respect to $dL_t$. The case $\ka =0$, in which $dL_t$ is singular with respect to the Lebesgue
measure, and the case $\ka >0$ are treated in a unified way.
We establish the existence and uniqueness of solutions in weighted spaces for backward
stochastic differential equations driven by $B_{L_t}$. Stochastic maximum principles are then
derived by the spike variation and by the convex variation methods. Each of them consists of two conditions. The
first one holds $\PP \times dt$-almost everywhere on the set where the undershoot process (also called the
age process) of the sub-diffusion is positive. It does not involve the second-order adjoint process, even if
the control domain is not convex and the diffusion coefficient contains the control variable. The second one
holds $\PP \times dL_t$-almost everywhere. When $\ka =0$, the two conditions decouple. Together they are
equivalent to a single condition with respect to the measure $\PP \times d(t+L_t)$. Sufficient conditions for
optimality are also given. To illustrate the main results of this paper, three examples are solved explicitly:
a linear quadratic problem, the problem of reaching a target wealth in a market with a sub-diffusive stock
price, and a problem in which the control is the volatility of the state process. In the last example, the
optimal control depends on the undershoot process.

\bigskip

\noindent {\bf Keywords}: Sub-diffusion, inverse subordinator, undershoot process, stochastic
maximum principle, backward stochastic differential equation, martingale representation theorem

\medskip

\noindent{\bf AMS 2020 Subject Classification:} Primary: 93E20, 60H10; Secondary: 49K45, 60K50, 60G44

\end{abstract}

\section{Introduction}\label{S:1}

Sub-diffusions are a class of random processes describing particle motion that is slower than
Brownian motion, often due to particle sticking or trapping. Prototypes of anomalous
sub-diffusions are Brownian motions time-changed by the inverse of subordinators that are
independent of the Brownian motions. They are continuous martingales, but they notably lack the
Markov property. Anomalous sub-diffusions have been widely used to model natural systems, ranging
from transport processes in porous media and in systems with memory to financial markets with
periods of low trading activity.

The two main approaches to stochastic optimal control are the dynamic programming principle (DPP) and
the stochastic maximum principle; see \cite{YZ}. The latter extends the maximum principle of
Pontryagin and his collaborators \cite{Pon} for deterministic systems, and its study began with Kushner
\cite{Ku1,Ku2}. Bismut \cite{Bi1,Bi2} introduced linear backward stochastic differential equations (BSDEs)
as the adjoint equations. Further important contributions were made by Bensoussan \cite{Ben} and
Haussmann \cite{Hau}. For systems driven by Brownian motion with a general control domain and a diffusion
coefficient that contains the control variable, the stochastic maximum principle was established by Peng
\cite{Peng} by means of first-order and second-order adjoint equations. The general theory of nonlinear
BSDEs was initiated by Pardoux and Peng \cite{PP}. Sufficient conditions for optimality were obtained by
Zhou \cite{Zhou}. Necessary conditions for systems with jumps were established in \cite{TL}, and
sufficient conditions in \cite{FOS}.
For systems driven by an anomalous sub-diffusion $B_{L_t}$, where $B$ is a Brownian motion and $L$ is the
inverse of a subordinator $S$ that is independent of $B$, the stochastic maximum principle was established
in \cite{ZC} when the state process and the Brownian motion are one-dimensional and the subordinator $S$
has a positive drift $\ka$. The positive drift yields $dL_t\le \ka^{-1}dt$, and this bound is used in an
essential way in \cite{ZC}. The case of a subordinator without drift was left open in
\cite[Remark 2.3(iv)]{ZC}; in that case the random measure $dL_t$ is singular with respect to the Lebesgue
measure. The analysis in \cite{ZC} relies on a martingale representation theorem for sub-diffusions,
\cite[Theorem 4.1]{ZC}, which was corrected in \cite{ZCM}. The corrected theorem holds on a filtration
that contains the full information of the inverse subordinator at the initial time. The DPP and the
associated Hamilton--Jacobi--Bellman (HJB) equation were studied recently in \cite{ZCH} for every
subordinator that is not a compound Poisson process. We refer to \cite[Remark 1.1]{ZC} for a discussion of
related work on control problems for time-changed systems.

The purpose of this paper is to establish the stochastic maximum principle in the same general framework
as that of \cite{ZCH} for the DPP and the HJB equation. We allow any subordinator $S$ with drift
$\ka \ge 0$ that is not a compound Poisson process, the state process takes values in $\RR^n$, the driving
Brownian motion takes values in $\RR^d$, and the control takes values in a subset of $\RR^m$.
Compound Poisson processes are excluded, because this case can be treated more easily, piece by
piece. Indeed, when $S$ is a compound Poisson process, $t\mapsto L_t$ is a step function and $B_{L_t}$ is a
continuous-time random walk that moves only at the renewal times, that is, at the positive values taken by
$S$. There are only finitely many renewal times in each bounded time interval, and the state equation is an
ordinary differential equation between two consecutive ones.

The martingale representation theorem of \cite{ZCM} plays an important role in our approach.
To describe our results, we
first set up some notation.

\medskip

Suppose that $B$ is a standard Brownian motion on $\RR^d$ and $S$ is a subordinator with $S_0=0$
that is independent of $B$ and is not a compound Poisson process. Thus $S$ either has a positive
drift or has an infinite L\'evy measure or both, and so $t\mapsto S_t$ is strictly increasing. The
inverse $L=\{L_t;t\ge 0\}$ of $S$ is defined by $L_t:=\inf \{r\ge 0:S_r>t\}$. It is continuous in
$t$. Let $0\le a<T$ be constants, and denote by $\{\sF^{a,\prime}_t\}_{t\in [0,T]}$ the natural augmented
filtration generated by the sub-diffusion $\{B_{L_{(t-a)^+}};t\in [0,T]\}$.
For an
$\{\sF^{a,\prime}_t\}$-progressively measurable control $u$ taking values in a set $U\subset \RR^m$,
consider the state process $x^u$ determined by
\begin{equation}\label{e:state0}
dx^u(t)=b_1(t,x^u(t),u_t)\,dt+b_2(t,x^u(t),u_t)\,dL_{(t-a)^+}
+\si (t,x^u(t),u_t)\,dB_{L_{(t-a)^+}}
\end{equation}
with $x^u(0)=x_0\in \RR^n$, and the cost functional
\begin{equation}\label{e:cost0}
J(u)=\EE \left[\int_0^T f_1(t,x^u(t),u_t)\,dt+\int_0^Tf_2(t,x^u(t),u_t)\,dL_{(t-a)^+}
+h(x^u(T))\right].
\end{equation}
Here and in the sequel, the subscript $1$ indicates the coefficients that are integrated with respect to
$dt$, and the subscript $2$ those that are integrated with respect to $dL_{(t-a)^+}$. A typical example is
the wealth of an investor in the sub-diffusive Black--Scholes model of \cite{ZCB}. In that model, interest
accrues with respect to $dt$, while the excess return of the stock accrues with respect to
$dL_{(t-a)^+}$. When $\ka =0$, the measure $dL_{(t-a)^+}$ is singular with respect to $dt$. The constant $a$
is the initial wake-up time, that is, the time remaining at time $0$ until the sub-diffusion starts to
move. As explained in \cite{ZCH}, the stochastic differential equation \eqref{e:state0} has two clocks. One
is the physical clock $dt$. The other one is the operational clock $dL_{(t-a)^+}$, which is the quadratic
variation of each coordinate of the sub-diffusion. The operational clock stops on the time intervals on which
$t\mapsto L_{(t-a)^+}$ is constant; we say that the sub-diffusion is inactive on these intervals and active at all other times.

The relation between these two clocks plays a central role in this paper. Denote by $C_t$
the length of time for which the sub-diffusion has been inactive at time $t$. We call
$C=\{C_t;t\in [0,T]\}$ the undershoot process of the sub-diffusion. Unlike the
overshoot process used in \cite{ZC}, the undershoot process is adapted to
$\{\sF^{a,\prime}_t\}$. We show in Lemma \ref{L:Gamma} that $C$ is a predictable process and that, for every sample
path, the measure $dL_{(t-a)^+}$ is concentrated on the set of times $t$ with $C_t=0$. Moreover,
\begin{equation}\label{e:key0}
\1_{\{C_t=0\}}\,dt=\ka \,dL_{(t-a)^+} \qquad \hbox{on } [0,T].
\end{equation}
Consequently, the values of a control at the times $t$ with $C_t>0$ affect only the coefficients $b_1$ and
$f_1$. Its values at the times $t$ with $C_t=0$ affect $b_2$, $\si$ and $f_2$ and, through the factor $\ka$,
also $b_1$ and $f_1$. This explains the mixed deterministic and stochastic features of the control problem
observed in \cite{ZC}.

Our first main result concerns BSDEs driven by the
sub-diffusion whose generators consist of a part with respect to $dt$ and a part with respect to
$dL_{(t-a)^+}$. We show in Theorem \ref{T:BSDE} that such a BSDE has a unique solution in a
space with the random weight $\exp \big(\be (t+L_{(t-a)^+})\big)$. This weight replaces the bound
$dL_t\le \ka^{-1}dt$, which is not available when $\ka =0$. As a consequence, the first-order adjoint equation \eqref{e:adj1} and the
second-order adjoint equation \eqref{e:adj2} have unique solutions $(p,q)$ and $(P,Q)$.

Our second main result is the stochastic maximum principle. Define the Hamiltonians
\begin{align*}
H(t,x,u,p)&:=\<p,b_1(t,x,u)\>-f_1(t,x,u), \\
G(t,x,u,p,q)&\,:=\<p,b_2(t,x,u)\>-f_2(t,x,u)+\tr \big(q^\tp \si (t,x,u)\big).
\end{align*}
Suppose that $\bar u$ is an optimal control with state process $\bar x$. For $u\in U$, define
\begin{align*}
\De_uH(t,p)&:=H\big(t,\bar x(t),u,p\big)-H\big(t,\bar x(t),\bar u_t,p\big), \\
\De_uG(t,p,q)&\,:=G\big(t,\bar x(t),u,p,q\big)-G\big(t,\bar x(t),\bar u_t,p,q\big), \\
\De_u\si (t)&:=\si \big(t,\bar x(t),u\big)-\si \big(t,\bar x(t),\bar u_t\big).
\end{align*}
Here $u$ is a deterministic element of $U$ that does not depend on $(t,\om )$. We show in
Theorem \ref{T:SMP} that
\begin{equation}\label{e:smp0a}
\De_uH(t,\wt p_1(t))\le 0 \qquad \hbox{for every } u\in U
\end{equation}
$\PP \times dt$-almost everywhere on $\{C_t>0\}$, and that
\begin{equation}\label{e:smp0b}
\ka \,\De_uH(t,\wt p_2(t))+\De_uG(t,\wt p_2(t),\wt q_t)
+\frac12\tr \big(\De_u\si (t)^\tp \wt P_t\,\De_u\si (t)\big)\le 0 \quad \hbox{for every } u\in U
\end{equation}
$\PP \times dL_{(t-a)^+}$-almost everywhere. Here $\wt p_1$, $\wt p_2$, $\wt q$ and $\wt P$ are projections of the adjoint processes onto
the filtration $\{\sF^{a,\prime}_t\}$; see Definition \ref{D:proj}. Condition \eqref{e:smp0a} is a maximum
condition of Pontryagin type that involves only the first-order adjoint process, although the
control domain $U$ need not be convex and $\si$ may depend on the control. When $\ka =0$,
condition \eqref{e:smp0a} holds $\PP \times dt$-almost everywhere on
$[0,T]\times \Om$, because the set $\{C_t=0\}$ is then a null set by \eqref{e:key0}. The term with $H$ in \eqref{e:smp0b} vanishes, so
that the two conditions decouple. When $U$ is convex, the corresponding first-order
conditions are given in Theorem \ref{T:convex}. We show in Corollary \ref{C:single} that the two
conditions \eqref{e:smp0a} and \eqref{e:smp0b} are equivalent to a single condition with respect
to the measure $\PP \times d\big(t+L_{(t-a)^+}\big)$. Sufficient conditions for optimality are given in Theorem \ref{T:suff} and in Corollary
\ref{C:suff}. A second-order expansion of the cost functional for convex control domains is given in
Appendix \ref{S:A}.

Three examples are solved explicitly in Section \ref{S:7}. The first one is a linear quadratic
problem. In the second one, an investor in a market with a sub-diffusive stock price minimizes the mean square
distance of the terminal wealth to a target. There the adjoint processes are in general not adapted to $\{\sF^{a,\prime}_t\}$, which
illustrates the role of the projections in \eqref{e:smp0b}. In the third one, the control is the volatility
of the state process, and there is a running cost for reducing the volatility. The optimal control takes one value while the sub-diffusion is
inactive and another value while the sub-diffusion is active. It is a function of the undershoot process, and
both conditions \eqref{e:smp0a} and \eqref{e:smp0b} are needed to determine it.

\begin{remark}\label{R:intro} \rm
\begin{enumerate}
\item[(i)] This paper extends our earlier work \cite{ZC} in four respects. First, the drift $\ka$ is allowed to be
zero. Second, the state equation and the running cost are allowed to have $dL_{(t-a)^+}$ terms. Third, the
optimality conditions are stated in terms of projections of the adjoint processes, which come from the
martingale representation theorem of \cite{ZCM}. Fourth, the state, the noise and the control are
multi-dimensional; this extension is indicated without proof in \cite[Section 1]{ZC}. See Remark
\ref{R:SMP}(iii) for a comparison with \cite{ZC} when $\ka >0$.

\item[(ii)] The adjoint processes are adapted to the enlarged filtration of \cite{ZCM}, while the
admissible controls are adapted to the smaller filtration $\{\sF^{a,\prime}_t\}$ generated by the
sub-diffusion. This is the reason why the optimality conditions are stated in terms of
projections of the adjoint processes onto $\{\sF^{a,\prime}_t\}$; see \cite[Section 3]{ZCM}.

\item[(iii)] The two conditions \eqref{e:smp0a} and \eqref{e:smp0b} are consistent with the HJB equation in
\cite{ZCH}, which consists of a first-order equation that holds while the sub-diffusion is inactive and a
second-order equation that holds while the sub-diffusion is active; see Remark \ref{R:single}.
\end{enumerate}
\end{remark}

The rest of the paper is organized as follows. In Section \ref{S:2}, we present the setting,
recall the martingale representation theorem, study the undershoot process and establish a moment
estimate. Section \ref{S:3} is devoted to BSDEs. The control
problem and the adjoint equations are formulated in Section \ref{S:4}. Necessary conditions for
optimality are established in Section \ref{S:5}, and sufficient conditions in Section \ref{S:6}.
Section \ref{S:7} contains the examples, and Appendix \ref{S:A} contains the second-order expansion.

\section{Preliminaries}\label{S:2}

\subsection{Setting and filtrations}\label{S:2.1}

Throughout this paper, $d$, $n$, $m$ and $N$ are positive integers, and vectors are column
vectors. For a vector or a matrix $y$, we denote by $|y|$ its Euclidean norm, which is the
Frobenius norm when $y$ is a matrix. The inner product of $\RR^k$ is denoted by
$\<\cdot ,\cdot \>$, the trace of a matrix $M$ by $\tr (M)$, and the transpose of a vector or a matrix $y$ by $y^\tp$. The
space of symmetric $n\times n$ matrices is denoted by $\SS^n$. For a process $Y=\{Y_t;t\in [0,T]\}$
taking values in a Euclidean space, we write $\norm{Y}:=\sup_{t\in [0,T]}|Y_t|$. The minimum of two real
numbers $r$ and $s$ is denoted by $r\wedge s$, and $r^+:=\max \{r,0\}$. The indicator function
of a set $D$ is denoted by $\1_D$, and for $r\in \RR$ and $D\subset \RR$ we write
$r+D:=\{r+x:x\in D\}$. By the natural augmented filtration generated by a process $Y$ on a
complete probability space, we mean the smallest right continuous filtration to which $Y$ is
adapted and whose $\si$-fields contain all the null sets. For $\si$-fields $\sG$ and $\sG'$, $\sG \vee \sG'$ denotes the
$\si$-field generated by $\sG \cup \sG'$.

Let $(\Om_1,\sA_1,\PP_1)$ be a complete probability space on which a standard Brownian motion
$B$ on $\RR^d$ starting from the origin is defined, and $(\Om_2,\sA_2,\PP_2)$ a complete
probability space on which a subordinator $S$ with $S_0=0$ is defined; that is, $S$ is a L\'evy
process with non-decreasing sample paths. Denote by $\ka \ge 0$ the drift of $S$ and by $\nu$ its
L\'evy measure, which is a measure on $(0,\infty )$ with
$\int_{(0,\infty )}(1\wedge z)\,\nu (dz)<\infty$, so that for $\la >0$ and $r\ge 0$,
\begin{equation}\label{e:Laplace}
\EE^{\PP_2}\big[e^{-\la S_r}\big]=e^{-r\Phi (\la )} \quad \hbox{with} \quad
\Phi (\la ):=\ka \la +\int_{(0,\infty )}(1-e^{-\la z})\,\nu (dz) .
\end{equation}
We assume throughout this paper that $S$ is not a compound Poisson process; that is,
\begin{equation}\label{e:notCP}
\hbox{either} \quad \ka >0 \quad \hbox{or} \quad \nu \big((0,\infty )\big)=\infty .
\end{equation}
Let $\Om :=\Om_1\times \Om_2$ be the product space, equipped with the completion $\sA$ of the
product $\si$-field $\sA_1\otimes \sA_2$ and the product probability measure
$\PP :=\PP_1\times \PP_2$. For $\om =(\om_1,\om_2)\in \Om$, we write $B(\om ):=B(\om_1)$ and
$S(\om ):=S(\om_2)$. Then $B$ and $S$ are independent under $\PP$.

It is well known (see, for example, \cite[Section 1]{Ber}) that, under condition \eqref{e:notCP}, for
$\PP_2$-almost every $\om_2\in \Om_2$, the sample path $r\mapsto S_r(\om_2)$ is right continuous
with left limits and strictly increasing, $\lim_{r\to \infty}S_r(\om_2)=\infty$, and
\begin{equation}\label{e:LevyIto}
S_r=\ka r+\sum_{0<v\le r}(S_v-S_{v-}) \qquad \hbox{for every } r\ge 0.
\end{equation}
Here $S_{v-}$ denotes the left limit of $S$ at $v>0$. By removing a $\PP_2$-null set from
$\Om_2$ if necessary, we may and do assume that these properties hold for every
$\om_2\in \Om_2$. The inverse $L=\{L_t;t\ge 0\}$ of the subordinator $S$ is defined by
\begin{equation}\label{e:L}
L_t:=\inf \{r\ge 0:S_r>t\} \qquad \hbox{for } t\ge 0.
\end{equation}
Since $S$ is strictly increasing and unbounded, for every $\om \in \Om$ the function
$t\mapsto L_t(\om )$ is finite, continuous and non-decreasing with $L_0(\om )=0$.

Let $0\le a<T$ be two constants that are fixed throughout this paper. For $t\in [0,T]$, define
\begin{equation}\label{e:AXV}
X_t:=(X^1_t,\dots ,X^d_t):=B_{L_{(t-a)^+}} \qquad \hbox{and} \qquad A_t:=t+L_{(t-a)^+} .
\end{equation}
The process $X$ is the sub-diffusion that drives the state equation \eqref{e:state0}. The
processes $t\mapsto L_{(t-a)^+}$ and $A$ are continuous and non-decreasing. We regard $dt$, $dL_{(t-a)^+}$ and $dA_t$ as
random measures on $[0,T]$; clearly, $dA_t=dt+dL_{(t-a)^+}$. As in \cite{ZCH}, we call $dt$ the physical
clock and $dL_{(t-a)^+}$ the operational clock, and we say that the sub-diffusion $X$ is inactive on the
time intervals on which $t\mapsto L_{(t-a)^+}$ is constant. The process $A$ will be used as a
weight in our estimates.

We use the filtrations of \cite{ZCM}. Denote by $\{\sG^B_t\}_{t\ge 0}$ and
$\{\sG^L_t\}_{t\ge 0}$ the natural augmented filtrations on $\Om$ generated by the Brownian
motion $B$ and by the inverse subordinator $L$, respectively. Let
$\wt \sG^B_t:=\sG^B_t\vee \sG^L_{T-a}$ for $t\ge 0$. Since $B$ and $L$ are independent, $B$ is a
Brownian motion with respect to the filtration $\{\wt \sG^B_t\}_{t\ge 0}$. For each
$t\in [0,T]$, the random variable $L_{(t-a)^+}$ is $\sG^L_{T-a}$-measurable and hence is a stopping time
with respect to $\{\wt \sG^B_s\}_{s\ge 0}$. Define
\begin{equation}\label{e:filtration}
\wt \sF^a_t:=\wt \sG^B_{L_{(t-a)^+}} \qquad \hbox{for } t\in [0,T],
\end{equation}
where $\wt \sG^B_{L_{(t-a)^+}}$ is the $\si$-field of events prior to the stopping time $L_{(t-a)^+}$; that is,
the collection of all events $E$ in $\bigvee_{s\ge 0}\wt \sG^B_s$ such that
$E\cap \{L_{(t-a)^+}\le r\}\in \wt \sG^B_r$ for every $r\ge 0$. Denote by
$\{\sF^{a,\prime}_t\}_{t\in [0,T]}$ the natural augmented filtration generated by the sub-diffusion $X$. This is the notation of \cite{ZCM}. Both filtrations are right continuous, and $\sF^{a,\prime}_t\subset \wt \sF^a_t$ for every $t\in [0,T]$; see
\cite[Sections 1 and 2]{ZCM}. Enlarging $\wt \sF^a_0$ by the $\PP$-null sets in $\sA$ does not
affect the results of \cite{ZCM} that are used in this paper. Thus we may and do assume that the
filtration $\{\wt \sF^a_t\}_{t\in [0,T]}$ satisfies the usual conditions.

\begin{lemma}\label{L:basic}
\begin{enumerate}
\item[\rm (i)] For every $t\in [0,T]$, both $L_{(t-a)^+}$ and $A_t$ are
$\wt \sF^a_0$-measurable. Moreover, $\EE \big[e^{\la L_{T-a}}\big]<\infty$ for every $\la >0$.
\item[\rm (ii)] The sub-diffusion $X$ is a continuous square-integrable martingale with respect
to $\{\wt \sF^a_t\}_{t\in [0,T]}$ as well as with respect to $\{\sF^{a,\prime}_t\}_{t\in [0,T]}$. Its
predictable quadratic covariation processes are $\<X^i,X^j\>_t=\de_{ij}L_{(t-a)^+}$ for $1\le i,j\le d$,
where $\de_{ij}$ is the Kronecker delta.
\item[\rm (iii)] The processes $t\mapsto L_{(t-a)^+}$ and $A$ are adapted to the filtration
$\{\sF^{a,\prime}_t\}_{t\in [0,T]}$.
\end{enumerate}
\end{lemma}

\begin{proof}
(i) Since $(t-a)^+\le T-a$, the random variable $L_{(t-a)^+}$ is $\sG^L_{T-a}$-measurable and
hence $\wt \sF^a_0$-measurable, as $\sG^L_{T-a}\subset \wt \sG^B_0=\wt \sF^a_0$. Let $\la >0$. Note
that $\Phi (\th )\ge \ka \th$ and that, by the monotone convergence theorem,
$\lim_{\th \to \infty}\int_{(0,\infty )}(1-e^{-\th z})\,\nu (dz)=\nu \big((0,\infty )\big)$. Thus
$\lim_{\th \to \infty}\Phi (\th )=\infty$ by \eqref{e:notCP}, and so there is some $\th >0$ so
that $\Phi (\th )\ge \la +1$. For $r>0$, we have $\{L_{T-a}>r\}\subset \{S_r\le T-a\}$. Hence by
the Markov inequality and \eqref{e:Laplace},
$$
\PP (L_{T-a}>r)\le e^{\th (T-a)}\,\EE \big[e^{-\th S_r}\big]\le e^{\th (T-a)-(\la +1)r}.
$$
Consequently,
$$
\EE \big[e^{\la L_{T-a}}\big]=1+\la \int_0^\infty e^{\la r}\,\PP (L_{T-a}>r)\,dr
\le 1+\la e^{\th (T-a)}\int_0^\infty e^{-r}\,dr<\infty .
$$

(ii) and (iii) It is shown in \cite[Section 1]{ZCM} that $X$ is a square-integrable martingale
with respect to $\{\wt \sF^a_t\}_{t\in [0,T]}$. For $1\le i,j\le d$, the process
$\{B^i_sB^j_s-\de_{ij}s;s\ge 0\}$ is a martingale with respect to
$\{\wt \sG^B_s\}_{s\ge 0}$. Since $L_{T-a}$ is $\wt \sG^B_0$-measurable, it follows from Doob's
maximal inequality and (i) that
$\EE \big[\sup_{s\le L_{T-a}}|B_s|^2\big]\le 4d\,\EE [L_{T-a}]<\infty$. Thus by the optional sampling
theorem applied at the stopping times $L_{(s-a)^+}\le L_{(t-a)^+}$, the process
$\{X^i_tX^j_t-\de_{ij}L_{(t-a)^+};t\in [0,T]\}$ is a martingale with respect to
$\{\wt \sF^a_t\}_{t\in [0,T]}$. This shows that $\<X^i,X^j\>_t=\de_{ij}L_{(t-a)^+}$. Since
$L_{(t-a)^+}=\<X^1\>_t$ is the limit in probability of sums of squared increments of $X^1$ over
partitions of $[0,t]$, the random variable $L_{(t-a)^+}$ is $\sF^{a,\prime}_t$-measurable, and so is $A_t$. This
proves (iii). As $X$ and $t\mapsto L_{(t-a)^+}$ are adapted to $\{\sF^{a,\prime}_t\}_{t\in [0,T]}$ and
$\sF^{a,\prime}_t\subset \wt \sF^a_t$, the martingale properties above also hold with respect to the
filtration $\{\sF^{a,\prime}_t\}_{t\in [0,T]}$.
\end{proof}

For an $\RR^{k\times d}$-valued $\{\wt \sF^a_t\}$-progressively measurable process
$Z=(Z^1,\dots ,Z^d)$ with columns $Z^1,\dots ,Z^d$ and having $\int_0^T|Z_t|^2\,dL_{(t-a)^+}<\infty$
$\PP$-almost surely, we define
$$
\int_0^tZ_s\,dX_s:=\sum_{j=1}^d\int_0^tZ^j_s\,dX^j_s \qquad \hbox{for } t\in [0,T].
$$
By Lemma \ref{L:basic}(ii), it is a continuous $\RR^k$-valued local martingale with respect to
$\{\wt \sF^a_t\}_{t\in [0,T]}$, and
$\EE \big[\big|\int_0^TZ_s\,dX_s\big|^2\big]=\EE \int_0^T|Z_s|^2\,dL_{(s-a)^+}$ whenever the right-hand
side is finite.

\subsection{Martingale representation theorem}\label{S:2.2}

The following martingale representation theorem for sub-diffusions is established in
\cite[Theorem 1.1]{ZCM}; it is stated here for vector-valued random variables by applying
\cite[Theorem 1.1]{ZCM} to each coordinate.

\begin{theorem}\label{T:MRT}
For every $\RR^N$-valued $\wt \sF^a_T$-measurable random variable $\xi$ with
$\EE \big[|\xi |^2\big]<\infty$, there exists an $\RR^{N\times d}$-valued
$\{\wt \sF^a_t\}_{t\in [0,T]}$-progressively measurable process $Z$ with
$\EE \int_0^T|Z_s|^2\,dL_{(s-a)^+}<\infty$ so that
\begin{equation}\label{e:MRT}
\xi =\EE \big[\xi \,\big|\,\wt \sF^a_0\big]+\int_0^TZ_s\,dX_s \qquad \PP \hbox{-almost surely}.
\end{equation}
Such $Z$ is unique in the sense that if $Z'$ is another
$\{\wt \sF^a_t\}_{t\in [0,T]}$-progressively measurable process having
$\EE \int_0^T|Z'_s|^2\,dL_{(s-a)^+}<\infty$ so that \eqref{e:MRT} holds, then
$\EE \int_0^T|Z_s-Z'_s|^2\,dL_{(s-a)^+}=0$. Moreover,
\begin{equation}\label{e:MRT2}
\EE \big[|\xi |^2\big]=\EE \Big[\big|\EE \big[\xi \,\big|\,\wt \sF^a_0\big]\big|^2\Big]
+\EE \int_0^T|Z_s|^2\,dL_{(s-a)^+} .
\end{equation}
\end{theorem}

Identity \eqref{e:MRT2} follows from \eqref{e:MRT}, since the stochastic integral in
\eqref{e:MRT} has zero conditional expectation given $\wt \sF^a_0$ and its second moment is
$\EE \int_0^T|Z_s|^2\,dL_{(s-a)^+}$. We point out that, unless the subordinator $S$ is deterministic, the
conditional expectation $\EE \big[\xi \,\big|\,\wt \sF^a_0\big]$ in \eqref{e:MRT} cannot be replaced
by $\EE [\xi ]$; see \cite[Remark 1.2]{ZCM}.

\subsection{The undershoot process}\label{S:2.3}

Denote by $\sB ([0,T])$ the Borel $\si$-field on $[0,T]$. For
$D\in \sB ([0,T])\otimes \sA$, define
\begin{equation}\label{e:measures}
\mu_1(D):=\EE \int_0^T\1_D(t,\cdot )\,dt, \quad
\mu_2(D):=\EE \int_0^T\1_D(t,\cdot )\,dL_{(t-a)^+} \quad \hbox{and} \quad
\mu:=\mu_1+\mu_2.
\end{equation}
These are finite measures on $[0,T]\times \Om$ with total mass $T$, $\EE [L_{T-a}]$ and
$T+\EE [L_{T-a}]$, respectively; in general they are not probability measures. Note that $\mu_1$ is
the product of the Lebesgue measure on $[0,T]$ and $\PP$, and that
$\mu(D)=\EE \int_0^T\1_D(t,\cdot )\,dA_t$. Denote by $\sP'$ the $\si$-field on
$[0,T]\times \Om$ consisting of all $\{\sF^{a,\prime}_t\}_{t\in [0,T]}$-progressively measurable sets. For
a $\mu$-integrable function $g$ on $[0,T]\times \Om$, we
denote by $\EE_\mu \big[g\,\big|\,\sP'\big]$ the conditional expectation of $g$ given $\sP'$
under the finite measure $\mu$; that is, the $\mu$-almost everywhere unique $\sP'$-measurable
$\mu$-integrable function so that
$$
\int_\La \EE_\mu \big[g\,\big|\,\sP'\big]\,d\mu =\int_\La g\,d\mu \qquad \hbox{for every }
\La \in \sP'.
$$
Its existence follows from the Radon--Nikodym theorem. The conditional expectations
$\EE_{\mu_1}\big[g\,\big|\,\sP'\big]$ and $\EE_{\mu_2}\big[g\,\big|\,\sP'\big]$ are defined in the same way with
$\mu_1$ and $\mu_2$ in place of $\mu$. For vector-valued or matrix-valued $g$,
the conditional expectation is defined coordinatewise.

\medskip

We next introduce the undershoot process of the sub-diffusion $X$. For $t\in [0,T]$, define
\begin{equation}\label{e:C}
C_t:=t-\inf \big\{s\in [0,t]:L_{(s-a)^+}=L_{(t-a)^+}\big\} .
\end{equation}
We call $C=\{C_t;t\in [0,T]\}$ the {\it undershoot process} of $X$. The random variable $C_t$ is
the length of time for which the sub-diffusion $X$ has been inactive at time $t$; that is, the time
elapsed since $s\mapsto L_{(s-a)^+}$ last increased, or $t$ if it has not increased by
time $t$. In particular,
$C_t=t$ for $t\in [0,a]$. We write $\{C=0\}$ for the set of all $(t,\om )\in [0,T]\times \Om$ with
$C_t(\om )=0$, and $\{C>0\}$ for its complement.

\begin{lemma}\label{L:Gamma}
\begin{enumerate}
\item[\rm (i)] The undershoot process $C$ is adapted to the filtration
$\{\sF^{a,\prime}_t\}_{t\in [0,T]}$, and its sample paths are left continuous. Consequently, $C$ is a
predictable process with respect to $\{\sF^{a,\prime}_t\}_{t\in [0,T]}$; in particular, $\{C=0\}\in \sP'$.
Moreover, for every $(t,\om )\in [0,T]\times \Om$,
\begin{equation}\label{e:Gamma2}
C_t(\om )=0 \quad \hbox{if and only if} \quad L_{(s-a)^+}(\om )<L_{(t-a)^+}(\om ) \hbox{ for every } s\in [0,t).
\end{equation}
\item[\rm (ii)] For every $\om \in \Om$ and every Borel measurable function
$g:[0,T]\to [0,\infty ]$,
\begin{equation}\label{e:key}
\int_0^T\1_{\{C_t=0\}}\,g(t)\,dt=\ka \int_0^Tg(t)\,dL_{(t-a)^+} \qquad \hbox{and} \qquad
\int_0^T\1_{\{C_t>0\}}\,dL_{(t-a)^+}=0.
\end{equation}
Consequently, $\mu_1(D\cap \{C=0\})=\ka \,\mu_2(D)$ for every $D\in \sB ([0,T])\otimes \sA$, and
$\mu_2(\{C>0\})=0$. In particular, $\mu_1(\{C=0\})=0$ when $\ka =0$.
\end{enumerate}
\end{lemma}

\begin{proof}
(i) Let $\ell_t:=t-C_t$ for $t\in [0,T]$. Since $t\mapsto L_{(t-a)^+}$ is continuous and
non-decreasing, the infimum in \eqref{e:C} is attained and
$\{\ell_t\le s\}=\{L_{(s-a)^+}=L_{(t-a)^+}\}$ for every $s\in [0,t]$. As $t\mapsto L_{(t-a)^+}$
is adapted to $\{\sF^{a,\prime}_t\}_{t\in [0,T]}$ by Lemma \ref{L:basic}(iii), so are $\ell$ and $C$. Clearly,
$t\mapsto \ell_t$ is non-decreasing. We claim that it is left continuous. Let $t\in (0,T]$ and
let $\{s_k;k\ge 1\}\subset [0,t)$ be a sequence increasing to $t$. If $L_{(s_k-a)^+}=L_{(t-a)^+}$ for some
$k\ge 1$, then $\ell_{s_j}=\ell_t$ for every $j\ge k$. Otherwise, $L_{(s_k-a)^+}<L_{(t-a)^+}$ for every
$k\ge 1$, and so $\ell_t=t$. In this case, as $\lim_{j\to \infty}L_{(s_j-a)^+}=L_{(t-a)^+}$, for each
$k\ge 1$ there is some $j>k$ so that $L_{(s_j-a)^+}>L_{(s_k-a)^+}$, which implies that $\ell_{s_j}\ge s_k$.
Hence $\lim_{j\to \infty}\ell_{s_j}=t=\ell_t$. This proves the claim. Thus $C$ is an adapted
process with left continuous sample paths and so it is predictable. Finally, $C_t=0$ if and only if
$\ell_t=t$, which happens if and only if
$L_{(s-a)^+}<L_{(t-a)^+}$ for every $s\in [0,t)$. This establishes \eqref{e:Gamma2}.

(ii) Fix $\om \in \Om$. Denote by $\sJ :=\{r>0:S_r\ne S_{r-}\}$ the set of jump times of $S$,
which is countable, and let $J_r:=(S_{r-},S_r]$ for $r\in \sJ$. As $S$ is strictly increasing and
right continuous, we have by \eqref{e:L} that for every $x>0$,
\begin{equation}\label{e:sandwich}
r:=L_x>0, \qquad S_{r-}\le x\le S_r \qquad \hbox{and} \qquad L_w=r \ \hbox{ for every }
w\in [S_{r-},S_r].
\end{equation}
It follows that $L_w<L_x$ for every $w\in [0,x)$ if and only if $x=S_{r-}$ for some $r>0$. Since
$L_{(s-a)^+}=0$ for $s\in [0,a]$ and $L_{(t-a)^+}=L_{t-a}>0$ for $t\in (a,T]$, we conclude from
\eqref{e:Gamma2} that
\begin{equation}\label{e:section}
\big\{t\in (0,T]:C_t(\om )=0\big\}=\big\{a+S_{r-}:r>0\big\}\cap (a,T].
\end{equation}
For $v>0$, let $D_v:=\{S_{r-}:0<r\le v\}$. We claim that $(0,S_v]$ is the disjoint union of
$D_v$ and the intervals $J_r$ with $r\in \sJ \cap (0,v]$. Indeed, for $x\in (0,S_v]$ and
$r:=L_x$, we have $r\le v$ and, by \eqref{e:sandwich}, either $x=S_{r-}\in D_v$ or
$x\in J_r$ with $r\in \sJ$. On the other hand, for $r>0$ and $r'\in \sJ$, we have
$S_{r-}\le S_{r'-}$ when $r\le r'$ and $S_{r-}>S_{r'}$ when $r>r'$, and so
$S_{r-}\notin J_{r'}$. This proves the claim. By \eqref{e:LevyIto}, the total length of the
intervals $J_r$ with $r\in \sJ \cap (0,v]$ is $S_v-\ka v$. Hence the Lebesgue measure of
$D_v$ is $\ka v$. Now let $w\in (0,T-a]$. For $r>0$, we have $S_{r-}\le w$ when $r\le L_w$,
and $S_{r-}>S_{L_w}\ge w$ when $r>L_w$. Thus by \eqref{e:section},
the set $\{t\in (a,a+w]:C_t(\om )=0\}$ is equal to $a+D_{L_w}$, whose Lebesgue measure is $\ka L_w$, and
$\ka L_w$ is the increment of $t\mapsto \ka L_{(t-a)^+}$ over $(a,a+w]$. Therefore
the two measures $\1_{\{C_t(\om )=0\}}\,dt$ and $\ka \,dL_{(t-a)^+}(\om )$ on $[0,T]$, both of which
vanish on $[0,a]$, agree on every interval $(a,a+w]$ with $w\in (0,T-a]$. Hence they are equal,
which is the first identity in \eqref{e:key}.

For the second identity in \eqref{e:key}, note that if $t\in (a,T]$ and $C_t(\om )>0$, then by
\eqref{e:sandwich} and \eqref{e:section}, $t-a\in J_r$ for $r=L_{t-a}\in \sJ$. Thus the set
$\{t\in (a,T]:C_t(\om )>0\}$ is contained in the countable union of the intervals $a+J_r$ with
$r\in \sJ$. By \eqref{e:sandwich}, $t\mapsto L_{(t-a)^+}(\om )$ is constant on the closure of each of
these intervals, and it vanishes on $[0,a]$. Hence the second identity in \eqref{e:key} holds. The remaining assertions follow from \eqref{e:measures} and
\eqref{e:key} by taking expectation.
\end{proof}

The next lemma is a change of variables formula for the measure $dL_{(t-a)^+}$. It will be used in the
proof of the stochastic maximum principle.

\begin{lemma}\label{L:timechange}
Let $\om \in \Om$, and define $\tau_\rho :=\inf \{t\in [0,T]:L_{(t-a)^+}>\rho \}$ for
$\rho \in [0,L_{T-a})$. Then for every Borel measurable function $g:[0,T]\to [0,\infty ]$,
\begin{equation}\label{e:timechange}
\int_0^Tg(t)\,dL_{(t-a)^+}=\int_0^{L_{T-a}}g(\tau_\rho )\,d\rho .
\end{equation}
In particular, for every $r\ge 0$ and $\va >0$,
\begin{equation}\label{e:small}
\int_0^T\1_{[r,r+\va )}(L_{(t-a)^+})\,dL_{(t-a)^+}\le \va \qquad \hbox{and} \qquad
\int_0^T\1_{\{r\}}(L_{(t-a)^+})\,dL_{(t-a)^+}=0.
\end{equation}
\end{lemma}

\begin{proof}
Since $t\mapsto L_{(t-a)^+}$ is continuous and non-decreasing and vanishes at $t=0$, identity
\eqref{e:timechange} is the change of variables formula in \cite[Chapter 0, Proposition 4.9]{RY}.
As $L_{(\tau_\rho-a)^+}=\rho$ for every $\rho \in [0,L_{T-a})$, taking $g(t)=\1_{[r,r+\va )}(L_{(t-a)^+})$ and
$g(t)=\1_{\{r\}}(L_{(t-a)^+})$ in \eqref{e:timechange} yields \eqref{e:small}.
\end{proof}

\begin{remark}\label{R:undershoot} \rm
\begin{enumerate}
\item[(i)] In \cite{ZC} and \cite{ZCH}, the sub-diffusion $X$ is paired with its overshoot process
$R^a_t:=a+S_{L_{(t-a)^+}}-t$, which is the time remaining at time $t$ until $X$ starts to move again
and is called the wake-up time in \cite{ZCH}. The pair $(X,R^a)$ is a time-homogeneous Markov process
by \cite[Theorem 3.1]{ZC}, but $R^a$ is not adapted to $\{\sF^{a,\prime}_t\}_{t\in [0,T]}$; see
\cite[Remark 2.3(ii)]{ZC}. Thus a controller who observes only $X$ knows its undershoot but not its
overshoot. In \cite{ZCH}, this is called a problem with partial information.

\item[(ii)] For $\om \in \Om$ and $t\in (a,T)$, we have $R^a_t=0$ if and only if
$L_{(s-a)^+}>L_{(t-a)^+}$ for every $s\in (t,T]$. By the proof of Lemma \ref{L:Gamma}(ii), the zero sets
of $R^a$ and of $C$ in $(a,T)$ therefore differ by at most countably many points, namely the end points
of the intervals on which $t\mapsto L_{(t-a)^+}(\om )$ is constant. A countable set is a null set for $dt$ and
for $dL_{(t-a)^+}(\om )$. Hence, when $\ka >0$, the first identity in \eqref{e:key} is equivalent to
\cite[Proposition 3.2]{ZC}; see also \cite[Lemma 2.1]{ZCH}.

\item[(iii)] No Markov property is used in this paper, and the undershoot process enters only through
the set $\{C=0\}$. The DPP is established in \cite{ZCH} for controls that are
adapted to the larger filtration generated by $(X,R^a)$, with the overshoot as an additional state
variable. We mention that the pair $(X,C)$ is also a Markov process after time $a$. This is a special case
of \cite[Theorems 3.2 and 4.1]{MS} applied to the L\'evy process $\{(B_r,a+S_r);r\ge 0\}$, since for
$t\in (a,T]$ the random variable $C_t$ is the left limit at time $t$ of the process defined in
\cite[(2.8)]{MS}.
\end{enumerate}
\end{remark}

\subsection{A moment estimate}\label{S:2.4}

The bound $dL_t\le \ka^{-1}dt$ is not available when $\ka =0$. Instead, we use the weight
$e^{-\ga A_t}$ and the fact that the process $A$ is $\wt \sF^a_0$-measurable.

\begin{lemma}\label{L:moment}
Let $k\ge 1$ be an integer and $K\ge 0$ a constant. There are constants $\ga \ge 0$ and $c_0>0$
depending only on $(k,K,d)$ so that the following holds. Suppose that $Y$ is a continuous
$\{\wt \sF^a_t\}$-adapted $\RR^n$-valued process satisfying
\begin{equation}\label{e:linear}
dY_t=\big(\Pi_1(t)Y_t+g_1(t)\big)\,dt
+\big(\Pi_2(t)Y_t+g_2(t)\big)\,dL_{(t-a)^+}+\sum_{j=1}^d\big(\Psi^j_tY_t+\psi^j_t\big)\,dX^j_t
\end{equation}
for $t\in [0,T]$, where $\Pi_1,\Pi_2,\Psi^1,\dots ,\Psi^d$ are $\RR^{n\times n}$-valued, $g_1$ and $g_2$ are
$\RR^n$-valued and $\psi =(\psi^1,\dots ,\psi^d)$ is $\RR^{n\times d}$-valued $\{\wt \sF^a_t\}$-progressively measurable
processes such that $|\Pi_1(t)y|$, $|\Pi_2(t)y|$ and $|\Psi^j_ty|$ are bounded by $K|y|$ for every
$y\in \RR^n$, $t\in [0,T]$ and $1\le j\le d$, and
$\int_0^T|g_1(t)|\,dt+\int_0^T\big(|g_2(t)|+|\psi_t|^2\big)\,dL_{(t-a)^+}<\infty$ $\PP$-almost surely. Then
for every $\wt \sF^a_0$-measurable random variable $\ze \ge 0$,
\begin{equation}\label{e:moment}
\EE \Big[\ze \sup_{t\in [0,T]}e^{-\ga A_t}|Y_t|^{2k}\Big]\le c_0\,\EE \Big[\ze \big(|Y_0|^{2k}+\sI \big)\Big],
\end{equation}
where
$$
\sI :=\Big(\int_0^T|g_1(t)|\,dt+\int_0^T|g_2(t)|\,dL_{(t-a)^+}\Big)^{2k}
+\Big(\int_0^T|\psi_t|^2\,dL_{(t-a)^+}\Big)^{k} .
$$
Consequently, for every $\la \ge 0$,
\begin{equation}\label{e:moment2}
\EE \Big[e^{\la A_T}\norm{Y}^{2k}\Big]\le c_0\,\EE \Big[e^{(\la +\ga )A_T}\big(|Y_0|^{2k}+\sI \big)\Big].
\end{equation}
\end{lemma}

\begin{proof}
In this proof, $c$ denotes a positive constant depending only on $(k,K,d)$ whose value may change
from line to line. Without loss of
generality, we assume that the right-hand side of \eqref{e:moment} is finite. We first assume
that $\ze$ is bounded.

Let $\ga \ge 0$ be a constant to be chosen later. Define $\Theta_t:=e^{-\ga A_t}|Y_t|^{2k}$ and
$\eta^j_t:=\Psi^j_tY_t+\psi^j_t$ for $1\le j\le d$. Recall that $A$ is a continuous process of finite
variation and that $\<X^i,X^j\>_t=\de_{ij}L_{(t-a)^+}$. By It\^o's formula,
\begin{align}
\Theta_t=|Y_0|^{2k}&+\int_0^te^{-\ga A_s}\Big(-\ga |Y_s|^{2k}\,dA_s
+2k|Y_s|^{2k-2}\<Y_s,\Pi_1(s)Y_s+g_1(s)\>\,ds\Big) \notag \\
&+\int_0^te^{-\ga A_s}2k|Y_s|^{2k-2}\<Y_s,\Pi_2(s)Y_s+g_2(s)\>\,dL_{(s-a)^+} \notag \\
&+\int_0^te^{-\ga A_s}\sum_{j=1}^d\Big(k|Y_s|^{2k-2}|\eta^j_s|^2
+2k(k-1)|Y_s|^{2k-4}\<Y_s,\eta^j_s\>^2\Big)\,dL_{(s-a)^+}+M_t , \label{e:Ito1}
\end{align}
where $M_t:=2k\sum_{j=1}^d\int_0^te^{-\ga A_s}|Y_s|^{2k-2}\<Y_s,\eta^j_s\>\,dX^j_s$, and the
term containing the factor $k-1$ is absent when $k=1$. Since
$\sum_{j=1}^d|\eta^j_s|^2\le 2dK^2|Y_s|^2+2|\psi_s|^2$ and $ds+dL_{(s-a)^+}=dA_s$, there is a constant
$c_1>0$ depending only on $(k,K,d)$ so that for every $t\in [0,T]$,
\begin{align}
\Theta_t+(\ga -c_1)\int_0^te^{-\ga A_s}|Y_s|^{2k}\,dA_s
\le &\ |Y_0|^{2k}+c\int_0^te^{-\ga A_s}|Y_s|^{2k-1}\big(|g_1(s)|\,ds+|g_2(s)|\,dL_{(s-a)^+}\big) \notag \\
&+c\int_0^te^{-\ga A_s}|Y_s|^{2k-2}|\psi_s|^2\,dL_{(s-a)^+}+M_t . \label{e:Ito2}
\end{align}

For each integer $l\ge 1$, define the stopping time
$\tau_l:=\inf \big\{t\in [0,T]:|Y_t|+\int_0^t|\psi_s|^2\,dL_{(s-a)^+}\ge l\big\}\wedge T$ and let
$\Theta^*_l:=\sup_{t\in [0,\tau_l]}\Theta_t$. Then $\Theta^*_l\le l^{2k}+|Y_0|^{2k}$, and so
$\EE [\ze \Theta^*_l]<\infty$. Since
$e^{-\ga A_s}|Y_s|^{2k-1}\le \Theta_s^{(2k-1)/(2k)}$ and
$e^{-\ga A_s}|Y_s|^{2k-2}\le \Theta_s^{(k-1)/k}$, we have by Young's inequality that
\begin{equation}\label{e:Young}
c\int_0^{\tau_l}e^{-\ga A_s}\Big(|Y_s|^{2k-1}\big(|g_1(s)|\,ds+|g_2(s)|\,dL_{(s-a)^+}\big)
+|Y_s|^{2k-2}|\psi_s|^2\,dL_{(s-a)^+}\Big)
\le \frac18\,\Theta^*_l+c\,\sI .
\end{equation}
On $\{\tau_l>0\}$, we have $|Y_t|\le l$ and $\int_0^t|\psi_s|^2\,dL_{(s-a)^+}\le l$ for $t\in [0,\tau_l]$,
while $M_{t\wedge \tau_l}=0$ on $\{\tau_l=0\}$. As $\EE [L_{T-a}]<\infty$ and $\ze$ is bounded and
$\wt \sF^a_0$-measurable, the process $\{\ze M_{t\wedge \tau_l};t\in [0,T]\}$ is a
square-integrable martingale, and its quadratic variation at time $T$ is bounded by
$c\,\ze^2\,\Theta^*_l\int_0^{\tau_l}e^{-\ga A_s}\big(|Y_s|^{2k}+|Y_s|^{2k-2}|\psi_s|^2\big)\,dL_{(s-a)^+}$.
Hence by the Burkholder--Davis--Gundy inequality (see, for example,
\cite[Chapter IV, Theorem 4.1]{RY}), Young's inequality and \eqref{e:Young}, there is a constant
$c_2>0$ depending only on $(k,K,d)$ so that
\begin{equation}\label{e:BDG}
\EE \Big[\ze \sup_{t\in [0,\tau_l]}|M_t|\Big]\le \frac14\,\EE [\ze \Theta^*_l]
+c_2\,\EE \Big[\ze \int_0^{\tau_l}e^{-\ga A_s}|Y_s|^{2k}\,dA_s\Big]+c\,\EE [\ze \sI].
\end{equation}

We now take $\ga :=c_1+c_2$. Taking $t=\tau_l$ in \eqref{e:Ito2}, multiplying both sides by
$\ze$ and taking expectation, we get from $\EE [\ze M_{\tau_l}]=0$, $\Theta \ge 0$ and
\eqref{e:Young} that
$$
c_2\,\EE \Big[\ze \int_0^{\tau_l}e^{-\ga A_s}|Y_s|^{2k}\,dA_s\Big]
\le \EE \big[\ze |Y_0|^{2k}\big]+\frac18\,\EE [\ze \Theta^*_l]+c\,\EE [\ze \sI].
$$
On the other hand, taking the supremum over $t\in [0,\tau_l]$ in \eqref{e:Ito2}, multiplying
both sides by $\ze$ and taking expectation, we have by \eqref{e:Young}, \eqref{e:BDG} and the
last display that
$$
\EE [\ze \Theta^*_l]\le 2\,\EE \big[\ze |Y_0|^{2k}\big]+\frac12\,\EE [\ze \Theta^*_l]
+c\,\EE [\ze \sI].
$$
Thus $\EE [\ze \Theta^*_l]\le 4\,\EE \big[\ze |Y_0|^{2k}\big]+c\,\EE [\ze \sI]$. Since for
every $\om \in \Om$ we have $\tau_l(\om )=T$ for all sufficiently large $l$, letting
$l\to \infty$ yields \eqref{e:moment} for bounded $\ze$ by the monotone convergence theorem. For
general $\ze \ge 0$, we apply \eqref{e:moment} to $\ze \wedge l$ in place of $\ze$ and let
$l\to \infty$.

Finally, as $A$ is non-decreasing, $|Y_t|^{2k}\le e^{\ga A_T}e^{-\ga A_t}|Y_t|^{2k}$ for every
$t\in [0,T]$. As $A_T$ is $\wt \sF^a_0$-measurable, \eqref{e:moment2} follows from
\eqref{e:moment} with $\ze :=e^{(\la +\ga )A_T}$.
\end{proof}

\section{Backward stochastic differential equations}\label{S:3}

In this section, we study the following BSDE on $[0,T]$
driven by the sub-diffusion $X$:
\begin{equation}\label{e:BSDE}
dY_t=F_1(t,Y_t)\,dt+F_2(t,Y_t,Z_t)\,dL_{(t-a)^+}+Z_t\,dX_t \qquad \hbox{with } Y_T=\xi .
\end{equation}
Note that the generator
$F_1$ of the part with respect to $dt$ does not depend on $Z$. The reason is that the process
$Z$ is determined only up to a $\mu_2$-null set and, by Lemma \ref{L:Gamma}, the measure $\mu_2$
is singular with respect to $\mu_1$ when $\ka =0$. This class of generators is sufficient for
the adjoint equations in Section \ref{S:4}.

\begin{hypothesis}\label{H:F}
The functions $F_1:[0,T]\times \Om \times \RR^N\to \RR^N$ and
$F_2:[0,T]\times \Om \times \RR^N\times \RR^{N\times d}\to \RR^N$ are such that
$(t,\om )\mapsto F_1(t,\om ,y)$ and $(t,\om )\mapsto F_2(t,\om ,y,z)$ are
$\{\wt \sF^a_t\}$-progressively measurable for every $(y,z)\in \RR^N\times \RR^{N\times d}$, and
there is a constant $K_F\ge 0$ so that for every $(t,\om )\in [0,T]\times \Om$,
$y,y'\in \RR^N$ and $z,z'\in \RR^{N\times d}$,
$$
|F_1(t,y)-F_1(t,y')|\le K_F|y-y'| \quad \hbox{and} \quad
|F_2(t,y,z)-F_2(t,y',z')|\le K_F\big(|y-y'|+|z-z'|\big).
$$
\end{hypothesis}

Here and in the sequel, the dependence of $F_1$ and $F_2$ on $\om$ is suppressed.

\begin{definition}\label{D:BSDE} \rm
\begin{enumerate}
\item[(i)] For $\be \ge 0$, denote by $\sM_\be [0,T]$ the space of all pairs $(Y,Z)$ of
$\{\wt \sF^a_t\}$-progressively measurable processes taking values in
$\RR^N\times \RR^{N\times d}$ with
\begin{equation}\label{e:norm}
\|(Y,Z)\|_{\be}^2:=\EE \bigg[\int_0^Te^{\be A_t}|Y_t|^2\,dA_t
+\int_0^Te^{\be A_t}|Z_t|^2\,dL_{(t-a)^+}\bigg]<\infty .
\end{equation}
Two pairs $(Y,Z)$ and $(Y',Z')$ are identified if $Y=Y'$ $\mu$-almost everywhere and $Z=Z'$
$\mu_2$-almost everywhere. With this identification, $\sM_\be [0,T]$ is a Hilbert space.

\item[(ii)] Let $\xi$ be an $\RR^N$-valued $\wt \sF^a_T$-measurable random variable. A pair
$(Y,Z)$ is called a solution of \eqref{e:BSDE} if $Y$ is an $\RR^N$-valued continuous
$\{\wt \sF^a_t\}$-adapted process, $Z$ is an $\RR^{N\times d}$-valued
$\{\wt \sF^a_t\}$-progressively measurable process,
$$
\int_0^T|F_1(s,Y_s)|\,ds+\int_0^T\big(|F_2(s,Y_s,Z_s)|+|Z_s|^2\big)\,dL_{(s-a)^+}<\infty \qquad
\PP \hbox{-almost surely},
$$
and $\PP$-almost surely, for every $t\in [0,T]$,
\begin{equation}\label{e:BSDE2}
Y_t=\xi -\int_t^TF_1(s,Y_s)\,ds-\int_t^TF_2(s,Y_s,Z_s)\,dL_{(s-a)^+}-\int_t^TZ_s\,dX_s .
\end{equation}
\end{enumerate}
\end{definition}

We first consider the case when the generators do not depend on $(Y,Z)$.

\begin{lemma}\label{L:BSDE0}
Let $\be >0$. Suppose that $g_1$ and $g_2$ are $\RR^N$-valued $\{\wt \sF^a_t\}$-progressively
measurable processes and $\xi$ is an $\RR^N$-valued $\wt \sF^a_T$-measurable random variable such
that
\begin{equation}\label{e:Xi}
\Xi_\be :=\EE \bigg[e^{\be A_T}|\xi |^2+\frac{2}{\be}\int_0^Te^{\be A_t}\big(|g_1(t)|^2\,dt
+|g_2(t)|^2\,dL_{(t-a)^+}\big)\bigg]<\infty .
\end{equation}
Then the equation
\begin{equation}\label{e:BSDE0}
dY_t=g_1(t)\,dt+g_2(t)\,dL_{(t-a)^+}+Z_t\,dX_t \qquad \hbox{with } Y_T=\xi
\end{equation}
has a solution $(Y,Z)$ with $\EE \int_0^T|Z_t|^2\,dL_{(t-a)^+}<\infty$. It is unique in the sense that
if $(Y',Z')$ is another solution of \eqref{e:BSDE0} with
$\EE \int_0^T|Z'_t|^2\,dL_{(t-a)^+}<\infty$, then $\PP$-almost surely $Y'_t=Y_t$ for every
$t\in [0,T]$, and $Z'=Z$ $\mu_2$-almost everywhere. Moreover, there is a universal constant
$c_3>0$ so that
\begin{equation}\label{e:apriori}
\EE \int_0^Te^{\be A_t}\Big(\frac{\be}{2}|Y_t|^2\,dA_t+|Z_t|^2\,dL_{(t-a)^+}\Big)\le \Xi_\be
\qquad \hbox{and} \qquad
\EE \Big[\sup_{t\in [0,T]}e^{\be A_t}|Y_t|^2\Big]\le c_3\,\Xi_\be .
\end{equation}
\end{lemma}

\begin{proof}
Since $\int_0^Te^{-\be A_s}\,dA_s\le 1/\be$ and $ds+dL_{(s-a)^+}=dA_s$, we have by the Cauchy--Schwarz
inequality that
\begin{equation}\label{e:CS}
\Big(\int_0^T|g_1(s)|\,ds+\int_0^T|g_2(s)|\,dL_{(s-a)^+}\Big)^2
\le \frac{2}{\be}\int_0^Te^{\be A_s}\big(|g_1(s)|^2\,ds+|g_2(s)|^2\,dL_{(s-a)^+}\big).
\end{equation}
Thus by \eqref{e:Xi}, the random variable
$\wh \xi :=\xi -\int_0^Tg_1(s)\,ds-\int_0^Tg_2(s)\,dL_{(s-a)^+}$ is square integrable. By Theorem
\ref{T:MRT}, there is an $\{\wt \sF^a_t\}$-progressively measurable process $Z$ having
$\EE \int_0^T|Z_s|^2\,dL_{(s-a)^+}<\infty$ so that
$\wh \xi =\EE \big[\wh \xi \,\big|\,\wt \sF^a_0\big]+\int_0^TZ_s\,dX_s$. Define
$$
Y_t:=\EE \big[\wh \xi \,\big|\,\wt \sF^a_0\big]+\int_0^tg_1(s)\,ds+\int_0^tg_2(s)\,dL_{(s-a)^+}
+\int_0^tZ_s\,dX_s \qquad \hbox{for } t\in [0,T].
$$
Then $Y$ is a continuous $\{\wt \sF^a_t\}$-adapted process with $Y_T=\xi$, and $(Y,Z)$ is a
solution of \eqref{e:BSDE0}. Moreover, $\EE \big[\norm{Y}^2\big]<\infty$ by Doob's maximal
inequality and \eqref{e:CS}.

Suppose that $(Y',Z')$ is another solution of \eqref{e:BSDE0} with
$\EE \int_0^T|Z'_t|^2\,dL_{(t-a)^+}<\infty$. Then $Y_t-Y'_t=-\int_t^T(Z_s-Z'_s)\,dX_s$ for every
$t\in [0,T]$. In particular, the random variable $Y_0-Y'_0$ is $\wt \sF^a_0$-measurable and square
integrable, and its conditional expectation given $\wt \sF^a_0$ is zero. Hence
$\int_0^T(Z_s-Z'_s)\,dX_s=0$. Consequently, $\EE \int_0^T|Z_s-Z'_s|^2\,dL_{(s-a)^+}=0$ and $Y=Y'$.

It remains to establish \eqref{e:apriori}. Applying It\^o's formula to $e^{\be A_t}|Y_t|^2$, we
have for every $t\in [0,T]$,
\begin{align}
e^{\be A_t}|Y_t|^2&+\int_t^Te^{\be A_s}\big(\be |Y_s|^2\,dA_s+|Z_s|^2\,dL_{(s-a)^+}\big) \notag \\
&=e^{\be A_T}|\xi |^2-2\int_t^Te^{\be A_s}\big(\<Y_s,g_1(s)\>\,ds+\<Y_s,g_2(s)\>\,dL_{(s-a)^+}\big)
-2(M_T-M_t), \label{e:Ito3}
\end{align}
where $M_t:=\sum_{j=1}^d\int_0^te^{\be A_s}\<Y_s,Z^j_s\>\,dX^j_s$. Note that
$2|\<Y_s,g_i(s)\>|\le \frac{\be}{2}|Y_s|^2+\frac{2}{\be}|g_i(s)|^2$ for $i=1,2$. Denote by
$\Xi'_\be$ the random variable inside the expectation in \eqref{e:Xi}. Then \eqref{e:Ito3}
yields that for every $t\in [0,T]$,
\begin{equation}\label{e:Ito4}
e^{\be A_t}|Y_t|^2+\int_t^Te^{\be A_s}\Big(\frac{\be}{2}|Y_s|^2\,dA_s+|Z_s|^2\,dL_{(s-a)^+}\Big)
\le \Xi'_\be -2(M_T-M_t) .
\end{equation}
For each integer $l\ge 1$, let $\Om_l:=\{A_T\le l\}$, which is in $\wt \sF^a_0$. On $\Om_l$, the
weight $e^{\be A_s}$ is bounded by $e^{\be l}$. Since $\EE \big[\norm{Y}^2\big]<\infty$ and
$\EE \int_0^T|Z_s|^2\,dL_{(s-a)^+}<\infty$, the process $\1_{\Om_l}M$ is a martingale and all the terms
in \eqref{e:Ito4} are integrable on $\Om_l$. Taking $t=0$ in \eqref{e:Ito4}, multiplying both
sides by $\1_{\Om_l}$ and taking expectation, we get
$$
\EE \bigg[\1_{\Om_l}\int_0^Te^{\be A_s}\Big(\frac{\be}{2}|Y_s|^2\,dA_s+|Z_s|^2\,dL_{(s-a)^+}\Big)\bigg]
\le \Xi_\be .
$$
Letting $l\to \infty$, we obtain the first inequality in \eqref{e:apriori} by the monotone
convergence theorem. Denote by $c_B$ the constant in the Burkholder--Davis--Gundy inequality for
the first moment. By that inequality and Young's inequality,
\begin{align*}
4\,\EE \Big[\1_{\Om_l}\norm{M}\Big]
&\le 4c_B\,\EE \bigg[\1_{\Om_l}\sup_{t\in [0,T]}\big(e^{\be A_t/2}|Y_t|\big)
\Big(\int_0^Te^{\be A_s}|Z_s|^2\,dL_{(s-a)^+}\Big)^{1/2}\bigg] \\
&\le \frac12\,\EE \Big[\1_{\Om_l}\sup_{t\in [0,T]}e^{\be A_t}|Y_t|^2\Big]+8c_B^2\,\Xi_\be .
\end{align*}
Taking the supremum over $t\in [0,T]$ in \eqref{e:Ito4}, multiplying both sides by
$\1_{\Om_l}$ and taking expectation, we deduce that
$\EE \big[\1_{\Om_l}\sup_{t\in [0,T]}e^{\be A_t}|Y_t|^2\big]\le 2(1+8c_B^2)\,\Xi_\be$. Letting
$l\to \infty$ gives the second inequality in \eqref{e:apriori} with $c_3:=2(1+8c_B^2)$.
\end{proof}

\begin{theorem}\label{T:BSDE}
Suppose that Hypothesis \ref{H:F} holds. Let $\be_0:=2+4K_F^2$ and $\be \ge \be_0$. Suppose that
$\xi$ is an $\RR^N$-valued $\wt \sF^a_T$-measurable random variable such that
\begin{equation}\label{e:data}
\EE \bigg[e^{\be A_T}|\xi |^2+\int_0^Te^{\be A_t}\big(|F_1(t,0)|^2\,dt
+|F_2(t,0,0)|^2\,dL_{(t-a)^+}\big)\bigg]<\infty .
\end{equation}
Then the BSDE \eqref{e:BSDE} has a solution $(Y,Z)$ in
$\sM_\be [0,T]$, and $\EE \big[\sup_{t\in [0,T]}e^{\be A_t}|Y_t|^2\big]<\infty$. The solution is
unique in the sense that if $(Y',Z')$ is another solution of \eqref{e:BSDE} in
$\sM_\be [0,T]$, then $\PP$-almost surely $Y'_t=Y_t$ for every $t\in [0,T]$, and $Z'=Z$
$\mu_2$-almost everywhere.
\end{theorem}

\begin{proof}
For $(y,z)\in \sM_\be [0,T]$, let $g_1(t):=F_1(t,y_t)$ and $g_2(t):=F_2(t,y_t,z_t)$. By
Hypothesis \ref{H:F},
$$
|g_1(t)|^2\le 2|F_1(t,0)|^2+2K_F^2|y_t|^2 \quad \hbox{and} \quad
|g_2(t)|^2\le 3|F_2(t,0,0)|^2+3K_F^2\big(|y_t|^2+|z_t|^2\big).
$$
Thus condition \eqref{e:Xi} holds by \eqref{e:data} and \eqref{e:norm}. Denote by
$\sT (y,z):=(Y,Z)$ the solution of \eqref{e:BSDE0} given by Lemma \ref{L:BSDE0}. Since
$\be \ge 2$, it follows from the first inequality in \eqref{e:apriori} that $\sT$ maps
$\sM_\be [0,T]$ into itself.

We next show that $\sT$ is a contraction. Let $(y,z)$ and $(y',z')$ be in $\sM_\be [0,T]$, and
let $(Y,Z):=\sT (y,z)$ and $(Y',Z'):=\sT (y',z')$. Then $(Y-Y',Z-Z')$ is the solution of
\eqref{e:BSDE0} with terminal value $0$ and with $g_1(t)=F_1(t,y_t)-F_1(t,y'_t)$ and
$g_2(t)=F_2(t,y_t,z_t)-F_2(t,y'_t,z'_t)$. By Hypothesis \ref{H:F},
$|g_1(t)|^2\le K_F^2|y_t-y'_t|^2$ and
$|g_2(t)|^2\le 2K_F^2\big(|y_t-y'_t|^2+|z_t-z'_t|^2\big)$. Since $\be \ge 2$ and
$dt+dL_{(t-a)^+}=dA_t$, the first inequality in \eqref{e:apriori} yields
\begin{align*}
\|(Y-Y',Z-Z')\|_\be^2&\le \frac{2}{\be}\,\EE \int_0^Te^{\be A_t}\Big(2K_F^2|y_t-y'_t|^2\,dA_t
+2K_F^2|z_t-z'_t|^2\,dL_{(t-a)^+}\Big)\\
&=\frac{4K_F^2}{\be}\,\|(y-y',z-z')\|_\be^2 .
\end{align*}
As $4K_F^2/\be <1$, the map $\sT$ is a contraction on the Hilbert space $\sM_\be [0,T]$, and so
it has a unique fixed point there.

Let $(Y,Z)$ be the fixed point of $\sT$, where we take for $Y$ the continuous process given by
Lemma \ref{L:BSDE0}. Since the integrals in \eqref{e:BSDE2} depend only on the equivalence class
of $(Y,Z)$ in $\sM_\be [0,T]$, the pair $(Y,Z)$ is a solution of \eqref{e:BSDE}. The second
inequality in \eqref{e:apriori} gives
$\EE \big[\sup_{t\in [0,T]}e^{\be A_t}|Y_t|^2\big]<\infty$. Suppose that
$(Y',Z')\in \sM_\be [0,T]$ is another solution of \eqref{e:BSDE}. Then $(Y',Z')$ is a solution
of \eqref{e:BSDE0} with $g_1(t)=F_1(t,Y'_t)$ and $g_2(t)=F_2(t,Y'_t,Z'_t)$. By the uniqueness
part of Lemma \ref{L:BSDE0}, $(Y',Z')$ is a fixed point of $\sT$. Hence $(Y',Z')=(Y,Z)$ in
$\sM_\be [0,T]$, and, again by Lemma \ref{L:BSDE0}, $\PP$-almost surely $Y'_t=Y_t$ for every
$t\in [0,T]$. This completes the proof of the theorem.
\end{proof}

\begin{remark}\label{R:BSDE} \rm
Suppose that $\ka >0$. Then $dL_{(t-a)^+}\le \ka^{-1}dt$ by \eqref{e:key}, and so
$A_T\le (1+\ka^{-1})T$. In this case, the weights $e^{\be A_t}$ are bounded between two positive constants,
and Theorem \ref{T:BSDE} applies to every square-integrable terminal value $\xi$. Thus condition
\eqref{e:data} is stronger than the usual square integrability only when $\ka =0$.
\end{remark}

\section{The control problem and the adjoint equations}\label{S:4}

\subsection{Admissible controls and hypotheses}\label{S:4.1}

Let $U$ be a non-empty Borel subset of $\RR^m$, which is called the control domain.

\begin{definition}\label{D:control} \rm
An admissible control is an $\{\sF^{a,\prime}_t\}_{t\in [0,T]}$-progressively measurable process
$u:[0,T]\times \Om \to U$ such that
\begin{equation}\label{e:admissible}
\EE \bigg[\Big(\int_0^T|u_t|^2\,dA_t\Big)^k\bigg]<\infty \qquad \hbox{for every integer } k\ge 1.
\end{equation}
The set of all admissible controls is denoted by $\sU$. Two admissible controls are identified if
they are equal $\mu$-almost everywhere.
\end{definition}

By Lemma \ref{L:basic}(i), every bounded $\{\sF^{a,\prime}_t\}_{t\in [0,T]}$-progressively measurable
$U$-valued process is an admissible control. Clearly, $\sU$ is convex when $U$ is convex. The integrability with respect to
$dL_{(t-a)^+}$ in \eqref{e:admissible} is needed because the measure $dL_{(t-a)^+}$ is singular with respect to
$dt$ when $\ka =0$. When $\ka >0$, we have $dL_{(t-a)^+}\le \ka^{-1}dt$ by \eqref{e:key}, and so
\eqref{e:admissible} is equivalent to the corresponding condition with $dt$ in place of $dA_t$.

We use the following notation for derivatives. For a differentiable map
$\varphi :\RR^n\to \RR^k$, $\varphi_x(x)\in \RR^{k\times n}$ denotes its Jacobian matrix at
$x$. When $k=1$, we regard $\varphi_x(x)$ as a column vector and the Hessian matrix
$\varphi_{xx}(x)$ as an element of $\SS^n$. For general $k\ge 1$,
$\varphi_{xx}(x)(y,y')\in \RR^k$ denotes the second derivative of $\varphi$ at $x$ applied to
$y,y'\in \RR^n$. If $\si$ is an $\RR^{n\times d}$-valued map with columns $\si^1,\dots ,\si^d$, we
write
$$
\si_x(x)y:=\big(\si^1_x(x)y,\dots ,\si^d_x(x)y\big) \quad \hbox{and} \quad
\si_{xx}(x)(y,y'):=\big(\si^1_{xx}(x)(y,y'),\dots ,\si^d_{xx}(x)(y,y')\big),
$$
which are elements of $\RR^{n\times d}$. The inequality $|\varphi_x|\le K$ means that
$|\varphi_x(x)y|\le K|y|$ for all $x$ and $y$, and the inequality $|\varphi_{xx}|\le K$ means
that $|\varphi_{xx}(x)(y,y')|\le K|y|\,|y'|$ for all $x$, $y$ and $y'$. Derivatives with respect
to $u\in \RR^m$ and mixed derivatives are denoted in the same way, and inequalities for them are
understood in the same sense.

The coefficients of the control problem are Borel measurable functions
\begin{gather*}
b_1,\,b_2:[0,T]\times \RR^n\times U\to \RR^n,\qquad \si :[0,T]\times \RR^n\times U\to \RR^{n\times d},\\
f_1,\,f_2:[0,T]\times \RR^n\times U\to \RR \qquad \hbox{and} \qquad h:\RR^n\to \RR .
\end{gather*}
The following hypothesis will be used for the spike variation method.

\begin{hypothesis}\label{H:spike}
There is a constant $K>0$ so that the following statements hold for each function
$\varphi \in \{b_1,b_2,\si ,f_1,f_2\}$ and for all $t\in [0,T]$, $x,y\in \RR^n$ and $u\in U$.
\begin{enumerate}
\item[\rm (i)] The function $\varphi (t,x,u)$ is continuous in $u$ and is twice continuously
differentiable in $x$.
\item[\rm (ii)] $|\varphi (t,0,u)|\le K$, $|\varphi_x(t,x,u)|\le K$ and
$|\varphi_{xx}(t,x,u)|\le K$.
\item[\rm (iii)] $|\varphi_{xx}(t,x,u)-\varphi_{xx}(t,y,u)|\le K|x-y|$.
\item[\rm (iv)] The function $h$ is twice continuously differentiable with $|h_x(0)|\le K$,
$|h_{xx}(x)|\le K$ and $|h_{xx}(x)-h_{xx}(y)|\le K|x-y|$.
\end{enumerate}
\end{hypothesis}

The next two hypotheses will be used for the convex variation method. They allow coefficients
of linear growth in $u$ and cost functions of quadratic growth.

\begin{hypothesis}\label{H:convex}
The control domain $U$ is convex. The functions $b_1$, $b_2$, $\si$, $f_1$ and $f_2$ are defined and Borel
measurable on $[0,T]\times \RR^n\times \RR^m$ and are continuously differentiable in $(x,u)$,
and $h$ is continuously differentiable. Moreover, there is a constant $K>0$ so that for all
$t\in [0,T]$, $x\in \RR^n$ and $u\in \RR^m$,
\begin{enumerate}
\item[\rm (i)] $|b_1(t,0,0)|+|b_2(t,0,0)|+|\si (t,0,0)|+|f_1(t,0,0)|+|f_2(t,0,0)|\le K$, and the derivatives $b_{1,x}$, $b_{1,u}$,
$b_{2,x}$, $b_{2,u}$, $\si_x$ and $\si_u$ at $(t,x,u)$ are bounded by $K$;
\item[\rm (ii)] $|f_{1,x}(t,x,u)|+|f_{1,u}(t,x,u)|+|f_{2,x}(t,x,u)|+|f_{2,u}(t,x,u)|\le K(1+|x|+|u|)$ and $|h_x(x)|\le K(1+|x|)$.
\end{enumerate}
\end{hypothesis}

\begin{hypothesis}\label{H:convex2}
Hypothesis \ref{H:convex} holds. Moreover, $b_1$, $b_2$, $\si$, $f_1$ and $f_2$ are twice continuously
differentiable in $(x,u)$, $h$ is twice continuously differentiable, and all the second-order
partial derivatives of $b_1$, $b_2$, $\si$, $f_1$ and $f_2$ with respect to $(x,u)$ as well as $h_{xx}$ are bounded
by $K$.
\end{hypothesis}

Note that under Hypothesis \ref{H:spike}, for each $\varphi \in \{b_1,b_2,\si ,f_1,f_2\}$ and for all
$t\in [0,T]$, $x\in \RR^n$ and $u,v\in U$,
\begin{equation}\label{e:growth}
|\varphi (t,x,u)|\le K(1+|x|) \qquad \hbox{and} \qquad
|\varphi (t,x,u)-\varphi (t,x,v)|\le 2K(1+|x|),
\end{equation}
while under Hypothesis \ref{H:convex}, $|b_1(t,x,u)|+|b_2(t,x,u)|+|\si (t,x,u)|\le 3K(1+|x|+|u|)$ for all
$t\in [0,T]$, $x\in \RR^n$ and $u\in \RR^m$.

\subsection{The state equation}\label{S:4.2}

Let $x_0\in \RR^n$ be fixed throughout. For $u\in \sU$, the state equation \eqref{e:state0}
reads
\begin{equation}\label{e:state}
x^u(t)=x_0+\int_0^tb_1(s,x^u(s),u_s)\,ds+\int_0^tb_2(s,x^u(s),u_s)\,dL_{(s-a)^+}
+\int_0^t\si (s,x^u(s),u_s)\,dX_s
\end{equation}
for $t\in [0,T]$.

\begin{prop}\label{P:state}
Suppose that either Hypothesis \ref{H:spike} or Hypothesis \ref{H:convex} holds. Then for every
$u\in \sU$, equation \eqref{e:state} has a unique continuous $\{\sF^{a,\prime}_t\}$-adapted solution
$x^u$. Moreover, for every integer $k\ge 1$ and every $\la \ge 0$,
\begin{equation}\label{e:statemoment}
\EE \Big[e^{\la A_T}\norm{x^u}^{2k}\Big]<\infty .
\end{equation}
\end{prop}

\begin{proof}
Under either hypothesis, $b_1(t,x,u)$, $b_2(t,x,u)$ and $\si (t,x,u)$ are Lipschitz continuous in $x$ with
Lipschitz constant $K$, and $|b_1(t,x,u)|^2+|b_2(t,x,u)|^2+|\si (t,x,u)|^2\le 27K^2(1+|x|^2+|u|^2)$. The
existence and uniqueness of solutions of stochastic differential equations driven by continuous
semimartingales with random Lipschitz coefficients is standard; see, for example,
\cite[Chapter V, Theorem 7]{Pro}. For the reader's convenience, we give a short proof here.

Let $\ga_0:=1+40K^2$. For a $\sB ([0,T])\otimes \sA$-measurable $\RR^n$-valued process $x$,
define
$$
\|x\|_\sH^2:=\EE \int_0^Te^{-\ga_0A_t}|x_t|^2\,dA_t .
$$
Denote by $\sH$ the space of all $\sP'$-measurable $\RR^n$-valued processes $x$ with
$\|x\|_\sH <\infty$, where two processes are identified if they are equal $\mu$-almost
everywhere. It is a Hilbert space. Suppose that $\vartheta_1$, $\vartheta_2$ and $\varsigma$ are
$\{\wt \sF^a_t\}$-progressively measurable processes taking values in $\RR^n$, $\RR^n$ and
$\RR^{n\times d}$, respectively, such that
$$
\Upsilon :=\EE \int_0^Te^{-\ga_0A_t}\big(|\vartheta_1(t)|^2\,dt+|\vartheta_2(t)|^2\,dL_{(t-a)^+}+|\varsigma_t|^2\,dL_{(t-a)^+}\big)<\infty .
$$
Then $\int_0^T\big(|\vartheta_1(t)|\,dt+|\vartheta_2(t)|\,dL_{(t-a)^+}+|\varsigma_t|^2\,dL_{(t-a)^+}\big)<\infty$ $\PP$-almost surely, as
$e^{-\ga_0A_t}\ge e^{-\ga_0A_T}>0$. Let $N_t:=\int_0^t\vartheta_1(s)\,ds+\int_0^t\vartheta_2(s)\,dL_{(s-a)^+}$ and
$M_t:=\int_0^t\varsigma_s\,dX_s$. We claim that
\begin{equation}\label{e:Picard}
\|N+M\|_\sH^2\le 10\,\ga_0^{-1}\,\Upsilon .
\end{equation}
Indeed, for $0\le s\le t\le T$,
$$
\int_s^te^{\ga_0A_r/2}\,dA_r\le \frac{2}{\ga_0}e^{\ga_0A_t/2} \qquad \hbox{and} \qquad
\int_s^Te^{-\ga_0A_r/2}\,dA_r\le \frac{2}{\ga_0}e^{-\ga_0A_s/2}.
$$
Since $ds+dL_{(s-a)^+}=dA_s$, it follows from the Cauchy--Schwarz inequality and the Tonelli theorem that
\begin{align*}
\int_0^Te^{-\ga_0A_t}|N_t|^2\,dA_t
&\le \frac{2}{\ga_0}\int_0^Te^{-\ga_0A_t/2}\int_0^te^{-\ga_0A_s/2}\big(|\vartheta_1(s)|^2\,ds
+|\vartheta_2(s)|^2\,dL_{(s-a)^+}\big)\,dA_t\\
&\le \frac{4}{\ga_0^2}\int_0^Te^{-\ga_0A_s}\big(|\vartheta_1(s)|^2\,ds
+|\vartheta_2(s)|^2\,dL_{(s-a)^+}\big) .
\end{align*}
For the martingale part, let $F(t):=\int_t^Te^{-\ga_0A_s}\,dA_s$. Then $F$ is a non-negative
continuous $\wt \sF^a_0$-measurable process of finite variation with $F(T)=0$ and
$F(t)\le \ga_0^{-1}e^{-\ga_0A_t}$. For every stopping time $\tau \le T$, as
$dF(t)=-e^{-\ga_0A_t}\,dA_t$, we have by the integration by parts formula and It\^o's formula
that
$$
\int_0^\tau e^{-\ga_0A_t}|M_t|^2\,dA_t=\int_0^\tau F(t)\,d|M_t|^2-F(\tau )|M_\tau |^2
\le \int_0^\tau F(t)\Big(2\sum_{j=1}^d\<M_t,\varsigma^j_t\>\,dX^j_t+|\varsigma_t|^2\,dL_{(t-a)^+}\Big).
$$
Taking $\tau =\tau_l:=\inf \big\{t\in [0,T]:|M_t|+\int_0^t|\varsigma_s|^2\,dL_{(s-a)^+}\ge l\big\}\wedge T$,
taking expectation and then letting $l\to \infty$, we get by the monotone convergence theorem
that
$$
\EE \int_0^Te^{-\ga_0A_t}|M_t|^2\,dA_t\le \frac{1}{\ga_0}\,\EE \int_0^Te^{-\ga_0A_t}|\varsigma_t|^2\,dL_{(t-a)^+} .
$$
Since $|N_t+M_t|^2\le 2|N_t|^2+2|M_t|^2$ and $\ga_0\ge 1$, this proves the claim
\eqref{e:Picard}.

For $x\in \sH$, denote by $\sT (x)$ the process defined by the right-hand side of
\eqref{e:state} with $x$ in place of $x^u$. By the growth condition on $b_1$, $b_2$ and $\si$,
\eqref{e:Picard}, \eqref{e:admissible} and the fact that
$\EE \int_0^Te^{-\ga_0A_t}\,dA_t\le \ga_0^{-1}$, the process $\sT (x)$ is well defined and
belongs to $\sH$. It is continuous and $\{\sF^{a,\prime}_t\}$-adapted, and it depends only on the
equivalence class of $x$ in $\sH$, because changing $x$ on a $\mu$-null set affects neither the
integrals with respect to $dt$ and $dL_{(t-a)^+}$ nor the quadratic variation of the stochastic integral. For $x,x'\in \sH$, the process $\sT (x)-\sT (x')$ is of the
form $N+M$ above with $|\vartheta_1(t)|$, $|\vartheta_2(t)|$ and $|\varsigma_t|$ bounded by
$K|x_t-x'_t|$, and so $\Upsilon \le 2K^2\|x-x'\|_\sH^2$. Hence by \eqref{e:Picard} and the definition of $\ga_0$,
$$
\|\sT (x)-\sT (x')\|_\sH^2\le \frac12\,\|x-x'\|_\sH^2 .
$$
Thus $\sT$ is a contraction on $\sH$. Let $\wt x$ be its unique fixed point in $\sH$ and define
$x^u:=\sT (\wt x)$. Then $x^u=\wt x$ in $\sH$ and so $\sT (x^u)=\sT (\wt x)=x^u$. That is, $x^u$
is a continuous $\{\sF^{a,\prime}_t\}$-adapted solution of \eqref{e:state}.

To show the uniqueness, suppose that $x$ and $x'$ are two continuous $\{\sF^{a,\prime}_t\}$-adapted solutions of
\eqref{e:state}. For each integer $l\ge 1$, let
$\tau_l:=\inf \{t\in [0,T]:|x_t|+|x'_t|\ge l\}\wedge T$ and
$y^l_t:=x_{t\wedge \tau_l}-x'_{t\wedge \tau_l}$. Then $|y^l_t|\le l$ and so $y^l\in \sH$.
Moreover, $y^l$ is of the form $N+M$ above with $|\vartheta_1(t)|$, $|\vartheta_2(t)|$ and
$|\varsigma_t|$ bounded by $K|y^l_t|$, and thus $\Upsilon \le 2K^2\|y^l\|_\sH^2$. By \eqref{e:Picard},
$\|y^l\|_\sH^2\le \frac12\|y^l\|_\sH^2$ and so $\|y^l\|_\sH =0$. As $y^l$ is continuous and
$dt\le dA_t$, we conclude that $\PP$-almost surely $y^l_t=0$ for every $t\in [0,T]$. Since
$\lim_{l\to \infty}\tau_l=T$, this shows that $\PP$-almost surely $x_t=x'_t$ for every
$t\in [0,T]$.

It remains to show \eqref{e:statemoment}. Let $\th \in [0,1]$ denote an integration variable and
define $\Pi_1(t):=\int_0^1b_{1,x}(t,\th x^u(t),u_t)\,d\th$, $\Pi_2(t):=\int_0^1b_{2,x}(t,\th x^u(t),u_t)\,d\th$ and
$\Psi^j_t:=\int_0^1\si^j_x(t,\th x^u(t),u_t)\,d\th$ for $1\le j\le d$. Then $x^u$ satisfies
\eqref{e:linear} with $g_1(t):=b_1(t,0,u_t)$, $g_2(t):=b_2(t,0,u_t)$ and $\psi_t:=\si (t,0,u_t)$. Note that
\begin{align*}
&\Big(\int_0^T|g_1(t)|\,dt+\int_0^T|g_2(t)|\,dL_{(t-a)^+}\Big)^{2k}+\Big(\int_0^T|\psi_t|^2\,dL_{(t-a)^+}\Big)^k \\
&\qquad \le c\,(1+A_T)^{2k}\bigg(1+\Big(\int_0^T|u_t|^2\,dA_t\Big)^k\bigg)
\end{align*}
for some constant $c>0$ depending only on $(k,K)$. Hence \eqref{e:statemoment} follows from
\eqref{e:moment2}, the Cauchy--Schwarz inequality, Lemma \ref{L:basic}(i) and
\eqref{e:admissible}.
\end{proof}

\begin{remark}\label{R:linear} \rm
The argument in the proof of Proposition \ref{P:state} also shows the following. Suppose that
$\Pi_1,\Pi_2,\Psi^1,\dots ,\Psi^d$, $g_1$, $g_2$ and $\psi$ are $\sP'$-measurable processes as in Lemma \ref{L:moment}
with $\EE \int_0^T\big(|g_1(t)|^2\,dt+|g_2(t)|^2\,dL_{(t-a)^+}+|\psi_t|^2\,dL_{(t-a)^+}\big)<\infty$. Then the linear equation
\eqref{e:linear} with $Y_0=0$ has a unique continuous $\{\sF^{a,\prime}_t\}$-adapted solution. All the
linear equations considered in Section \ref{S:5} and in Appendix \ref{S:A} are of this type.
\end{remark}

The cost functional is defined by
\begin{equation}\label{e:cost}
J(u):=\EE \bigg[\int_0^Tf_1(t,x^u(t),u_t)\,dt+\int_0^Tf_2(t,x^u(t),u_t)\,dL_{(t-a)^+}
+h(x^u(T))\bigg] \qquad \hbox{for } u\in \sU .
\end{equation}
It is finite by \eqref{e:statemoment} and \eqref{e:admissible}, since under either Hypothesis
\ref{H:spike} or Hypothesis \ref{H:convex} the functions $f_1$, $f_2$ and $h$ have at most quadratic
growth. An admissible control $\bar u\in \sU$ is said to be optimal if
\begin{equation}\label{e:optimal}
J(\bar u)=\inf_{u\in \sU}J(u).
\end{equation}

The next lemma makes precise how the values of a control on $\{C=0\}$ and on $\{C>0\}$ enter the
control problem.

\begin{lemma}\label{L:split}
Suppose that either Hypothesis \ref{H:spike} or Hypothesis \ref{H:convex} holds, and
$u,v\in \sU$.
\begin{enumerate}
\item[\rm (i)] For every $\La \in \sP'$, the process $u+(v-u)\1_\La$ is an admissible control.
\item[\rm (ii)] Let $w_t:=u_t\1_{\{C_t>0\}}+v_t\1_{\{C_t=0\}}$ for $t\in [0,T]$. Then $w\in \sU$, its state process $x^w$ is the unique solution of
\begin{align*}
x^w(t)=x_0&+\int_0^t\1_{\{C_s>0\}}\,b_1(s,x^w(s),u_s)\,ds+\ka \int_0^tb_1(s,x^w(s),v_s)\,dL_{(s-a)^+}\\
&+\int_0^tb_2(s,x^w(s),v_s)\,dL_{(s-a)^+}+\int_0^t\si (s,x^w(s),v_s)\,dX_s \qquad \hbox{for } t\in [0,T],
\end{align*}
and
$$
J(w)=\EE \bigg[\int_0^T\1_{\{C_t>0\}}f_1(t,x^w(t),u_t)\,dt+\int_0^T\big(\ka f_1+f_2\big)(t,x^w(t),v_t)\,dL_{(t-a)^+}
+h(x^w(T))\bigg].
$$
\end{enumerate}
\end{lemma}

\begin{proof}
(i) The process $u+(v-u)\1_\La$ is $\sP'$-measurable, takes values in $U$ and satisfies
\eqref{e:admissible}.

(ii) By (i) and Lemma \ref{L:Gamma}(i), $w\in \sU$. Note that $w=u$ on $\{C>0\}$ and $w=v$ on
$\{C=0\}$. Since $\mu_2(\{C>0\})=0$ by Lemma \ref{L:Gamma}(ii), the stochastic integral and the integrals with
respect to $dL_{(t-a)^+}$ in \eqref{e:state} and \eqref{e:cost} with $w$ in place of $u$ do not change when $w$ is further replaced by $v$.
We split the integrals with respect to $dt$ in \eqref{e:state} and \eqref{e:cost} into the
integrals over $\{C>0\}$ and over $\{C=0\}$, and we express the integrals over $\{C=0\}$ as integrals with
respect to $dL_{(t-a)^+}$ by the first identity in \eqref{e:key}. This gives the stated equation for
$x^w$ and the stated formula for $J(w)$. The uniqueness follows from Proposition \ref{P:state}.
\end{proof}

\begin{remark}\label{R:split} \rm
By Lemma \ref{L:split}, the control problem \eqref{e:optimal} is equivalent to the minimization
over pairs $(u,v)$ of admissible controls, where $u$ is used on $\{C>0\}$ and $v$ is used on $\{C=0\}$.
On $\{C>0\}$, the control acts only through $b_1$ and $f_1$. Up to countably many times for each sample
path, this is the set on which the sub-diffusion is inactive. On $\{C=0\}$, where the sub-diffusion is active, the
control acts through $b_2$, $\si$ and $f_2$ and, with the factor $\ka$ relative to $dL_{(t-a)^+}$,
through $b_1$ and $f_1$. When $\ka =0$, the control $u$ matters only up to a $\mu_1$-null set and affects
only $b_1$ and $f_1$, while $v$ matters only up to a $\mu_2$-null set and affects only $b_2$, $\si$ and
$f_2$.
\end{remark}

\subsection{Hamiltonians and adjoint equations}\label{S:4.3}

Define the Hamiltonians $H$ and $G$, which correspond to the integrals with respect to $dt$ and to
$dL_{(t-a)^+}$, respectively, by
\begin{align}
H(t,x,u,p)&:=\<p,b_1(t,x,u)\>-f_1(t,x,u), \notag \\
G(t,x,u,p,q)&:=\<p,b_2(t,x,u)\>-f_2(t,x,u)+\tr \big(q^\tp \si (t,x,u)\big) \label{e:H}
\end{align}
for $t\in [0,T]$, $x\in \RR^n$, $u\in U$, $p\in \RR^n$ and
$q=(q^1,\dots ,q^d)\in \RR^{n\times d}$. Note that
$\tr \big(q^\tp \si (t,x,u)\big)=\sum_{j=1}^d\<q^j,\si^j(t,x,u)\>$.

Let $\bar u\in \sU$ and $\bar x:=x^{\bar u}$. For $\varphi \in \{b_1,b_2,\si ,f_1,f_2\}$, we write
$\varphi_x(t)$ for $\varphi_x(t,\bar x(t),\bar u_t)$, and we use the same convention for the
other derivatives of these functions. Here and in the sequel, $b_{1,x}$ denotes the derivative of $b_1$
with respect to $x$, and the derivatives of $b_1$, $b_2$, $f_1$ and $f_2$ with respect to $x$ and $u$ are
denoted in the same way. For processes $p$ and $q$, we write $H_x(t)$ for
$H_x(t,\bar x(t),\bar u_t,p_t)$ and $G_x(t)$ for $G_x(t,\bar x(t),\bar u_t,p_t,q_t)$, and we use the
same convention for the other derivatives of $H$ and $G$. Thus
\begin{equation}\label{e:Hx}
H_x(t)=b_{1,x}(t)^\tp p_t-f_{1,x}(t) \qquad \hbox{and} \qquad
G_x(t)=b_{2,x}(t)^\tp p_t-f_{2,x}(t)+\sum_{j=1}^d\si^j_x(t)^\tp q^j_t .
\end{equation}
The first-order adjoint equation is the BSDE
\begin{equation}\label{e:adj1}
dp_t=-H_x(t)\,dt-G_x(t)\,dL_{(t-a)^+}+q_t\,dX_t \qquad \hbox{with } p_T=-h_x(\bar x(T))
\end{equation}
for an $\RR^n$-valued process $p$ and an $\RR^{n\times d}$-valued process $q$. The second-order
adjoint equation is
\begin{align}
dP_t=&-\Big(b_{1,x}(t)^\tp P_t+P_tb_{1,x}(t)+H_{xx}(t)\Big)\,dt \notag \\
&-\Big(b_{2,x}(t)^\tp P_t+P_tb_{2,x}(t)+\sum_{j=1}^d\big(\si^j_x(t)^\tp P_t\si^j_x(t)+\si^j_x(t)^\tp Q^j_t+Q^j_t\si^j_x(t)\big)\Big)\,dL_{(t-a)^+} \notag \\
&-G_{xx}(t)\,dL_{(t-a)^+}+\sum_{j=1}^dQ^j_t\,dX^j_t \label{e:adj2}
\end{align}
with $P_T=-h_{xx}(\bar x(T))$, for $\RR^{n\times n}$-valued processes $P$ and
$Q^1,\dots ,Q^d$.

\begin{prop}\label{P:adjoint}
Let $\bar u\in \sU$ and $\bar x:=x^{\bar u}$. There is a constant $\be_1\ge 2$ depending only on
$(K,d)$ so that the following hold.
\begin{enumerate}
\item[\rm (i)] Suppose that either Hypothesis \ref{H:spike} or Hypothesis \ref{H:convex} holds.
Then \eqref{e:adj1} has a solution $(p,q)$ that belongs to $\sM_\be [0,T]$ for every
$\be \ge \be_1$. It is unique in $\sM_{\be_1}[0,T]$ in the sense of Theorem \ref{T:BSDE}.
Moreover, $\EE \big[\sup_{t\in [0,T]}e^{\be A_t}|p_t|^2\big]<\infty$ for every $\be \ge \be_1$.
\item[\rm (ii)] Suppose that either Hypothesis \ref{H:spike} or Hypothesis \ref{H:convex2}
holds. Then \eqref{e:adj2} has a solution $(P,Q)$ with $Q=(Q^1,\dots ,Q^d)$ that belongs to
$\sM_\be [0,T]$ for every $\be \ge \be_1$. It is unique in $\sM_{\be_1}[0,T]$ in the sense of
Theorem \ref{T:BSDE}. Moreover,
$\EE \big[\sup_{t\in [0,T]}e^{\be A_t}|P_t|^2\big]<\infty$ for every $\be \ge \be_1$,
$\PP$-almost surely $P_t\in \SS^n$ for every $t\in [0,T]$, and $Q^j\in \SS^n$
$\mu_2$-almost everywhere for $1\le j\le d$.
\end{enumerate}
\end{prop}

\begin{proof}
Let $K_F:=2K+dK^2+2K\sqrt d$ and $\be_1:=2+4K_F^2$. Note that $|b_{1,x}(t)|\le K$, $|b_{2,x}(t)|\le K$ and
$|\si_x(t)|\le K$ under each of the hypotheses.

(i) Equation \eqref{e:adj1} is of the form \eqref{e:BSDE} with $N=n$,
$$
F_1(t,y):=-b_{1,x}(t)^\tp y+f_{1,x}(t) \qquad \hbox{and} \qquad
F_2(t,y,z):=-b_{2,x}(t)^\tp y+f_{2,x}(t)-\sum_{j=1}^d\si^j_x(t)^\tp z^j .
$$
For
$z\in \RR^{n\times d}$ and $y'\in \RR^n$, we have
$\sum_{j=1}^d\big\<\si^j_x(t)^\tp z^j,y'\big\>=\tr \big(z^\tp \si_x(t)y'\big)$. It follows that
$\big|\sum_{j=1}^d\si^j_x(t)^\tp z^j\big|\le K|z|$. Thus Hypothesis \ref{H:F} holds with the constant
$K_F$. Let $\be \ge \be_1$. Under each of the hypotheses, $|h_x(\bar x(T))|\le K(1+|\bar x(T)|)$, and
both $|F_1(t,0)|=|f_{1,x}(t)|$ and $|F_2(t,0,0)|=|f_{2,x}(t)|$ are bounded by
$K(1+|\bar x(t)|+|\bar u_t|)$. Thus condition
\eqref{e:data} holds by \eqref{e:statemoment}, \eqref{e:admissible}, Lemma \ref{L:basic}(i) and
the Cauchy--Schwarz inequality. By Theorem \ref{T:BSDE}, for each $\be \ge \be_1$, equation
\eqref{e:adj1} has a solution in $\sM_\be [0,T]$. Since
$\sM_\be [0,T]\subset \sM_{\be_1}[0,T]$, these solutions coincide by the uniqueness in
$\sM_{\be_1}[0,T]$.

(ii) Equation \eqref{e:adj2} is of the form \eqref{e:BSDE} with $N=n^2$. Its generators are
affine in $(P,Q)$, and Hypothesis \ref{H:F} holds with the constant $K_F$. Here
$F_1(t,0)=-H_{xx}(t)$ and $F_2(t,0,0)=-G_{xx}(t)$, which satisfy
$|H_{xx}(t)|\le \sqrt nK(1+|p_t|)$ and $|G_{xx}(t)|\le \sqrt nK(1+|p_t|+|q_t|)$, and the terminal value
$-h_{xx}(\bar x(T))$ is bounded. Since $(p,q)\in \sM_\be [0,T]$ for every $\be \ge \be_1$ by
(i), condition \eqref{e:data} holds for every $\be \ge \be_1$. The existence, the uniqueness and
the bound for $P$ now follow in the same way as in (i). Finally, as $H_{xx}(t)$, $G_{xx}(t)$
and $h_{xx}(\bar x(T))$ are symmetric matrices, the pair
$\big(P^\tp ,((Q^1)^\tp ,\dots ,(Q^d)^\tp )\big)$ is a solution of \eqref{e:adj2} with the
same terminal value. Hence $P$ and $Q^j$ are symmetric by the uniqueness.
\end{proof}

The adjoint processes $(p,q)$ and $(P,Q)$ are adapted to the filtration
$\{\wt \sF^a_t\}_{t\in [0,T]}$ but in general not to $\{\sF^{a,\prime}_t\}_{t\in [0,T]}$, to which the
admissible controls are adapted. For this reason, the optimality conditions will be stated in
terms of the following projections.

\begin{definition}\label{D:proj} \rm
Let $(p,q)$ and $(P,Q)$ be the solutions of \eqref{e:adj1} and \eqref{e:adj2}, respectively,
under the hypotheses of Proposition \ref{P:adjoint}(i) and (ii). Define
\begin{equation}\label{e:proj}
\wt p_1:=\EE_{\mu_1}\big[p\,\big|\,\sP'\big], \qquad
\wt p_2:=\EE_{\mu_2}\big[p\,\big|\,\sP'\big], \qquad
\wt q:=\EE_{\mu_2}\big[q\,\big|\,\sP'\big] \qquad \hbox{and} \qquad
\wt P:=\EE_{\mu_2}\big[P\,\big|\,\sP'\big].
\end{equation}
\end{definition}

These conditional expectations are well defined. Indeed, since $\mu_1\le \mu$ and
$\mu_2\le \mu$, Proposition \ref{P:adjoint} implies that $p$ is square integrable with respect
to $\mu_1$ and with respect to $\mu_2$, and that $q$ and $P$ are square integrable with respect
to $\mu_2$. The process $\wt p_1$ is determined up to a $\mu_1$-null set, while $\wt p_2$,
$\wt q$ and $\wt P$ are determined up to a $\mu_2$-null set. We always take a version of $\wt P$
that takes values in $\SS^n$. When $\ka >0$, $\wt p_1=\wt p_2$ $\mu_2$-almost everywhere; see
Lemma \ref{L:density}(iii).

\begin{remark}\label{R:proj} \rm
If $p$ is adapted to $\{\sF^{a,\prime}_t\}_{t\in [0,T]}$, then, as $p$ is continuous, it is $\sP'$-measurable, and hence
$\wt p_1=p$ $\mu_1$-almost everywhere and $\wt p_2=p$ $\mu_2$-almost everywhere. Similarly, $\wt q=q$ and
$\wt P=P$ $\mu_2$-almost everywhere when $q$ and $P$ are $\sP'$-measurable. In general, $\wt p_1$ is equal
$\mu_1$-almost everywhere to the optional projection of $p$ with respect to $\{\sF^{a,\prime}_t\}_{t\in [0,T]}$ by the
Fubini theorem. This is the projection used in \cite[Section 3]{ZCM}.
\end{remark}

\subsection{Duality relations}\label{S:4.4}

The following two lemmas will be used repeatedly.

\begin{lemma}\label{L:dual1}
Suppose that either Hypothesis \ref{H:spike} or Hypothesis \ref{H:convex} holds. Let
$\bar u\in \sU$ and let $(p,q)$ be the solution of \eqref{e:adj1}. Suppose that $g_1$ and $g_2$ are
$\RR^n$-valued and $\psi =(\psi^1,\dots ,\psi^d)$ is $\RR^{n\times d}$-valued
$\{\wt \sF^a_t\}$-progressively measurable processes, and let
$Y_t:=\int_0^tg_1(s)\,ds+\int_0^tg_2(s)\,dL_{(s-a)^+}+\int_0^t\psi_s\,dX_s$ for $t\in [0,T]$. If
\begin{equation}\label{e:dual1cond}
\EE \Big[e^{A_T}\norm{Y}^2\Big]+\EE \bigg[\Big(\int_0^T|g_1(t)|\,dt+\int_0^T|g_2(t)|\,dL_{(t-a)^+}\Big)^2\bigg]
+\EE \int_0^T|\psi_t|^2\,dL_{(t-a)^+}<\infty ,
\end{equation}
then
\begin{equation}\label{e:dual1}
\EE \big[\<p_T,Y_T\>\big]=\EE \int_0^T\big(\<p_t,g_1(t)\>-\<H_x(t),Y_t\>\big)\,dt
+\EE \int_0^T\big(\<p_t,g_2(t)\>+\tr (q_t^\tp \psi_t)-\<G_x(t),Y_t\>\big)\,dL_{(t-a)^+} ,
\end{equation}
where the integrands on the right-hand side are integrable with respect to $\mu_1$ and
$\mu_2$, respectively.
\end{lemma}

\begin{proof}
By It\^o's formula, \eqref{e:adj1} and Lemma \ref{L:basic}(ii),
$$
d\<p_t,Y_t\>=\big(\<p_t,g_1(t)\>-\<H_x(t),Y_t\>\big)\,dt
+\big(\<p_t,g_2(t)\>+\tr (q_t^\tp \psi_t)-\<G_x(t),Y_t\>\big)\,dL_{(t-a)^+}+dM_t ,
$$
where $M_t:=\sum_{j=1}^d\int_0^t\big(\<p_s,\psi^j_s\>+\<q^j_s,Y_s\>\big)\,dX^j_s$. Recall from
Proposition \ref{P:adjoint} that $\EE \big[\norm{p}^2\big]<\infty$ and
$\EE \int_0^T|q_t|^2\,dL_{(t-a)^+}<\infty$. Note also that
$|H_x(t)|\le K|p_t|+K(1+|\bar x(t)|+|\bar u_t|)$ and
$|G_x(t)|\le K(|p_t|+|q_t|)+K(1+|\bar x(t)|+|\bar u_t|)$. Hence by the
Cauchy--Schwarz inequality, \eqref{e:dual1cond}, \eqref{e:statemoment} and
\eqref{e:admissible}, the integrands of the integrals with respect to $dt$ and $dL_{(t-a)^+}$ in the
last display are integrable with respect to $\mu_1$ and $\mu_2$, respectively. For instance,
since $L_{T-a}\le e^{A_T}$ and $L_{T-a}^2\le 2e^{A_T}$,
$$
\EE \int_0^T|q_t|\,|Y_t|\,dL_{(t-a)^+}\le \Big(\EE \int_0^T|q_t|^2\,dL_{(t-a)^+}\Big)^{1/2}
\Big(\EE \Big[e^{A_T}\norm{Y}^2\Big]\Big)^{1/2}<\infty
$$
and
$\EE \int_0^T|p_t|\,|Y_t|\,dL_{(t-a)^+}\le \EE \big[\norm{p}\norm{Y}L_{T-a}\big]
\le \big(\EE \big[\norm{p}^2\big]\big)^{1/2}\big(2\,\EE \big[e^{A_T}\norm{Y}^2\big]\big)^{1/2}<\infty$.
The quadratic variation of the local martingale $M$ satisfies
$$
\<M\>_T^{1/2}\le \norm{p}\Big(\int_0^T|\psi_t|^2\,dL_{(t-a)^+}\Big)^{1/2}
+\norm{Y}\Big(\int_0^T|q_t|^2\,dL_{(t-a)^+}\Big)^{1/2},
$$
which is integrable. Thus $M$ is a martingale by the Burkholder--Davis--Gundy inequality.
Integrating the display above over $[0,T]$ and taking expectation yields \eqref{e:dual1}.
\end{proof}

\begin{lemma}\label{L:dual2}
Suppose that either Hypothesis \ref{H:spike} or Hypothesis \ref{H:convex2} holds. Let
$\bar u\in \sU$ and let $(p,q)$ and $(P,Q)$ be the solutions of \eqref{e:adj1} and
\eqref{e:adj2}, respectively. Suppose that $g_1$, $g_2$ and $\psi$ are as in Lemma \ref{L:dual1}, and that
$y$ is an $\RR^n$-valued continuous $\{\wt \sF^a_t\}$-adapted process satisfying $y_0=0$ and
$$
dy_t=\big(b_{1,x}(t)y_t+g_1(t)\big)\,dt+\big(b_{2,x}(t)y_t+g_2(t)\big)\,dL_{(t-a)^+}
+\sum_{j=1}^d\big(\si^j_x(t)y_t+\psi^j_t\big)\,dX^j_t .
$$
If
\begin{equation}\label{e:dual2cond}
\EE \bigg[e^{A_T}\norm{y}^4+\Big(\int_0^T|g_1(t)|\,dt+\int_0^T|g_2(t)|\,dL_{(t-a)^+}\Big)^4
+\Big(\int_0^T|\psi_t|^2\,dL_{(t-a)^+}\Big)^2\bigg]<\infty ,
\end{equation}
then
\begin{align}
\EE \big[\<P_Ty_T,y_T\>\big]=&\ \EE \int_0^T\big(2\<P_ty_t,g_1(t)\>-\<H_{xx}(t)y_t,y_t\>\big)\,dt
\notag \\
&+\EE \int_0^T\big(2\<P_ty_t,g_2(t)\>-\<G_{xx}(t)y_t,y_t\>\big)\,dL_{(t-a)^+} \notag \\
&+\EE \int_0^T\sum_{j=1}^d\Big(2\big\<P_t\si^j_x(t)y_t+Q^j_ty_t,\,\psi^j_t\big\>
+\<P_t\psi^j_t,\psi^j_t\>\Big)\,dL_{(t-a)^+} , \label{e:dual2}
\end{align}
where the integrands on the right-hand side are integrable with respect to $\mu_1$ and
$\mu_2$, respectively.
\end{lemma}

\begin{proof}
Let $\eta^j_t:=\si^j_x(t)y_t+\psi^j_t$ for $1\le j\le d$. By It\^o's formula and Lemma
\ref{L:basic}(ii),
$$
\begin{aligned}
d\big(y_ty_t^\tp \big)=&\ \Big(\big(b_{1,x}(t)y_t+g_1(t)\big)y_t^\tp
+y_t\big(b_{1,x}(t)y_t+g_1(t)\big)^\tp \Big)\,dt \\
&+\Big(\big(b_{2,x}(t)y_t+g_2(t)\big)y_t^\tp +y_t\big(b_{2,x}(t)y_t+g_2(t)\big)^\tp \Big)\,dL_{(t-a)^+}\\
&+\sum_{j=1}^d\eta^j_t(\eta^j_t)^\tp \,dL_{(t-a)^+}
+\sum_{j=1}^d\big(\eta^j_ty_t^\tp +y_t(\eta^j_t)^\tp \big)\,dX^j_t .
\end{aligned}
$$
We apply It\^o's formula to $\<P_ty_t,y_t\>=\tr \big(P_ty_ty_t^\tp \big)$ and use
\eqref{e:adj2}. Recall from Proposition \ref{P:adjoint} that $P_t$ and $Q^j_t$ are symmetric. In
the integral with respect to $dt$, the terms involving $b_{1,x}(t)$ cancel out and the integrand
reduces to $2\<P_ty_t,g_1(t)\>-\<H_{xx}(t)y_t,y_t\>$. As for the integral with respect to $dL_{(t-a)^+}$,
the terms involving $b_{2,x}(t)$ cancel out in the same way, and the term
$\tr \big(P_t\,d(y_ty_t^\tp )\big)$ contributes $2\<P_ty_t,g_2(t)\>$ and
$\sum_{j=1}^d\<P_t\eta^j_t,\eta^j_t\>$, and the quadratic covariation of $P$ and $yy^\tp$
contributes $2\sum_{j=1}^d\<Q^j_ty_t,\eta^j_t\>$. The terms that are quadratic in
$\si^j_x(t)y_t$ and the terms $2\<Q^j_ty_t,\si^j_x(t)y_t\>$ cancel with the corresponding terms
coming from \eqref{e:adj2}, and the integrand reduces to
$$
2\<P_ty_t,g_2(t)\>-\<G_{xx}(t)y_t,y_t\>+\sum_{j=1}^d\Big(2\big\<P_t\si^j_x(t)y_t+Q^j_ty_t,\,\psi^j_t\big\>
+\<P_t\psi^j_t,\psi^j_t\>\Big).
$$
The integrability of these integrands and the martingale property of the local martingale part
follow from the Cauchy--Schwarz inequality and the Burkholder--Davis--Gundy inequality in the
same way as in the proof of Lemma \ref{L:dual1}, by using \eqref{e:dual2cond}, the bounds
$\EE \big[\norm{P}^2\big]<\infty$ and $\EE \int_0^T|Q_t|^2\,dL_{(t-a)^+}<\infty$ from Proposition
\ref{P:adjoint}, the estimates $|H_{xx}(t)|\le \sqrt nK(1+|p_t|)$ and
$|G_{xx}(t)|\le \sqrt nK(1+|p_t|+|q_t|)$, and the inequality $L_{T-a}^2\le 2e^{A_T}$. Taking expectation
yields \eqref{e:dual2}.
\end{proof}

\section{Necessary conditions for optimality}\label{S:5}

\subsection{Spike variation}\label{S:5.1}

The following theorem is the stochastic maximum principle for a general control domain.

\begin{theorem}\label{T:SMP}
Suppose that Hypothesis \ref{H:spike} holds. Let $\bar u\in \sU$ be an optimal control in the
sense of \eqref{e:optimal} and $\bar x:=x^{\bar u}$. Denote by $(p,q)$ and $(P,Q)$ the solutions of
\eqref{e:adj1} and \eqref{e:adj2}, respectively, and let $\wt p_1$, $\wt p_2$, $\wt q$ and
$\wt P$ be defined by \eqref{e:proj}. For $t\in [0,T]$, $u\in U$, $p\in \RR^n$ and
$q\in \RR^{n\times d}$, define
\begin{align*}
\De_uH(t,p)&:=H\big(t,\bar x(t),u,p\big)-H\big(t,\bar x(t),\bar u_t,p\big), \\
\De_uG(t,p,q)&\,:=G\big(t,\bar x(t),u,p,q\big)-G\big(t,\bar x(t),\bar u_t,p,q\big), \\
\De_u\si (t)&:=\si (t,\bar x(t),u)-\si (t,\bar x(t),\bar u_t).
\end{align*}
Then the following hold.
\begin{enumerate}
\item[\rm (i)] For $\mu_1$-almost every $(t,\om )$ with $C_t(\om )>0$ and every $u\in U$,
\begin{equation}\label{e:SMP1}
\De_uH(t,\wt p_1(t))\le 0.
\end{equation}
\item[\rm (ii)] For $\mu_2$-almost every $(t,\om )$ and every $u\in U$,
\begin{equation}\label{e:SMP2}
\ka \,\De_uH(t,\wt p_2(t))+\De_uG(t,\wt p_2(t),\wt q_t)
+\frac12\tr \big(\De_u\si (t)^\tp \wt P_t\,\De_u\si (t)\big)\le 0.
\end{equation}
\end{enumerate}
\end{theorem}

\begin{remark}\label{R:SMP} \rm
\begin{enumerate}
\item[(i)] Condition \eqref{e:SMP1} is a condition on the set where the undershoot is positive and the
sub-diffusion is inactive. It says that $\bar u_t$ maximizes $u\mapsto H(t,\bar x(t),u,\wt p_1(t))$ over $U$. This is a
maximum principle of Pontryagin type, which does not involve the second-order adjoint process, although $U$
need not be convex. The reason is that a perturbation of the control on a subset of $\{C>0\}$ affects neither the
stochastic integral nor the integrals with respect to $dL_{(t-a)^+}$. In particular, on the time interval
$[0,a]$, $X$ vanishes and the state equation is an ordinary differential equation. Condition \eqref{e:SMP2}
is a condition on the set where the undershoot is zero and the sub-diffusion is active, because
$\mu_2(\{C>0\})=0$ by Lemma \ref{L:Gamma}(ii).

\item[(ii)] When $\ka =0$, we have $\mu_1(\{C=0\})=0$. The first term in \eqref{e:SMP2} then vanishes,
\eqref{e:SMP1} holds $\PP \times dt$-almost everywhere on $[0,T]\times \Om$, and the two conditions hold with
respect to mutually singular measures. If moreover $b_2$, $\si$ and $f_2$ do not depend on $u$, then
\eqref{e:SMP2} is trivially satisfied.

\item[(iii)] Suppose that $\ka >0$. Then $dL_{(t-a)^+}=\ka^{-1}\1_{\{C_t=0\}}\,dt$ by \eqref{e:key}, and
$\wt p_2=\wt p_1$ $\mu_2$-almost everywhere by Lemma \ref{L:density}(iii). Hence \eqref{e:SMP1} and
\eqref{e:SMP2} combine into the condition that for every $u\in U$,
$$
\De_uH(t,\wt p_1(t))+\frac{1}{\ka}\1_{\{C_t=0\}}\Big(\De_uG(t,\wt p_1(t),\wt q_t)
+\frac12\tr \big(\De_u\si (t)^\tp \wt P_t\,\De_u\si (t)\big)\Big)\le 0
$$
$\mu_1$-almost everywhere. Thus $b_2$ and $f_2$ act in the same way as the additional parts
$\ka^{-1}\1_{\{C=0\}} b_2$ and $\ka^{-1}\1_{\{C=0\}} f_2$ of $b_1$ and $f_1$. Such a reduction is not possible when $\ka =0$. When
$n=d=1$, $b_2=0$ and $f_2=0$, the display above is \cite[(5.17)]{ZC}, with the adjoint processes there
replaced by their projections as explained in \cite[Section 3]{ZCM}. If $\nu =0$, $b_2=0$ and $f_2=0$, we have
$C_t=0$ for every $t\in (a,T]$, and \eqref{e:SMP2} is Peng's maximum principle \cite{Peng} on $(a,T]$.
\end{enumerate}
\end{remark}

The proof of Theorem \ref{T:SMP} will be given at the end of this subsection. Throughout the
remainder of this subsection, we assume that Hypothesis \ref{H:spike} holds, $\bar u\in \sU$ is
fixed, and $\bar x$, $(p,q)$ and $(P,Q)$ are as in Theorem \ref{T:SMP}. We also fix
$v\in \sU$ and define, for $\varphi \in \{b_1,b_2,\si ,f_1,f_2\}$,
\begin{equation}\label{e:delta}
\de \varphi (t):=\varphi (t,\bar x(t),v_t)-\varphi (t,\bar x(t),\bar u_t).
\end{equation}
The processes $\de \varphi_x(t)$ and $\de \varphi_{xx}(t)$ are defined in the same way with
$\varphi_x$ and $\varphi_{xx}$ in place of $\varphi$. These processes are $\sP'$-measurable. By
\eqref{e:growth} and Hypothesis \ref{H:spike}(ii),
\begin{equation}\label{e:deltabound}
|\de \varphi (t)|\le 2K(1+|\bar x(t)|), \qquad |\de \varphi_x(t)|\le 2K \qquad \hbox{and} \qquad
|\de \varphi_{xx}(t)|\le 2K.
\end{equation}
In the proofs below, $c$ denotes a positive constant that does not depend on $\va$ and whose
value may change from line to line, and $\th \in [0,1]$ denotes an integration variable.

\medskip

We first perturb the control on a subset of $\{C>0\}$ that is small with respect to the Lebesgue
measure.

\begin{lemma}\label{L:spike0}
Let $t_0\in [0,T)$. For $\va \in (0,T-t_0]$, let
\begin{equation}\label{e:spike0}
u^\va :=\bar u+(v-\bar u)\,\chi^0_\va , \qquad \hbox{where} \quad
\chi^0_\va (t):=\1_{[t_0,t_0+\va ]}(t)\,\1_{\{C_t>0\}}.
\end{equation}
Then $u^\va \in \sU$ and
\begin{equation}\label{e:expansion0}
\lim_{\va \to 0}\frac{1}{\va}\bigg|J(u^\va )-J(\bar u)
+\EE \int_0^T\chi^0_\va (t)\big(\<p_t,\de b_1(t)\>-\de f_1(t)\big)\,dt\bigg|=0.
\end{equation}
\end{lemma}

\begin{proof}
That $u^\va \in \sU$ follows from Lemma \ref{L:split}(i). Note that
$\chi^0_\va \le \1_{[t_0,t_0+\va ]}$ and, since $\mu_2(\{C>0\})=0$, that $u^\va =\bar u$
$\mu_2$-almost everywhere. Let $x^\va :=x^{u^\va}$ and $\xi^\va :=x^\va -\bar x$. Define
$\Pi_1(t):=\int_0^1b_{1,x}(t,\bar x(t)+\th \xi^\va_t,u^\va_t)\,d\th$,
$\Pi_2(t):=\int_0^1b_{2,x}(t,\bar x(t)+\th \xi^\va_t,\bar u_t)\,d\th$ and
$\Psi^j_t:=\int_0^1\si^j_x(t,\bar x(t)+\th \xi^\va_t,\bar u_t)\,d\th$ for $1\le j\le d$. Then
\begin{equation}\label{e:xi0}
d\xi^\va_t=\big(\Pi_1(t)\xi^\va_t+\de b_1(t)\chi^0_\va (t)\big)\,dt
+\Pi_2(t)\xi^\va_t\,dL_{(t-a)^+}+\sum_{j=1}^d\Psi^j_t\xi^\va_t\,dX^j_t \qquad \hbox{with } \xi^\va_0=0.
\end{equation}
By \eqref{e:moment2}, \eqref{e:deltabound} and \eqref{e:statemoment}, for every integer
$k\ge 1$ and every $\la \ge 0$, with $\ga$ being the constant in Lemma \ref{L:moment},
\begin{equation}\label{e:xi0bound}
\EE \Big[e^{\la A_T}\norm{\xi^\va}^{2k}\Big]
\le c\,\EE \bigg[e^{(\la +\ga )A_T}\Big(\int_0^T\chi^0_\va (t)|\de b_1(t)|\,dt\Big)^{2k}\bigg]
\le c\,\va^{2k}.
\end{equation}

We next expand the cost functional. By Hypothesis \ref{H:spike}, the remainders in the
first-order Taylor expansions of $h$ and of $x\mapsto f_1(t,x,u)$ and $x\mapsto f_2(t,x,u)$ at $\bar x(T)$ and $\bar x(t)$
are bounded by $\frac K2|\xi^\va_T|^2$ and $\frac K2|\xi^\va_t|^2$, respectively. Moreover,
$f_{1,x}(t,\bar x(t),u^\va_t)=f_{1,x}(t)+\de f_{1,x}(t)\chi^0_\va (t)$. Hence
\begin{align}
J(u^\va )-J(\bar u)=&\ \EE \big[\<h_x(\bar x(T)),\xi^\va_T\>\big]
+\EE \int_0^T\<f_{1,x}(t),\xi^\va_t\>\,dt+\EE \int_0^T\<f_{2,x}(t),\xi^\va_t\>\,dL_{(t-a)^+} \notag \\
&+\EE \int_0^T\chi^0_\va (t)\,\de f_1(t)\,dt+\sR^1_\va , \label{e:cost0exp}
\end{align}
where, by \eqref{e:deltabound} and \eqref{e:xi0bound},
$$
|\sR^1_\va |\le \frac K2\,\EE \big[|\xi^\va_T|^2\big]
+\EE \int_0^T\frac K2|\xi^\va_t|^2\,dA_t+\EE \int_0^T2K\chi^0_\va (t)|\xi^\va_t|\,dt\le c\,\va^2 .
$$
On the other hand, in view of \eqref{e:xi0} and \eqref{e:xi0bound}, Lemma \ref{L:dual1} is
applicable to $Y=\xi^\va$ with $g_1(t)=\Pi_1(t)\xi^\va_t+\de b_1(t)\chi^0_\va (t)$, $g_2(t)=\Pi_2(t)\xi^\va_t$ and
$\psi^j_t=\Psi^j_t\xi^\va_t$. Since $p_T=-h_x(\bar x(T))$, we have by \eqref{e:dual1} and
\eqref{e:Hx} that
\begin{align*}
-\EE \big[\<h_x(\bar x(T)),\xi^\va_T\>\big]=&\ \EE \int_0^T\<f_{1,x}(t),\xi^\va_t\>\,dt
+\EE \int_0^T\<f_{2,x}(t),\xi^\va_t\>\,dL_{(t-a)^+}\\
&+\EE \int_0^T\chi^0_\va (t)\<p_t,\de b_1(t)\>\,dt+\sR^2_\va ,
\end{align*}
where
\begin{align*}
\sR^2_\va :=&\ \EE \int_0^T\big\<p_t,(\Pi_1(t)-b_{1,x}(t))\xi^\va_t\big\>\,dt
+\EE \int_0^T\big\<p_t,(\Pi_2(t)-b_{2,x}(t))\xi^\va_t\big\>\,dL_{(t-a)^+}\\
&+\EE \int_0^T\sum_{j=1}^d\big\<q^j_t,(\Psi^j_t-\si^j_x(t))\xi^\va_t\big\>\,dL_{(t-a)^+} .
\end{align*}
This together with \eqref{e:cost0exp} yields
$$
J(u^\va )-J(\bar u)+\EE \int_0^T\chi^0_\va (t)\big(\<p_t,\de b_1(t)\>-\de f_1(t)\big)\,dt
=\sR^1_\va -\sR^2_\va .
$$
By Hypothesis \ref{H:spike},
$$
\big|(\Pi_1(t)-b_{1,x}(t))\xi^\va_t\big|\le \frac K2|\xi^\va_t|^2+2K\chi^0_\va (t)|\xi^\va_t|
\qquad \hbox{and} \qquad
\Big(\sum_{j=1}^d\big|(\Psi^j_t-\si^j_x(t))\xi^\va_t\big|^2\Big)^{1/2}\le \frac K2|\xi^\va_t|^2 ,
$$
and $\big|(\Pi_2(t)-b_{2,x}(t))\xi^\va_t\big|\le \frac K2|\xi^\va_t|^2$.
Thus by the Cauchy--Schwarz inequality and \eqref{e:xi0bound},
$$
|\sR^2_\va |\le c\,\va^2\Big(\EE \int_0^T|p_t|^2\,dt\Big)^{1/2}
+c\,\va^{3/2}\Big(\EE \int_{t_0}^{t_0+\va}|p_t|^2\,dt\Big)^{1/2}
+c\,\va^2\Big(\EE \int_0^T\big(|p_t|^2+|q_t|^2\big)\,dL_{(t-a)^+}\Big)^{1/2}.
$$
Consequently, $\lim_{\va \to 0}\va^{-1}\big(|\sR^1_\va |+|\sR^2_\va |\big)=0$, which
establishes \eqref{e:expansion0}.
\end{proof}

We next perturb the control on a subset of $\{C=0\}$ that is small with respect to the measure
$dL_{(t-a)^+}$. For $r\ge 0$ and $\va \in (0,1]$, define
\begin{equation}\label{e:spikeA}
\chi_\va (t):=\1_{[r,r+\va )}\big(L_{(t-a)^+}\big) \qquad \hbox{and} \qquad
u^\va :=\bar u+(v-\bar u)\,\chi_\va \1_{\{C=0\}} .
\end{equation}
By Lemma \ref{L:split}(i), $u^\va \in \sU$. Since $\mu_2(\{C>0\})=0$, we have
$u^\va =\bar u+(v-\bar u)\chi_\va$ $\mu_2$-almost everywhere.
By \eqref{e:key} and \eqref{e:small}, for every $\om \in \Om$ and every Borel measurable function
$g:[0,T]\to [0,\infty ]$,
\begin{equation}\label{e:iota}
\int_0^T\chi_\va (t)\1_{\{C_t=0\}}g(t)\,dt=\ka \int_0^T\chi_\va (t)g(t)\,dL_{(t-a)^+} .
\end{equation}
In particular,
\begin{equation}\label{e:iota2}
\int_0^T\chi_\va (t)\,dL_{(t-a)^+}\le \va \qquad \hbox{and} \qquad
\int_0^T\chi_\va (t)\1_{\{C_t=0\}}\,dt\le \ka \va .
\end{equation}
Let $x^\va :=x^{u^\va}$ and $\xi^\va :=x^\va -\bar x$. Denote by $y^\va$ and $z^\va$ the
solutions of the linear equations
\begin{align}
dy^\va_t&=b_{1,x}(t)y^\va_t\,dt+b_{2,x}(t)y^\va_t\,dL_{(t-a)^+}
+\sum_{j=1}^d\big(\si^j_x(t)y^\va_t+\de \si^j(t)\chi_\va (t)\big)\,dX^j_t , \label{e:y} \\
dz^\va_t&=\Big(b_{1,x}(t)z^\va_t+\frac12b_{1,xx}(t)(y^\va_t,y^\va_t)+\de b_1(t)\chi_\va (t)\1_{\{C_t=0\}}\Big)\,dt
\notag \\
&\quad +\Big(b_{2,x}(t)z^\va_t+\frac12b_{2,xx}(t)(y^\va_t,y^\va_t)+\de b_2(t)\chi_\va (t)\Big)\,dL_{(t-a)^+} \notag \\
&\quad +\sum_{j=1}^d\Big(\si^j_x(t)z^\va_t+\frac12\si^j_{xx}(t)(y^\va_t,y^\va_t)
+\de \si^j_x(t)y^\va_t\,\chi_\va (t)\Big)\,dX^j_t \label{e:z}
\end{align}
with $y^\va_0=z^\va_0=0$. Their existence and uniqueness follow from Remark \ref{R:linear}.
As in Peng's method \cite{Peng}, the perturbations of $b_1$ and $b_2$ enter only the second-order
variational equation \eqref{e:z}, because by \eqref{e:iota2} they are of order $\va$ with respect to
$dt$ and to $dL_{(t-a)^+}$, respectively.

\begin{lemma}\label{L:variation}
For every integer $k\ge 1$ and every $\la \ge 0$, there is a constant $c>0$ so that for all
$\va \in (0,1]$,
\begin{align}
&\EE \Big[e^{\la A_T}\big(\norm{\xi^\va}^{2k}+\norm{y^\va}^{2k}\big)\Big]\le c\,\va^{k},
\label{e:var1} \\
&\EE \Big[e^{\la A_T}\big(\norm{\xi^\va -y^\va}^{2k}+\norm{z^\va}^{2k}\big)\Big]
\le c\,\va^{2k}, \label{e:var2} \\
&\EE \Big[e^{\la A_T}\norm{\xi^\va -y^\va -z^\va}^{2k}\Big]\le c\,\va^{3k}. \label{e:var3}
\end{align}
\end{lemma}

\begin{proof}
Each of the processes considered below satisfies an equation of the form \eqref{e:linear} with
initial value $0$ and with coefficients $\Pi_1,\Pi_2,\Psi^1,\dots ,\Psi^d$ bounded by $K$. We write $g_1$, $g_2$ and
$\psi$ for the corresponding inhomogeneous terms. By \eqref{e:moment2}, it suffices to bound, for
each integer $k\ge 1$ and each $\la \ge 0$, the quantity
\begin{equation}\label{e:quantity}
\EE \bigg[e^{\la A_T}\bigg(\Big(\int_0^T|g_1(t)|\,dt+\int_0^T|g_2(t)|\,dL_{(t-a)^+}\Big)^{2k}
+\Big(\int_0^T|\psi_t|^2\,dL_{(t-a)^+}\Big)^{k}\bigg)\bigg]
\end{equation}
by a constant multiple of the appropriate power of $\va$. In doing so, terms of $g_1$ containing
the factor $\chi_\va \1_{\{C=0\}}$ and terms of $\psi$ containing the factor $\chi_\va$ are estimated by the
two inequalities in \eqref{e:iota2}, and expectations of products of random variables are
estimated by the Cauchy--Schwarz inequality together with \eqref{e:statemoment}, Lemma
\ref{L:basic}(i) and the estimates that have already been established. The term $g_2$ is in each case given $\mu_2$-almost everywhere by the formula for $g_1$
with $b_2$, $\chi_\va$ and $\Pi_2$ in place of $b_1$, $\chi_\va \1_{\{C=0\}}$ and $\Pi_1$, and the bound for $|g_1(t)|$
holds for $|g_2(t)|$ with $\chi_\va$ in place of $\chi_\va \1_{\{C=0\}}$. By \eqref{e:iota2}, the bounds
obtained below for $\int_0^T|g_1(t)|\,dt$ hold for $\int_0^T|g_2(t)|\,dL_{(t-a)^+}$ with $\ka$ replaced by $1$
and $T$ replaced by $L_{T-a}$. We therefore write the formulas only for $g_1$ and $\psi$.

We first show \eqref{e:var1}. For $y^\va$, we have $g_1=0$ and $\psi =\de \si \,\chi_\va$. In the case of
$\xi^\va$, we have $g_1=\de b_1\,\chi_\va \1_{\{C=0\}}$ and, $\mu_2$-almost everywhere,
$\psi =\de \si \,\chi_\va$, with $\Pi_1(t):=\int_0^1b_{1,x}(t,\bar x(t)+\th \xi^\va_t,u^\va_t)\,d\th$
and $\Psi^j_t:=\int_0^1\si^j_x(t,\bar x(t)+\th \xi^\va_t,u^\va_t)\,d\th$. For both processes, by
\eqref{e:deltabound} and \eqref{e:iota2},
$$
\Big(\int_0^T|g_1(t)|\,dt\Big)^{2k}\le (2K\ka \va )^{2k}\big(1+\norm{\bar x}\big)^{2k}
\quad \hbox{and} \quad
\Big(\int_0^T|\psi_t|^2\,dL_{(t-a)^+}\Big)^k\le (2K)^{2k}\va^k\big(1+\norm{\bar x}\big)^{2k}.
$$
Hence \eqref{e:quantity} is bounded by $c\,\va^k$, which gives \eqref{e:var1}.

We next show \eqref{e:var2}. For $z^\va$, we have
$g_1=\frac12b_{1,xx}(t)(y^\va ,y^\va )+\de b_1\,\chi_\va \1_{\{C=0\}}$ and
$\psi =\frac12\si_{xx}(t)(y^\va ,y^\va )+\de \si_x(t)y^\va \,\chi_\va$, and so
$$
|g_1(t)|\le \frac K2|y^\va_t|^2+2K\chi_\va (t)\1_{\{C_t=0\}}\big(1+|\bar x(t)|\big) \qquad \hbox{and} \qquad
|\psi_t|\le \frac K2|y^\va_t|^2+2K\chi_\va (t)|y^\va_t| .
$$
The process $\xi^\va -y^\va$ satisfies \eqref{e:linear} with $\Pi_1=b_{1,x}(t)$,
$\Psi^j=\si^j_x(t)$ and, $\mu_2$-almost everywhere in the case of $\psi$,
\begin{align*}
g_1(t)&=b_1(t,\bar x(t)+\xi^\va_t,u^\va_t)-b_1(t,\bar x(t),u^\va_t)-b_{1,x}(t,\bar x(t),u^\va_t)\xi^\va_t
+\big(\de b_1(t)+\de b_{1,x}(t)\xi^\va_t\big)\chi_\va (t)\1_{\{C_t=0\}},\\
\psi_t&=\si (t,\bar x(t)+\xi^\va_t,u^\va_t)-\si (t,\bar x(t),u^\va_t)-\si_x(t)\xi^\va_t .
\end{align*}
Thus
$$
|g_1(t)|\le \frac K2|\xi^\va_t|^2+2K\chi_\va (t)\1_{\{C_t=0\}}\big(1+|\bar x(t)|+|\xi^\va_t|\big) \qquad
\hbox{and} \qquad |\psi_t|\le \frac K2|\xi^\va_t|^2+2K\chi_\va (t)|\xi^\va_t| .
$$
In both cases, \eqref{e:quantity} is bounded by $c\,\va^{2k}$ in view of \eqref{e:iota2} and
\eqref{e:var1}. This proves \eqref{e:var2}.

Finally, by the second-order Taylor expansion and Hypothesis \ref{H:spike}(iii), the process
$\xi^\va -y^\va -z^\va$ satisfies \eqref{e:linear} with $\Pi_1=b_{1,x}(t)$, $\Psi^j=\si^j_x(t)$ and,
$\mu_2$-almost everywhere in the case of $\psi$,
\begin{align*}
g_1(t)&=\frac12\Big(b_{1,xx}(t)(\xi^\va_t,\xi^\va_t)-b_{1,xx}(t)(y^\va_t,y^\va_t)\Big)
+\Big(\de b_{1,x}(t)\xi^\va_t+\frac12\de b_{1,xx}(t)(\xi^\va_t,\xi^\va_t)\Big)\chi_\va (t)\1_{\{C_t=0\}}
+\ze^0_t ,\\
\psi_t&=\frac12\Big(\si_{xx}(t)(\xi^\va_t,\xi^\va_t)-\si_{xx}(t)(y^\va_t,y^\va_t)\Big)
+\Big(\de \si_x(t)(\xi^\va_t-y^\va_t)
+\frac12\de \si_{xx}(t)(\xi^\va_t,\xi^\va_t)\Big)\chi_\va (t)+\ze_t ,
\end{align*}
where the remainders $\ze^0_t$ and $\ze_t$ satisfy $|\ze^0_t|+|\ze_t|\le K|\xi^\va_t|^3$. Consequently,
\begin{align*}
|g_1(t)|&\le K|\xi^\va_t-y^\va_t|\big(|\xi^\va_t|+|y^\va_t|\big)+K|\xi^\va_t|^3
+2K\chi_\va (t)\1_{\{C_t=0\}}\big(|\xi^\va_t|+|\xi^\va_t|^2\big),\\
|\psi_t|&\le K|\xi^\va_t-y^\va_t|\big(|\xi^\va_t|+|y^\va_t|\big)+K|\xi^\va_t|^3
+2K\chi_\va (t)\big(|\xi^\va_t-y^\va_t|+|\xi^\va_t|^2\big).
\end{align*}
By \eqref{e:iota2}, \eqref{e:var1} and \eqref{e:var2}, the quantity \eqref{e:quantity} is bounded
by $c\,\va^{3k}$. This proves \eqref{e:var3}.
\end{proof}

The following lemma gives the expansion of the cost functional to the first order in $\va$.

\begin{lemma}\label{L:spikeA}
Let $r\ge 0$, let $u^\va$ be defined by \eqref{e:spikeA}, and define
\begin{equation}\label{e:XiA}
\Xi_2(t):=\ka \big(\<p_t,\de b_1(t)\>-\de f_1(t)\big)+\<p_t,\de b_2(t)\>-\de f_2(t)
+\tr (q_t^\tp \de \si (t))+\frac12\tr (\de \si (t)^\tp P_t\,\de \si (t))
\end{equation}
for $t\in [0,T]$.
Then $\Xi_2$ is integrable with respect to $\mu_2$ and
\begin{equation}\label{e:expansionA}
\lim_{\va \to 0}\frac1\va \bigg|J(u^\va )-J(\bar u)
+\EE \int_0^T\chi_\va (t)\,\Xi_2(t)\,dL_{(t-a)^+}\bigg|=0.
\end{equation}
\end{lemma}

\begin{proof}
Recall that $p$, $q$ and $P$ are square integrable with respect to $\mu_2$. Thus the
integrability of $\Xi_2$ with respect to $\mu_2$ follows from \eqref{e:deltabound},
\eqref{e:statemoment} and the Cauchy--Schwarz inequality.

We first expand the cost functional. Note that
$$
f_1(t,x^\va (t),u^\va_t)-f_1(t,\bar x(t),\bar u_t)
=\de f_1(t)\chi_\va (t)\1_{\{C_t=0\}}+f_1(t,\bar x(t)+\xi^\va_t,u^\va_t)-f_1(t,\bar x(t),u^\va_t).
$$
We use the second-order Taylor expansions of $h$ at $\bar x(T)$ and of
$x\mapsto f_1(t,x,u^\va_t)$ at $\bar x(t)$, together with
$f_{1,x}(t,\bar x(t),u^\va_t)=f_{1,x}(t)+\de f_{1,x}(t)\chi_\va (t)\1_{\{C_t=0\}}$ and
$f_{1,xx}(t,\bar x(t),u^\va_t)=f_{1,xx}(t)+\de f_{1,xx}(t)\chi_\va (t)\1_{\{C_t=0\}}$. The function $f_2$ is treated in the same
way, with $\chi_\va$ in place of $\chi_\va \1_{\{C=0\}}$ and with $dL_{(t-a)^+}$ in place of $dt$. We
then replace $\xi^\va$
by $y^\va +z^\va$ in the first-order terms and by $y^\va$ in the second-order terms. By
\eqref{e:deltabound}, \eqref{e:iota2} and \eqref{e:var1}, the terms that contain both the factor
$\chi_\va$ and $\xi^\va$ are bounded by
$c\,\EE \big[\big(\norm{\xi^\va}+\norm{\xi^\va}^2\big)\int_0^T\chi_\va (t)\big(\1_{\{C_t=0\}}\,dt
+dL_{(t-a)^+}\big)\big]\le c\,\va^{3/2}$. Hence by Hypothesis \ref{H:spike}, Lemma \ref{L:variation} and the
Cauchy--Schwarz inequality,
\begin{align}
J(u^\va )-J(\bar u)=&\ \EE \Big[\<h_x(\bar x(T)),y^\va_T+z^\va_T\>
+\frac12\<h_{xx}(\bar x(T))y^\va_T,y^\va_T\>\Big] \notag \\
&+\EE \int_0^T\Big(\<f_{1,x}(t),y^\va_t+z^\va_t\>+\frac12\<f_{1,xx}(t)y^\va_t,y^\va_t\>
+\de f_1(t)\chi_\va (t)\1_{\{C_t=0\}}\Big)\,dt \notag \\
&+\EE \int_0^T\Big(\<f_{2,x}(t),y^\va_t+z^\va_t\>+\frac12\<f_{2,xx}(t)y^\va_t,y^\va_t\>
+\de f_2(t)\chi_\va (t)\Big)\,dL_{(t-a)^+}+\sR^1_\va , \label{e:costAexp}
\end{align}
where $|\sR^1_\va |\le c\,\va^{3/2}$.

We next use the duality relations. By Lemma \ref{L:variation} and \eqref{e:iota2}, Lemma
\ref{L:dual1} is applicable to $y^\va$ and to $z^\va$, and Lemma \ref{L:dual2} is applicable to
$y^\va$ with $g_1=g_2=0$ and $\psi^j=\de \si^j\chi_\va$. Note that for $y\in \RR^n$,
\begin{align*}
&\<p_t,b_{1,xx}(t)(y,y)\>-\<f_{1,xx}(t)y,y\>=\<H_{xx}(t)y,y\>, \\
&\<p_t,b_{2,xx}(t)(y,y)\>-\<f_{2,xx}(t)y,y\>+\sum_{j=1}^d\<q^j_t,\si^j_{xx}(t)(y,y)\>=\<G_{xx}(t)y,y\> .
\end{align*}
Thus we have from \eqref{e:dual1} and \eqref{e:dual2} that
\begin{align*}
\EE \big[\<p_T,y^\va_T+z^\va_T\>\big]=&\ \EE \int_0^T\Big(\<f_{1,x}(t),y^\va_t+z^\va_t\>
+\frac12\<p_t,b_{1,xx}(t)(y^\va_t,y^\va_t)\>+\<p_t,\de b_1(t)\>\chi_\va (t)\1_{\{C_t=0\}}\Big)\,dt \\
&+\EE \int_0^T\Big(\chi_\va (t)\big(\<p_t,\de b_2(t)\>+\tr \big(q_t^\tp \de \si (t)\big)\big)
+\frac12\<G_{xx}(t)y^\va_t,y^\va_t\>\Big)\,dL_{(t-a)^+} \\
&+\EE \int_0^T\Big(\<f_{2,x}(t),y^\va_t+z^\va_t\>
+\frac12\<f_{2,xx}(t)y^\va_t,y^\va_t\>\Big)\,dL_{(t-a)^+}+\sR^2_\va ,\\
\EE \big[\<P_Ty^\va_T,y^\va_T\>\big]=&-\EE \int_0^T\<H_{xx}(t)y^\va_t,y^\va_t\>\,dt
-\EE \int_0^T\<G_{xx}(t)y^\va_t,y^\va_t\>\,dL_{(t-a)^+} \\
&+\EE \int_0^T\chi_\va (t)\tr \big(\de \si (t)^\tp P_t\,\de \si (t)\big)\,dL_{(t-a)^+}+2\sR^3_\va ,
\end{align*}
where
\begin{align*}
\sR^2_\va &:=\EE \int_0^T\chi_\va (t)\sum_{j=1}^d\<q^j_t,\de \si^j_x(t)y^\va_t\>\,dL_{(t-a)^+} ,\\
\sR^3_\va &:=\EE \int_0^T\chi_\va (t)\sum_{j=1}^d\big\<P_t\si^j_x(t)y^\va_t+Q^j_ty^\va_t,
\de \si^j(t)\big\>\,dL_{(t-a)^+} .
\end{align*}
Substituting $h_x(\bar x(T))=-p_T$ and $h_{xx}(\bar x(T))=-P_T$ into \eqref{e:costAexp} and
using the last two identities, we find that the terms containing $y^\va +z^\va$ and the terms
that are quadratic in $y^\va$ cancel out. Moreover, by \eqref{e:iota},
$$
\EE \int_0^T\big(\<p_t,\de b_1(t)\>-\de f_1(t)\big)\chi_\va (t)\1_{\{C_t=0\}}\,dt
=\ka \,\EE \int_0^T\chi_\va (t)\big(\<p_t,\de b_1(t)\>-\de f_1(t)\big)\,dL_{(t-a)^+} .
$$
Therefore
\begin{equation}\label{e:remainders}
J(u^\va )-J(\bar u)+\EE \int_0^T\chi_\va (t)\,\Xi_2(t)\,dL_{(t-a)^+}=\sR^1_\va -\sR^2_\va -\sR^3_\va .
\end{equation}

It remains to estimate $\sR^2_\va$ and $\sR^3_\va$. Since $\int_0^T\chi_\va (t)\,dL_{(t-a)^+}\le \va$,
we have
$$
\int_0^T\chi_\va (t)\big(|q_t|+|Q_t|\big)\,dL_{(t-a)^+}
\le (2\va )^{1/2}\Big(\int_0^T\chi_\va (t)\big(|q_t|^2+|Q_t|^2\big)\,dL_{(t-a)^+}\Big)^{1/2}
$$
and $\int_0^T\chi_\va (t)|P_t|\,dL_{(t-a)^+}\le \va \,\norm{P}$.
Hence by \eqref{e:deltabound}, the Cauchy--Schwarz inequality, \eqref{e:var1} and Proposition
\ref{P:adjoint},
$$
|\sR^2_\va |+|\sR^3_\va |
\le c\,\va \Big(\EE \int_0^T\chi_\va (t)\big(|q_t|^2+|Q_t|^2\big)\,dL_{(t-a)^+}\Big)^{1/2}+c\,\va^{3/2}.
$$
For every $(t,\om )\in [0,T]\times \Om$,
$\lim_{\va \to 0}\chi_\va (t)=\1_{\{r\}}\big(L_{(t-a)^+}\big)$, and
$\int_0^T\1_{\{r\}}\big(L_{(t-a)^+}\big)\,dL_{(t-a)^+}=0$ by \eqref{e:small}. Thus by the dominated convergence theorem
applied to the measure $\mu_2$,
$$
\lim_{\va \to 0}\EE \int_0^T\chi_\va (t)\big(|q_t|^2+|Q_t|^2\big)\,dL_{(t-a)^+}=0.
$$
Consequently,
$\lim_{\va \to 0}\va^{-1}\big(|\sR^1_\va |+|\sR^2_\va |+|\sR^3_\va |\big)=0$, and so
\eqref{e:expansionA} follows from \eqref{e:remainders}.
\end{proof}

We are now in a position to prove Theorem \ref{T:SMP}.

\medskip

\noindent {\bf Proof of Theorem \ref{T:SMP}.} Since $\bar u$ is optimal,
$J(u)-J(\bar u)\ge 0$ for every $u\in \sU$. Let $v\in \sU$, and let $\de b_1$, $\de b_2$, $\de \si$, $\de f_1$ and
$\de f_2$ be defined by \eqref{e:delta}.

We first consider the set $\{C>0\}$. Define
$\Xi_1(t):=\1_{\{C_t>0\}}\big(\<p_t,\de b_1(t)\>-\de f_1(t)\big)$ for $t\in [0,T]$. It is integrable
with respect to $\mu_1$ by \eqref{e:deltabound}, \eqref{e:statemoment} and Proposition
\ref{P:adjoint}. Thus by the Fubini theorem, $t\mapsto \EE [\Xi_1(t)]$ is an integrable function on
$[0,T]$. It follows from Lemma \ref{L:spike0} and the optimality of $\bar u$ that for every $t_0\in [0,T)$,
$$
\limsup_{\va \to 0}\frac1\va \int_{t_0}^{t_0+\va}\EE [\Xi_1(t)]\,dt\le 0.
$$
By the Lebesgue differentiation theorem, this implies that $\EE [\Xi_1(t)]\le 0$ for
Lebesgue-almost every $t\in [0,T]$, and hence $\int \Xi_1\,d\mu_1\le 0$. Now let $\La \in \sP'$. By Lemma
\ref{L:split}(i), $\bar u+(v-\bar u)\1_\La$ is an admissible control. Replacing $v$ by this
control amounts to replacing $\de b_1$, $\de f_1$ and $\Xi_1$ by $\1_\La \de b_1$, $\1_\La \de f_1$ and
$\1_\La \Xi_1$, respectively. Therefore
\begin{equation}\label{e:int0}
\int_\La \Xi_1\,d\mu_1\le 0 \qquad \hbox{for every } \La \in \sP'.
\end{equation}

We next consider the set $\{C=0\}$. Let $\Xi_2$ be defined by \eqref{e:XiA} and let $\tau_\rho$ be
as in Lemma \ref{L:timechange}. Since $\rho \mapsto \tau_\rho (\om )$ is right continuous, the
map $(\rho ,\om )\mapsto \tau_\rho (\om )$ is measurable on
$\{(\rho ,\om ):0\le \rho <L_{T-a}(\om )\}$. Thus by \eqref{e:timechange} and the Fubini theorem,
the function $\varpi(\rho ):=\EE \big[\Xi_2(\tau_\rho)\1_{\{\rho <L_{T-a}\}}\big]$ is well
defined for Lebesgue-almost every $\rho \ge 0$, is integrable on $[0,\infty )$, and satisfies
$$
\EE \int_0^T\chi_\va (t)\,\Xi_2(t)\,dL_{(t-a)^+}=\int_r^{r+\va}\varpi(\rho )\,d\rho
\qquad \hbox{and} \qquad \int \Xi_2\,d\mu_2=\int_0^\infty \varpi(\rho )\,d\rho .
$$
It follows from Lemma \ref{L:spikeA} and the optimality of $\bar u$ that for every $r\ge 0$,
$$
\limsup_{\va \to 0}\frac1\va \int_r^{r+\va}\varpi(\rho )\,d\rho \le 0.
$$
By the Lebesgue differentiation theorem again, $\varpi(r)\le 0$ for Lebesgue-almost every
$r\ge 0$, and hence $\int \Xi_2\,d\mu_2\le 0$. Replacing $v$ by $\bar u+(v-\bar u)\1_\La$ with
$\La \in \sP'$ amounts to multiplying $\de b_1$, $\de b_2$, $\de f_1$, $\de f_2$, $\de \si$ and
$\Xi_2$ by $\1_\La$. Therefore
\begin{equation}\label{e:intA}
\int_\La \Xi_2\,d\mu_2\le 0 \qquad \hbox{for every } \La \in \sP'.
\end{equation}

Note that $\de b_1$, $\de b_2$, $\de f_1$, $\de f_2$, $\de \si$ and $\1_{\{C=0\}}$ are $\sP'$-measurable, that $\de b_1$ and
$\de b_2$ are square integrable with respect to $\mu_1$ and with respect to $\mu_2$, and that $\de \si$ and
$\de \si \,\de \si^\tp$ are square integrable with respect to $\mu_2$. Hence by the definition
\eqref{e:proj} of the projections,
\begin{align*}
\EE_{\mu_1}\big[\Xi_1\,\big|\,\sP'\big]&=\1_{\{C>0\}}\big(\<\wt p_1,\de b_1\>-\de f_1\big) ,\\
\EE_{\mu_2}\big[\Xi_2\,\big|\,\sP'\big]&=\ka \big(\<\wt p_2,\de b_1\>-\de f_1\big)+\<\wt p_2,\de b_2\>-\de f_2
+\tr \big(\wt q^{\,\tp}\de \si \big)+\frac12\tr \big(\de \si^\tp \wt P\,\de \si \big).
\end{align*}
By \eqref{e:int0} and \eqref{e:intA}, the first function is non-positive $\mu_1$-almost
everywhere and the second one is non-positive $\mu_2$-almost everywhere. When $v$ is the
constant control $v_t\equiv u$ for some $u\in U$, the first function is
$\1_{\{C_t>0\}}\De_uH(t,\wt p_1(t))$ and the second one is the left-hand side of \eqref{e:SMP2}.

Let $U_0$ be a countable dense subset of $U$. For each $u\in U_0$, the constant control
$v_t\equiv u$ is admissible, and so by the above, for $\mu_1$-almost every $(t,\om )$ with $C_t(\om )>0$,
the inequality in \eqref{e:SMP1} holds for every $u\in U_0$, and for $\mu_2$-almost every $(t,\om )$, the
inequality in \eqref{e:SMP2} holds for every $u\in U_0$. Since $b_1$, $b_2$, $\si$, $f_1$ and $f_2$ are
continuous in $u$, both inequalities then hold for every $u\in U$. This completes the proof of the
theorem. \qed

\subsection{Convex variation}\label{S:5.2}

In this subsection, we assume that Hypothesis \ref{H:convex} holds; in particular, the control
domain $U$ is convex. Let $\bar u,w\in \sU$ and $v:=w-\bar u$. For $\va \in (0,1]$,
$\bar u+\va v$ is an admissible control. Let $\bar x:=x^{\bar u}$,
$x^\va :=x^{\bar u+\va v}$ and $x^{1,\va}:=(x^\va -\bar x)/\va$, and denote by $x^{(1)}$ the
unique solution (see Remark \ref{R:linear}) of the first-order variational equation
\begin{equation}\label{e:x1}
dx^{(1)}_t=\big(b_{1,x}(t)x^{(1)}_t+b_{1,u}(t)v_t\big)\,dt+\big(b_{2,x}(t)x^{(1)}_t+b_{2,u}(t)v_t\big)\,dL_{(t-a)^+}
+\sum_{j=1}^d\big(\si^j_x(t)x^{(1)}_t+\si^j_u(t)v_t\big)\,dX^j_t
\end{equation}
with $x^{(1)}_0=0$. For
$\varphi \in \{b_1,b_2,\si^1,\dots ,\si^d,f_1,f_2\}$, define
\begin{equation}\label{e:average}
\varphi^\va_x(t):=\int_0^1\varphi_x\big(t,\bar x(t)+\th \va x^{1,\va}_t,
\bar u_t+\th \va v_t\big)\,d\th ,
\end{equation}
where $\th \in [0,1]$ is an integration variable, and define $\varphi^\va_u(t)$ in the same way
with $\varphi_u$ in place of $\varphi_x$; for $\varphi =\si^j$ we write $\si^{j,\va}_x(t)$ and
$\si^{j,\va}_u(t)$, and for $\varphi =b_2$ and $\varphi =f_2$ we write $b^\va_{2,x}(t)$,
$b^\va_{2,u}(t)$, $f^\va_{2,x}(t)$ and $f^\va_{2,u}(t)$.

\begin{lemma}\label{L:x1}
For every integer $k\ge 1$ and every $\la \ge 0$,
\begin{equation}\label{e:x1bound}
\sup_{\va \in (0,1]}\EE \Big[e^{\la A_T}\big(\norm{x^{1,\va}}^{2k}+\norm{x^{(1)}}^{2k}\big)\Big]
<\infty \qquad \hbox{and} \qquad
\lim_{\va \to 0}\EE \Big[e^{\la A_T}\norm{x^{1,\va}-x^{(1)}}^{2k}\Big]=0.
\end{equation}
\end{lemma}

\begin{proof}
By Hypothesis \ref{H:convex}, the derivatives $b_{1,x}$, $b_{1,u}$, $b_{2,x}$, $b_{2,u}$, $\si_x$ and $\si_u$ are bounded by
$K$ and are continuous in $(x,u)$. Note that
$$
dx^{1,\va}_t=\big(b^\va_{1,x}(t)x^{1,\va}_t+b^\va_{1,u}(t)v_t\big)\,dt
+\big(b^\va_{2,x}(t)x^{1,\va}_t+b^\va_{2,u}(t)v_t\big)\,dL_{(t-a)^+}
+\sum_{j=1}^d\big(\si^{j,\va}_x(t)x^{1,\va}_t+\si^{j,\va}_u(t)v_t\big)\,dX^j_t
$$
with $x^{1,\va}_0=0$.
Thus $x^{1,\va}$ satisfies \eqref{e:linear} with $g_1=b^\va_{1,u}v$, $g_2=b^\va_{2,u}v$ and $\psi^j=\si^{j,\va}_uv$, which
are bounded by $K|v|$. Hence the bound for $x^{1,\va}$ in \eqref{e:x1bound}, uniformly in
$\va \in (0,1]$, follows from \eqref{e:moment2}, the Cauchy--Schwarz inequality, Lemma
\ref{L:basic}(i) and \eqref{e:admissible}. The bound for $x^{(1)}$ is obtained in the same way.

We next show the convergence. The process $x^{1,\va}-x^{(1)}$ satisfies \eqref{e:linear} with
initial value $0$, $\Pi_1=b^\va_{1,x}$, $\Pi_2=b^\va_{2,x}$, $\Psi^j=\si^{j,\va}_x$ and the inhomogeneous terms
$g^\va_1$, $g^\va_2$ and $\psi^{j,\va}$, where
\begin{align*}
g^\va_1(t)&:=\big(b^\va_{1,x}(t)-b_{1,x}(t)\big)x^{(1)}_t+\big(b^\va_{1,u}(t)-b_{1,u}(t)\big)v_t ,\\
\psi^{j,\va}_t&:=\big(\si^{j,\va}_x(t)-\si^j_x(t)\big)x^{(1)}_t
+\big(\si^{j,\va}_u(t)-\si^j_u(t)\big)v_t ,
\end{align*}
and $g^\va_2$ is defined as $g^\va_1$ with $b_2$ in place of $b_1$.
Clearly, $|g^\va_1(t)|+|g^\va_2(t)|+|\psi^\va_t|\le 6K\big(|x^{(1)}_t|+|v_t|\big)$, where
$\psi^\va :=(\psi^{1,\va},\dots ,\psi^{d,\va})$. By \eqref{e:moment2}, with $\ga$ being the constant in
Lemma \ref{L:moment}, it suffices to show that
\begin{equation}\label{e:x1conv}
\lim_{\va \to 0}\EE \bigg[e^{(\la +\ga )A_T}\bigg(\Big(\int_0^T|g^\va_1(t)|\,dt+\int_0^T|g^\va_2(t)|\,dL_{(t-a)^+}\Big)^{2k}
+\Big(\int_0^T|\psi^{\va}_t|^2\,dL_{(t-a)^+}\Big)^{k}\bigg)\bigg]=0.
\end{equation}
Let $\{\va_i;i\ge 1\}\subset (0,1]$ be any sequence with $\lim_{i\to \infty}\va_i=0$. Since
$x^{\va}-\bar x=\va x^{1,\va}$, the first assertion in \eqref{e:x1bound} implies that
$\lim_{i\to \infty}\EE \big[\norm{x^{\va_i}-\bar x}^2\big]=0$. Hence there is a subsequence,
still denoted by $\{\va_i\}$, along which $\norm{x^{\va_i}-\bar x}$ converges to $0$
$\PP$-almost surely. The derivatives of $b_1$, $b_2$ and $\si$ are continuous in $(x,u)$, and so we have
$\PP$-almost surely that $\lim_{i\to \infty}g^{\va_i}_1(t)=0$, $\lim_{i\to \infty}g^{\va_i}_2(t)=0$ and
$\lim_{i\to \infty}\psi^{\va_i}_t=0$ for every $t\in [0,T]$. By the dominated convergence theorem,
applied first to the integrals over $[0,T]$ for each fixed $\om$ and then to the expectation,
\eqref{e:x1conv} holds along this subsequence; the dominating random variable is integrable by
the first assertion in \eqref{e:x1bound} and \eqref{e:admissible}. Since the sequence
$\{\va_i\}$ is arbitrary, this proves \eqref{e:x1conv}.
\end{proof}

\begin{lemma}\label{L:J1}
Let $(p,q)$ be the solution of \eqref{e:adj1}. Then the limit
$$
J^{(1)}(\bar u;v):=\lim_{\va \to 0}\frac{J(\bar u+\va v)-J(\bar u)}{\va}
$$
exists, and
\begin{align}
J^{(1)}(\bar u;v)&=\EE \bigg[\int_0^T\big(\<f_{1,x}(t),x^{(1)}_t\>+\<f_{1,u}(t),v_t\>\big)\,dt \notag \\
&\qquad +\int_0^T\big(\<f_{2,x}(t),x^{(1)}_t\>+\<f_{2,u}(t),v_t\>\big)\,dL_{(t-a)^+}
+\<h_x(\bar x(T)),x^{(1)}_T\>\bigg] \label{e:J1a} \\
&=-\EE \int_0^T\<H_u(t),v_t\>\,dt-\EE \int_0^T\<G_u(t),v_t\>\,dL_{(t-a)^+} , \label{e:J1b}
\end{align}
where $H_u(t)=b_{1,u}(t)^\tp p_t-f_{1,u}(t)$ and $G_u(t)=b_{2,u}(t)^\tp p_t-f_{2,u}(t)+\sum_{j=1}^d\si^j_u(t)^\tp q^j_t$.
\end{lemma}

\begin{proof}
Let $f^\va_{1,x}(t)$, $f^\va_{1,u}(t)$, $f^\va_{2,x}(t)$ and $f^\va_{2,u}(t)$ be defined by \eqref{e:average}, and let
$h^\va_x:=\int_0^1h_x\big(\bar x(T)+\th \va x^{1,\va}_T\big)\,d\th$. Then
\begin{align*}
\frac{J(\bar u+\va v)-J(\bar u)}{\va}
=\EE \bigg[&\int_0^T\big(\<f^\va_{1,x}(t),x^{1,\va}_t\>+\<f^\va_{1,u}(t),v_t\>\big)\,dt\\
&+\int_0^T\big(\<f^\va_{2,x}(t),x^{1,\va}_t\>+\<f^\va_{2,u}(t),v_t\>\big)\,dL_{(t-a)^+}
+\<h^\va_x,x^{1,\va}_T\>\bigg].
\end{align*}
By Hypothesis \ref{H:convex}(ii),
$$
|f^\va_{1,x}(t)|+|f^\va_{1,u}(t)|\le K\big(1+|\bar x(t)|+|\bar u_t|+|x^{1,\va}_t|+|v_t|\big)
\qquad \hbox{and} \qquad |h^\va_x|\le K\big(1+|\bar x(T)|+|x^{1,\va}_T|\big).
$$
The first bound also holds for $|f^\va_{2,x}(t)|+|f^\va_{2,u}(t)|$. The terms with $f_2$ are treated
below in the same way as the terms with $f_1$, with $\mu_2$ in place of $\mu_1$.
Write $\<f^\va_{1,x}(t),x^{1,\va}_t\>=\<f^\va_{1,x}(t),x^{1,\va}_t-x^{(1)}_t\>+\<f^\va_{1,x}(t),x^{(1)}_t\>$,
and decompose $\<h^\va_x,x^{1,\va}_T\>$ in the same way. By the Cauchy--Schwarz inequality and
\eqref{e:x1bound}, the terms containing $x^{1,\va}-x^{(1)}$ converge to $0$ in $L^1(\mu_1)$ and
in $L^1(\PP )$, respectively, as $\va \to 0$. For the remaining terms, we argue as in the proof
of Lemma \ref{L:x1}. Along a suitable subsequence of any sequence $\{\va_i\}$ decreasing to
$0$, they converge pointwise to $\<f_{1,x}(t),x^{(1)}_t\>$, $\<f_{1,u}(t),v_t\>$ and
$\<h_x(\bar x(T)),x^{(1)}_T\>$ by the continuity of $f_{1,x}$, $f_{1,u}$ and $h_x$, and they are
uniformly integrable by \eqref{e:x1bound}, \eqref{e:statemoment} and \eqref{e:admissible}. Hence
they converge in $L^1(\mu_1)$ and in $L^1(\PP )$, respectively. This proves \eqref{e:J1a}.

For \eqref{e:J1b}, note that by \eqref{e:x1bound} and \eqref{e:admissible}, Lemma
\ref{L:dual1} is applicable to $Y=x^{(1)}$ with $g_1=b_{1,x}x^{(1)}+b_{1,u}v$, $g_2=b_{2,x}x^{(1)}+b_{2,u}v$ and
$\psi^j=\si^j_xx^{(1)}+\si^j_uv$. Since $p_T=-h_x(\bar x(T))$, we have by \eqref{e:dual1} and
\eqref{e:Hx} that
\begin{align*}
-\EE \big[\<h_x(\bar x(T)),x^{(1)}_T\>\big]
=&\ \EE \int_0^T\big(\<f_{1,x}(t),x^{(1)}_t\>+\<p_t,b_{1,u}(t)v_t\>\big)\,dt\\
&+\EE \int_0^T\Big(\<f_{2,x}(t),x^{(1)}_t\>+\<p_t,b_{2,u}(t)v_t\>
+\sum_{j=1}^d\<q^j_t,\si^j_u(t)v_t\>\Big)\,dL_{(t-a)^+} .
\end{align*}
Substituting this into \eqref{e:J1a} yields \eqref{e:J1b}.
\end{proof}

The following theorem is the stochastic maximum principle for a convex control domain.

\begin{theorem}\label{T:convex}
Suppose that Hypothesis \ref{H:convex} holds. Let $\bar u\in \sU$ be such that
$J^{(1)}(\bar u;w-\bar u)\ge 0$ for every $w\in \sU$; this is the case in particular when
$\bar u$ is optimal. Denote by $(p,q)$ the solution of \eqref{e:adj1}, and let $\wt p_1$,
$\wt p_2$ and $\wt q$ be defined by \eqref{e:proj}. Then the following hold.
\begin{enumerate}
\item[\rm (i)] For $\mu_1$-almost every $(t,\om )$ with $C_t(\om )>0$ and every $u\in U$,
\begin{equation}\label{e:convex1}
\big\<b_{1,u}(t)^\tp \wt p_1(t)-f_{1,u}(t),\,u-\bar u_t\big\>\le 0.
\end{equation}
\item[\rm (ii)] For $\mu_2$-almost every $(t,\om )$ and every $u\in U$,
\begin{equation}\label{e:convex2}
\Big\<\ka \big(b_{1,u}(t)^\tp \wt p_2(t)-f_{1,u}(t)\big)+b_{2,u}(t)^\tp \wt p_2(t)-f_{2,u}(t)+\sum_{j=1}^d\si^j_u(t)^\tp \wt q^{\,j}_t,\,
u-\bar u_t\Big\>\le 0.
\end{equation}
\end{enumerate}
\end{theorem}

\begin{proof}
If $\bar u$ is optimal, then $J(\bar u+\va (w-\bar u))\ge J(\bar u)$ for every $w\in \sU$ and
$\va \in (0,1]$, and so $J^{(1)}(\bar u;w-\bar u)\ge 0$.

Let $w\in \sU$ and $\La \in \sP'$. By Lemma \ref{L:split}(i), both
$\bar u+(w-\bar u)\1_{\La \cap \{C>0\}}$ and $\bar u+(w-\bar u)\1_{\La \cap \{C=0\}}$ are
admissible controls. It follows from Lemma \ref{L:Gamma}(ii) that $\mu_2(\{C>0\})=0$ and
$\int_{\La \cap \{C=0\}}g\,d\mu_1=\ka \int_\La g\,d\mu_2$ for every function $g$ that is integrable
with respect to both $\mu_1$ and $\mu_2$. Thus applying \eqref{e:J1b} with these two controls in
place of $w$ gives
$$
\int_{\La \cap \{C>0\}}\<H_u(t),w_t-\bar u_t\>\,d\mu_1\le 0 \qquad \hbox{and} \qquad
\int_\La \<\ka H_u(t)+G_u(t),w_t-\bar u_t\>\,d\mu_2\le 0.
$$
The processes $b_{1,u}(t)$, $b_{2,u}(t)$, $f_{1,u}(t)$, $f_{2,u}(t)$, $\si_u(t)$, $\1_{\{C=0\}}$ and $w-\bar u$ are $\sP'$-measurable,
and $w-\bar u$ is square integrable with respect to $\mu_1$ and with respect to $\mu_2$. Hence
by \eqref{e:proj},
\begin{align*}
\EE_{\mu_1}\big[\1_{\{C>0\}}\<H_u,w-\bar u\>\,\big|\,\sP'\big]
&=\1_{\{C>0\}}\big\<b_{1,u}^\tp \wt p_1-f_{1,u},w-\bar u\big\>,\\
\EE_{\mu_2}\big[\<\ka H_u+G_u,w-\bar u\>\,\big|\,\sP'\big]
&=\Big\<\ka \big(b_{1,u}^\tp \wt p_2-f_{1,u}\big)+b_{2,u}^\tp \wt p_2-f_{2,u}+\sum_{j=1}^d(\si^j_u)^\tp \wt q^{\,j},
w-\bar u\Big\>.
\end{align*}
Consequently, the first function is non-positive $\mu_1$-almost everywhere and the second one
is non-positive $\mu_2$-almost everywhere. We apply this to the constant controls
$w_t\equiv u$ with $u$ in a countable dense subset of $U$. Since the left-hand sides of \eqref{e:convex1} and
\eqref{e:convex2} are continuous in $u$, the assertions (i) and (ii) follow.
\end{proof}

\begin{remark}\label{R:convex} \rm
\begin{enumerate}
\item[(i)] When $U$ is open, conditions \eqref{e:convex1} and \eqref{e:convex2} are equivalent
to
$$
H_u\big(t,\bar x(t),\bar u_t,\wt p_1(t)\big)=0 \qquad \mu_1\hbox{-almost everywhere on } \{C>0\}
$$
and
$$
\ka H_u\big(t,\bar x(t),\bar u_t,\wt p_2(t)\big)+G_u\big(t,\bar x(t),\bar u_t,\wt p_2(t),\wt q_t\big)=0
\qquad \mu_2\hbox{-almost everywhere},
$$
where $H_u$ and $G_u$ are the gradients of $H$ and $G$ in $u$.

\item[(ii)] Suppose that $\ka >0$. Then Lemma \ref{L:density} shows that the two conditions in (i) are equivalent to the
single condition
$$
H_u\big(t,\bar x(t),\bar u_t,\wt p_1(t)\big)+\ka^{-1}\1_{\{C_t=0\}}\,G_u\big(t,\bar x(t),\bar u_t,\wt p_1(t),\wt q_t\big)=0
\qquad \mu_1\hbox{-almost everywhere}.
$$
When $\ka =0$, the two conditions in (i) hold with respect to mutually singular
measures.
\end{enumerate}
\end{remark}

\subsection{Formulation with a single measure}\label{S:5.3}

The two conditions in each of Theorems \ref{T:SMP} and \ref{T:convex} can be combined into a
single condition with respect to the measure $\mu=\mu_1+\mu_2$ defined in
\eqref{e:measures}.

\begin{lemma}\label{L:density}
\begin{enumerate}
\item[\rm (i)] The measures $\mu_1$ and $\mu_2$ are absolutely continuous with respect to $\mu$, and
\begin{equation}\label{e:density}
\frac{d\mu_1}{d\mu}=\1_{\{C>0\}}+\frac{\ka}{1+\ka}\1_{\{C=0\}} \qquad \hbox{and} \qquad
\frac{d\mu_2}{d\mu}=\frac{1}{1+\ka}\1_{\{C=0\}} .
\end{equation}
\item[\rm (ii)] Suppose that $g$ is a $\mu$-integrable function and
$\wh g:=\EE_\mu \big[g\,\big|\,\sP'\big]$. Then
$\EE_{\mu_1}\big[g\,\big|\,\sP'\big]=\wh g$ $\mu_1$-almost everywhere and
$\EE_{\mu_2}\big[g\,\big|\,\sP'\big]=\wh g$ $\mu_2$-almost everywhere.
\item[\rm (iii)] If $\ka >0$, then $\wt p_1=\wt p_2$ $\mu_2$-almost everywhere.
\end{enumerate}
\end{lemma}

\begin{proof}
(i) Let $D\in \sB ([0,T])\otimes \sA$. By Lemma \ref{L:Gamma}, $\mu_2(D\cap \{C>0\})=0$ and
$\mu_1(D\cap \{C=0\})=\ka \mu_2(D)$. Thus
$\mu(D\cap \{C=0\})=\mu_1(D\cap \{C=0\})+\mu_2(D\cap \{C=0\})=(1+\ka )\mu_2(D)$, and so
$\mu_2(D)=(1+\ka )^{-1}\mu (D\cap \{C=0\})$. Moreover, $\mu(D\cap \{C>0\})=\mu_1(D\cap \{C>0\})$, and
hence
$$
\mu_1(D)=\mu(D\cap \{C>0\})+\frac{\ka}{1+\ka}\,\mu(D\cap \{C=0\}) .
$$

(ii) By (i), $g$ is integrable with respect to $\mu_1$ and with respect to $\mu_2$. Let
$\La \in \sP'$. By \eqref{e:density}, the density $d\mu_1/d\mu$ is bounded and $\sP'$-measurable, and so
$$
\int_\La g\,d\mu_1=\int_\La g\,\frac{d\mu_1}{d\mu}\,d\mu=\int_\La \wh g\,\frac{d\mu_1}{d\mu}\,d\mu
=\int_\La \wh g\,d\mu_1 .
$$
The function $\wh g$ is $\sP'$-measurable, and it is $\mu_1$-integrable because $\mu_1\le \mu$. Hence
$\EE_{\mu_1}\big[g\,\big|\,\sP'\big]=\wh g$ $\mu_1$-almost everywhere. The proof for $\mu_2$ is the same.

(iii) By Proposition \ref{P:adjoint}, $p$ is $\mu$-integrable. Let
$\wh p:=\EE_\mu \big[p\,\big|\,\sP'\big]$. By (ii), $\wt p_1=\wh p$ $\mu_1$-almost everywhere
and $\wt p_2=\wh p$ $\mu_2$-almost everywhere. When $\ka >0$, every $\mu_1$-null subset of
$\{C=0\}$ is $\mu_2$-null by Lemma \ref{L:Gamma}(ii). Since $\mu_2(\{C>0\})=0$, we conclude that
$\wt p_1=\wt p_2$ $\mu_2$-almost everywhere.
\end{proof}

\begin{corollary}\label{C:single}
Let $\bar u\in \sU$ and $\bar x:=x^{\bar u}$.
\begin{enumerate}
\item[\rm (i)] Suppose that Hypothesis \ref{H:spike} holds. Let $(p,q)$ and $(P,Q)$ be the solutions
of \eqref{e:adj1} and \eqref{e:adj2}, respectively, and define
\begin{equation}\label{e:projV}
\wh p:=\EE_\mu \big[p\,\big|\,\sP'\big], \qquad
\wh q:=\EE_\mu \big[\1_{\{C=0\}} q\,\big|\,\sP'\big] \qquad \hbox{and} \qquad
\wh P:=\EE_\mu \big[\1_{\{C=0\}} P\,\big|\,\sP'\big].
\end{equation}
Then the conclusions (i) and (ii) of Theorem \ref{T:SMP} hold if and only if for $\mu$-almost every
$(t,\om )$ and every $u\in U$,
\begin{equation}\label{e:single1}
\big(\1_{\{C_t>0\}}+\ka \1_{\{C_t=0\}}\big)\De_uH(t,\wh p_t)+\1_{\{C_t=0\}}\Big(\De_uG(t,\wh p_t,\wh q_t)
+\frac12\tr \big(\De_u\si (t)^\tp \wh P_t\,\De_u\si (t)\big)\Big)\le 0.
\end{equation}
In particular, \eqref{e:single1} holds when $\bar u$ is an optimal control.
\item[\rm (ii)] Suppose that Hypothesis \ref{H:convex} holds. Let $(p,q)$ be the solution of
\eqref{e:adj1}, and let $\wh p$ and $\wh q$ be defined as in \eqref{e:projV}. Then the conclusions (i)
and (ii) of Theorem \ref{T:convex} hold if and only if for $\mu$-almost every $(t,\om )$ and every $u\in U$,
\begin{align}
\Big\<&\big(\1_{\{C_t>0\}}+\ka \1_{\{C_t=0\}}\big)\big(b_{1,u}(t)^\tp \wh p_t-f_{1,u}(t)\big) \notag \\
&+\1_{\{C_t=0\}}\Big(b_{2,u}(t)^\tp \wh p_t-f_{2,u}(t)+\sum_{j=1}^d\si^j_u(t)^\tp \wh q^{\,j}_t\Big),\,u-\bar u_t\Big\>\le 0. \label{e:single2}
\end{align}
In particular, \eqref{e:single2} holds when $J^{(1)}(\bar u;w-\bar u)\ge 0$ for every
$w\in \sU$.
\end{enumerate}
\end{corollary}

\begin{proof}
By Lemma \ref{L:Gamma}(ii), for every $D\in \sB ([0,T])\otimes \sA$,
\begin{equation}\label{e:nullsets}
\mu(D\cap \{C>0\})=\mu_1(D\cap \{C>0\}) \qquad \hbox{and} \qquad
\mu(D\cap \{C=0\})=(1+\ka )\mu_2(D).
\end{equation}
The functions $p$, $\1_{\{C=0\}} q$ and, in the case of (i), $\1_{\{C=0\}} P$ are $\mu$-integrable by
Proposition \ref{P:adjoint} and Lemma \ref{L:density}(i). Since $\1_{\{C=0\}} q=q$ and $\1_{\{C=0\}} P=P$ $\mu_2$-almost everywhere, it
follows from Lemma \ref{L:density}(ii) that $\wh p=\wt p_1$ $\mu_1$-almost everywhere, and that
$\wh p=\wt p_2$, $\wh q=\wt q$ and $\wh P=\wt P$ $\mu_2$-almost everywhere.

(i) By the above, the left-hand side of \eqref{e:single1} is equal to that of \eqref{e:SMP1} for
$\mu_1$-almost every $(t,\om )$ with $C_t(\om )>0$ and every $u\in U$, and it is equal to that of
\eqref{e:SMP2} for $\mu_2$-almost every $(t,\om )$ and every $u\in U$. Hence the equivalence follows from
\eqref{e:nullsets}. The last assertion follows from Theorem \ref{T:SMP}.

(ii) The proof is the same as that of (i), without $\wh P$ and with \eqref{e:convex1}, \eqref{e:convex2},
\eqref{e:single2} and Theorem \ref{T:convex} in place of \eqref{e:SMP1}, \eqref{e:SMP2},
\eqref{e:single1} and Theorem \ref{T:SMP}, respectively.
\end{proof}

\begin{remark}\label{R:single} \rm
\begin{enumerate}
\item[(i)] When $\ka >0$, dividing \eqref{e:single1} by $\ka$ on $\{C=0\}$ gives the condition in Remark
\ref{R:SMP}(iii). If $\ka =0$, then \eqref{e:single1} reduces to \eqref{e:SMP1} on $\{C>0\}$ and to
\eqref{e:SMP2} without its first term on $\{C=0\}$.

\item[(ii)] The structure of the stochastic maximum principle in Theorem \ref{T:SMP} is
consistent with that of the HJB equation derived in \cite{ZCH} by means of the DPP. That equation consists of a first-order equation with the
Hamiltonian
$$
\sup_{u\in U}\big\{\<p,b_1(t,x,u)\>-f_1(t,x,u)\big\},
$$
which holds while the overshoot is positive and the sub-diffusion is inactive, and a second-order
equation with the Hamiltonian
$$
\sup_{u\in U}\Big\{\ka \big(\<p,b_1(t,x,u)\>-f_1(t,x,u)\big)+\<p,b_2(t,x,u)\>-f_2(t,x,u)
+\frac12\tr \big(\si (t,x,u)\si (t,x,u)^\tp P\big)\Big\},
$$
which holds while the overshoot is zero and the sub-diffusion is active; see \cite[(4.1) and (4.5)]{ZCH}. The first Hamiltonian
corresponds to condition \eqref{e:SMP1} on $\{C>0\}$. The second one, in which the first
Hamiltonian is also weighted by $\ka$, corresponds to condition \eqref{e:SMP2} on $\{C=0\}$. We
point out that the admissible controls in \cite{ZCH} are adapted to the filtration generated by
the sub-diffusion together with its overshoot process, which is larger than
$\{\sF^{a,\prime}_t\}_{t\in [0,T]}$; see Remark \ref{R:undershoot}.
\end{enumerate}
\end{remark}

\begin{remark}\label{R:info} \rm
The proofs in Sections \ref{S:4}--\ref{S:6} and in Appendix \ref{S:A} use only the following properties of the
filtration $\{\sF^{a,\prime}_t\}_{t\in [0,T]}$: it satisfies the usual conditions, the processes $X$ and
$t\mapsto L_{(t-a)^+}$ are adapted to it, and $\sF^{a,\prime}_t\subset \wt \sF^a_t$ for every
$t\in [0,T]$. Consequently, if the controller has access to more information, described by a
filtration $\{\sG_t\}_{t\in [0,T]}$ satisfying the usual conditions with
$\sF^{a,\prime}_t\subset \sG_t\subset \wt \sF^a_t$ for every $t\in [0,T]$, and the admissible controls are
the $\{\sG_t\}$-progressively measurable processes satisfying \eqref{e:admissible}, then all the
results of Sections \ref{S:4}--\ref{S:6} and of Appendix \ref{S:A} remain valid, with the same proofs, when $\sP'$ is
replaced by the $\si$-field of $\{\sG_t\}$-progressively measurable sets. In the extreme case
$\sG_t=\wt \sF^a_t$, no projection of the adjoint processes is needed; however, such controls
are anticipating, since $\wt \sF^a_0$ contains the information of
$\{L_s;s\in [0,T-a]\}$.
\end{remark}

\section{Sufficient conditions for optimality}\label{S:6}

\begin{theorem}\label{T:suff}
Suppose that either Hypothesis \ref{H:spike} or Hypothesis \ref{H:convex} holds, and that $h$
is convex. Let $\bar u\in \sU$, $\bar x:=x^{\bar u}$, and let $(p,q)$ be the solution of
\eqref{e:adj1}. Suppose that for every $u\in \sU$ with state process $x:=x^u$,
\begin{align}
&\EE \int_0^T\Big(H(t,x(t),u_t,p_t)-H(t,\bar x(t),\bar u_t,p_t)
-\<H_x(t),x(t)-\bar x(t)\>\Big)\,dt \notag \\
&\quad +\EE \int_0^T\Big(G(t,x(t),u_t,p_t,q_t)-G(t,\bar x(t),\bar u_t,p_t,q_t)
-\<G_x(t),x(t)-\bar x(t)\>\Big)\,dL_{(t-a)^+}\le 0. \label{e:suff}
\end{align}
Then $\bar u$ is an optimal control in the sense of \eqref{e:optimal}.
\end{theorem}

\begin{proof}
Let $u\in \sU$, $x:=x^u$ and $Y:=x-\bar x$. Then $Y_t=\int_0^tg_1(s)\,ds+\int_0^tg_2(s)\,dL_{(s-a)^+}+\int_0^t\psi_s\,dX_s$
with
\begin{gather*}
g_1(t):=b_1(t,x(t),u_t)-b_1(t,\bar x(t),\bar u_t), \qquad
g_2(t):=b_2(t,x(t),u_t)-b_2(t,\bar x(t),\bar u_t),\\
\psi_t:=\si (t,x(t),u_t)-\si (t,\bar x(t),\bar u_t).
\end{gather*}
Condition \eqref{e:dual1cond} holds by \eqref{e:statemoment} and \eqref{e:admissible}. By the
definition \eqref{e:H} of $H$ and $G$,
\begin{align*}
\<p_t,g_1(t)\>=&\ H(t,x(t),u_t,p_t)-H(t,\bar x(t),\bar u_t,p_t)+f_1(t,x(t),u_t)-f_1(t,\bar x(t),\bar u_t),\\
\<p_t,g_2(t)\>+\tr (q_t^\tp \psi_t)=&\ G(t,x(t),u_t,p_t,q_t)-G(t,\bar x(t),\bar u_t,p_t,q_t)
+f_2(t,x(t),u_t)-f_2(t,\bar x(t),\bar u_t).
\end{align*}
Hence it follows from
\eqref{e:dual1} and \eqref{e:suff} that
\begin{align*}
\EE \big[\<p_T,Y_T\>\big]\le &\ \EE \int_0^T\big(f_1(t,x(t),u_t)-f_1(t,\bar x(t),\bar u_t)\big)\,dt\\
&+\EE \int_0^T\big(f_2(t,x(t),u_t)-f_2(t,\bar x(t),\bar u_t)\big)\,dL_{(t-a)^+} .
\end{align*}
On the other hand, since $h$ is convex and $p_T=-h_x(\bar x(T))$,
$$
\EE \big[h(x(T))-h(\bar x(T))\big]\ge \EE \big[\<h_x(\bar x(T)),Y_T\>\big]
=-\EE \big[\<p_T,Y_T\>\big].
$$
Adding the last two inequalities yields $J(u)-J(\bar u)\ge 0$. This proves that $\bar u$ is
optimal.
\end{proof}

\begin{corollary}\label{C:suff}
Suppose that Hypothesis \ref{H:convex} holds and that $h$ is convex. Let $\bar u\in \sU$,
$\bar x:=x^{\bar u}$, and let $(p,q)$ be the solution of \eqref{e:adj1}. Suppose that
$(x,u)\mapsto H(t,x,u,p_t(\om ))$ is concave on $\RR^n\times U$ for $\mu_1$-almost every
$(t,\om )$, that $(x,u)\mapsto G(t,x,u,p_t(\om ),q_t(\om ))$ is concave on $\RR^n\times U$ for
$\mu_2$-almost every $(t,\om )$, and that the conclusions (i) and (ii) of Theorem
\ref{T:convex} hold. Then $\bar u$ is an optimal control.
\end{corollary}

\begin{proof}
Let $u\in \sU$ and $x:=x^u$. Since $U$ is convex and $H$ and $G$ are continuously
differentiable in $(x,u)$, the concavity assumptions imply that the integrand of the integral
with respect to $dt$ in \eqref{e:suff} is bounded from above by $\<H_u(t),u_t-\bar u_t\>$
$\mu_1$-almost everywhere, and the integrand of the integral with respect to $dL_{(t-a)^+}$ is bounded
from above by $\<G_u(t),u_t-\bar u_t\>$ $\mu_2$-almost everywhere. By Lemma \ref{L:Gamma}(ii),
the sum of the integrals of these two upper bounds is
$$
\int_{\{C>0\}}\<H_u(t),u_t-\bar u_t\>\,d\mu_1+\int \<\ka H_u(t)+G_u(t),u_t-\bar u_t\>\,d\mu_2 .
$$
As $u-\bar u$, $b_{1,u}(t)$, $b_{2,u}(t)$, $f_{1,u}(t)$, $f_{2,u}(t)$, $\si_u(t)$ and $\1_{\{C=0\}}$ are $\sP'$-measurable, we have by
\eqref{e:proj} and \eqref{e:convex1} that
$$
\int_{\{C>0\}}\<H_u(t),u_t-\bar u_t\>\,d\mu_1
=\int_{\{C>0\}}\big\<b_{1,u}(t)^\tp \wt p_1(t)-f_{1,u}(t),u_t-\bar u_t\big\>\,d\mu_1\le 0,
$$
and, in the same way, $\int \<\ka H_u(t)+G_u(t),u_t-\bar u_t\>\,d\mu_2\le 0$ by
\eqref{e:proj} and \eqref{e:convex2}. Hence \eqref{e:suff} holds, and the conclusion follows
from Theorem \ref{T:suff}.
\end{proof}

\begin{remark}\label{R:suff} \rm
By \eqref{e:J1b} and \eqref{e:proj}, the conclusions (i) and (ii) of Theorem \ref{T:convex}
hold if and only if $J^{(1)}(\bar u;w-\bar u)\ge 0$ for every $w\in \sU$. Note that the
concavity assumptions in Corollary \ref{C:suff} are imposed on $H(t,\cdot ,\cdot ,p_t)$ and
$G(t,\cdot ,\cdot ,p_t,q_t)$ with the adjoint processes themselves, not with their projections.
\end{remark}

\section{Examples}\label{S:7}

\subsection{A linear quadratic problem}\label{S:7.1}

In this subsection, we take $n=m=d$ and $U=\RR^n$. Let $x^\star \in \RR^n$ be a fixed vector and
denote by $I_n$ the $n\times n$ identity matrix. Consider the state equation with
$x^u(0)=x_0$ and the cost functional given by
\begin{equation}\label{e:LQ}
dx^u(t)=\big(x^u(t)+u_t\big)\,dt+dX_t \qquad \hbox{and} \qquad
J(u)=\frac12\,\EE \bigg[\int_0^T|u_t|^2\,dt+|x^u(T)-x^\star |^2\bigg].
\end{equation}
That is, $b_1(t,x,u)=x+u$, $\si (t,x,u)=I_n$, $f_1(t,x,u)=\frac12|u|^2$,
$h(x)=\frac12|x-x^\star |^2$, $b_2=0$ and $f_2=0$. Clearly, Hypothesis \ref{H:convex2} holds with $K:=\max \{\sqrt n,|x^\star |\}$. When $n=1$ and
$x^\star =1$, this is the example in \cite[Section 7]{ZC}, up to the additive constant
$-\frac12$ in the cost functional. Define
\begin{equation}\label{e:alphapsi}
\al (t):=-1-\tanh (T-t) \qquad \hbox{and} \qquad \eta (t):=\frac{x^\star}{\cosh (T-t)}
\qquad \hbox{for } t\in [0,T].
\end{equation}

\begin{prop}\label{P:LQ}
Define, for $t\in [0,T]$,
\begin{equation}\label{e:LQx}
\bar x(t):=\cosh (T-t)\bigg(\frac{x_0}{\cosh T}+\big(\tanh T-\tanh (T-t)\big)x^\star
+\int_0^t\frac{dX_s}{\cosh (T-s)}\bigg)
\end{equation}
and
\begin{equation}\label{e:LQu}
\bar u_t:=\al (t)\bar x(t)+\eta (t)=\frac{x^\star -e^{T-t}\bar x(t)}{\cosh (T-t)} .
\end{equation}
Then $\bar u\in \sU$, $\bar x=x^{\bar u}$, and $\bar u$ is an optimal control for
\eqref{e:LQ}. Moreover, the solution of the first-order adjoint equation \eqref{e:adj1} is
$p_t=\bar u_t$ and $q_t=\al (t)I_n$.
\end{prop}

\begin{proof}
Note that the functions $\al$ and $\eta$ in \eqref{e:alphapsi} satisfy
\begin{equation}\label{e:Riccati}
\al'+2\al +\al^2=0, \qquad \eta'+(1+\al )\eta =0, \qquad
\al (T)=-1 \qquad \hbox{and} \qquad \eta (T)=x^\star .
\end{equation}
Applying It\^o's formula to \eqref{e:LQx}, we get
$$
d\bar x(t)=\big(-\tanh (T-t)\bar x(t)+\eta (t)\big)\,dt+dX_t \qquad \hbox{with }
\bar x(0)=x_0.
$$
Since $\bar x(t)+\bar u_t=-\tanh (T-t)\bar x(t)+\eta (t)$, the process $\bar x$ satisfies the
state equation in \eqref{e:LQ} with $u=\bar u$. Clearly, $\bar x$ is continuous and
$\{\sF^{a,\prime}_t\}$-adapted. By \eqref{e:moment2} and Lemma \ref{L:basic}(i),
$\EE \big[e^{\la A_T}\norm{\bar x}^{2k}\big]<\infty$ for every integer $k\ge 1$ and every
$\la \ge 0$. Consequently, $\bar u$ satisfies \eqref{e:admissible}. Thus $\bar u\in \sU$ and
$\bar x=x^{\bar u}$.

For this example, $b_{1,x}=I_n$, $f_{1,x}=0$ and $\si_x=0$, and so the first-order adjoint equation
\eqref{e:adj1} reads $dp_t=-p_t\,dt+q_t\,dX_t$ with $p_T=x^\star -\bar x(T)$. By It\^o's
formula and \eqref{e:Riccati},
$$
d\bar u_t=\Big(\big(\al'+\al +\al^2\big)(t)\bar x(t)+\big(\al \eta +\eta'\big)(t)\Big)\,dt
+\al (t)\,dX_t=-\bar u_t\,dt+\al (t)\,dX_t ,
$$
and $\bar u_T=x^\star -\bar x(T)$. The pair $(\bar u,\al I_n)$ belongs to
$\sM_\be [0,T]$ for every $\be \ge 0$ by the moment bound for $\bar x$ above. Hence
$(p,q)=(\bar u,\al I_n)$ by the uniqueness in Proposition \ref{P:adjoint}(i). Since $p$ is
continuous and $\{\sF^{a,\prime}_t\}$-adapted and $q$ is deterministic, we have by Remark
\ref{R:proj} that $\wt p_1=p$ $\mu_1$-almost everywhere, and $\wt p_2=p$ and $\wt q=q$
$\mu_2$-almost everywhere.

It remains to show that $\bar u$ is optimal. Here $H(t,x,u,p)=\<p,x+u\>-\frac12|u|^2$, which
is concave in $(x,u)$, and $G(t,x,u,p,q)=\tr (q)$, which does not depend on $(x,u)$. Moreover,
$b_{1,u}(t)^\tp p_t-f_{1,u}(t)=p_t-\bar u_t=0$ and $\si_u=0$. Thus the left-hand sides of
\eqref{e:convex1} and \eqref{e:convex2} vanish outside a $\mu_1$-null set and a $\mu_2$-null
set, respectively; that is, the conclusions (i) and (ii) of Theorem \ref{T:convex} hold. Since
$h$ is convex, $\bar u$ is optimal by Corollary \ref{C:suff}.
\end{proof}

\begin{remark}\label{R:LQ} \rm
\begin{enumerate}
\item[(i)] When $n=1$ and $x^\star =1$, the feedback form \eqref{e:LQu} of the optimal control
is the one found in \cite[(7.6) and (7.8)]{ZC} for subordinators with positive drift. It is
also the optimal feedback control when the sub-diffusion $X$ is replaced by Brownian motion.
Thus the subordinator enters the optimal control $\bar u$ and its state process $\bar x$ only
through the driving process $X$ in \eqref{e:LQx}. On the time interval $[0,a]$, $X$ vanishes and
both $\bar x$ and $\bar u$ are deterministic.

\item[(ii)] Since the map $u\mapsto x^u$ is affine, the cost functional $J$ is convex, and it
is strictly convex as a function of the $\mu_1$-equivalence class of $u$. Hence every optimal
control is equal to $\bar u$ $\mu_1$-almost everywhere. As $\si$ does not depend on $u$,
changing a control on a $\mu_1$-null set affects neither the state process nor the cost in
\eqref{e:LQ}. When $\ka =0$, this applies in particular to the set $\{C=0\}$, in accordance with
Remark \ref{R:split}.
\end{enumerate}
\end{remark}

\subsection{Reaching a target wealth}\label{S:7.2}

In the linear quadratic problem above, $\si$, $b_2$ and $f_2$ do not depend on the control, so condition
\eqref{e:convex2} is trivially satisfied when $\ka =0$. We now present an example in which the control
acts only through $b_2$ and $\si$, and in which the adjoint processes are not adapted to
$\{\sF^{a,\prime}_t\}_{t\in [0,T]}$ in general.

Let $n=d=m=1$ and $U=\RR$, and let $\al_0 \in \RR$, $\si_0 >0$ and $x^\star \in \RR$ be constants. Suppose
that the interest rate is zero and that the price $\sS$ of a stock satisfies
$d\sS_t=\sS_t(\al_0 \,dL_{(t-a)^+}+\si_0 \,dX_t)$. This is a special case of the sub-diffusive
Black--Scholes model of \cite{ZCB}. If $u_t$ is the amount of money invested in the stock at time $t$,
then the wealth of the investor is the state process $x^u$ below. The investor minimizes the mean square
distance of the terminal wealth to the target $x^\star$:
\begin{equation}\label{e:target}
dx^u(t)=\al_0 \,u_t\,dL_{(t-a)^+}+\si_0 \,u_t\,dX_t \quad \hbox{with } x^u(0)=x_0, \qquad
J(u)=\frac12\,\EE \big[|x^u(T)-x^\star |^2\big].
\end{equation}
That is, $b_1=0$, $b_2(t,x,u)=\al_0 u$, $\si (t,x,u)=\si_0 u$, $f_1=f_2=0$ and $h(x)=\frac12|x-x^\star |^2$.
Hypothesis \ref{H:convex2} holds with $K:=\max \{1,|\al_0 |+\si_0 ,|x^\star |\}$. Let
$\la_0:=\al_0^2/\si_0^2$.

\begin{prop}\label{P:target}
Let $\bar x$ be the unique continuous $\{\sF^{a,\prime}_t\}$-adapted solution of
\begin{equation}\label{e:targetx}
d\bar x(t)=-\la_0 \big(\bar x(t)-x^\star \big)\,dL_{(t-a)^+}
-\frac{\al_0}{\si_0}\big(\bar x(t)-x^\star \big)\,dX_t \qquad \hbox{with } \bar x(0)=x_0 .
\end{equation}
Then
\begin{equation}\label{e:targetu}
\bar u_t:=-\frac{\al_0}{\si_0^2}\big(\bar x(t)-x^\star \big) \qquad \hbox{for } t\in [0,T]
\end{equation}
is an optimal control for \eqref{e:target}, $\bar x=x^{\bar u}$, and
\begin{equation}\label{e:targetJ}
J(\bar u)=\frac12\,(x_0-x^\star )^2\,\EE \big[e^{-\la_0 L_{T-a}}\big].
\end{equation}
The solution of the first-order adjoint equation \eqref{e:adj1} is
\begin{equation}\label{e:targetp}
p_t=-e^{-\la_0 (L_{T-a}-L_{(t-a)^+})}\big(\bar x(t)-x^\star \big) \qquad \hbox{and} \qquad
q_t=-\frac{\al_0}{\si_0}\,p_t .
\end{equation}
\end{prop}

\begin{proof}
By \eqref{e:moment2} and Lemma \ref{L:basic}(i),
$\EE \big[e^{\la A_T}\norm{\bar x}^{2k}\big]<\infty$ for every integer $k\ge 1$ and every $\la \ge 0$.
Hence $\bar u$ satisfies \eqref{e:admissible}, and so $\bar u\in \sU$. Inserting \eqref{e:targetu} into
\eqref{e:target} shows that $\bar x=x^{\bar u}$.

Here $H=0$ and $G(t,x,u,p,q)=(\al_0 p+\si_0 q)u$. Thus $H_x=0$ and $G_x=0$, and the first-order adjoint
equation \eqref{e:adj1} reads $dp_t=q_t\,dX_t$ with $p_T=-(\bar x(T)-x^\star )$. Let $(p,q)$ be defined by
\eqref{e:targetp}. By \eqref{e:targetx} and It\^o's formula, the process
$\eta_t:=e^{\la_0 L_{(t-a)^+}}\big(\bar x(t)-x^\star \big)$ satisfies
$d\eta_t=-(\al_0 /\si_0 )\eta_t\,dX_t$. Since $L_{T-a}$ is $\wt \sF^a_0$-measurable, $p_t=-e^{-\la_0 L_{T-a}}\eta_t$
is $\{\wt \sF^a_t\}$-adapted and satisfies $dp_t=-(\al_0 /\si_0 )p_t\,dX_t=q_t\,dX_t$. Moreover,
$p_T=-(\bar x(T)-x^\star )$ and $|p_t|\le |\bar x(t)-x^\star |$. By the moment bound above, $(p,q)$ belongs to
$\sM_\be [0,T]$ for every $\be \ge 0$. Hence $(p,q)$ is the solution of \eqref{e:adj1} by the uniqueness in
Proposition \ref{P:adjoint}(i).

The functions $H$ and $G$ are affine in $(x,u)$ and thus concave, and $h$ is convex. The left-hand side of
\eqref{e:convex1} vanishes. By \eqref{e:targetp}, $\al_0 p+\si_0 q=0$, and so
$\al_0 \wt p_2+\si_0 \wt q=0$ $\mu_2$-almost everywhere. Thus the left-hand side of \eqref{e:convex2}
also vanishes $\mu_2$-almost everywhere, and $\bar u$ is optimal by Corollary \ref{C:suff}.

Finally, by It\^o's formula and \eqref{e:targetx},
$$
d\big(e^{\la_0 L_{(t-a)^+}}|\bar x(t)-x^\star |^2\big)
=-\frac{2\al_0}{\si_0}\,e^{\la_0 L_{(t-a)^+}}|\bar x(t)-x^\star |^2\,dX_t .
$$
By the moment bound above, the process $e^{\la_0 L_{(t-a)^+}}|\bar x(t)-x^\star |^2$ is an
$\{\wt \sF^a_t\}$-martingale. Multiplying it by the bounded $\wt \sF^a_0$-measurable random variable
$e^{-\la_0 L_{T-a}}$ and taking expectations at the times $T$ and $0$, we obtain \eqref{e:targetJ}.
\end{proof}

\begin{remark}\label{R:target} \rm
\begin{enumerate}
\item[(i)] The optimal feedback control \eqref{e:targetu} does not depend on the subordinator, on $\ka$ or
on $T$. The subordinator enters the optimal cost \eqref{e:targetJ} only through the law of $L_{T-a}$.

\item[(ii)] The control $\bar u$ is adapted to $\{\sF^{a,\prime}_t\}_{t\in [0,T]}$, while the adjoint process $p$ in
\eqref{e:targetp} depends on the increment $L_{T-a}-L_{(t-a)^+}$ of the operational clock after time $t$.
Unless $S$ is deterministic, $\al_0 =0$ or $x_0=x^\star$, the process $p$ is not adapted to
$\{\sF^{a,\prime}_t\}_{t\in [0,T]}$. Indeed, $\sF^{a,\prime}_0$ contains only events of probability $0$ or $1$, because the
natural augmented filtration of the L\'evy process $(B,S)$ is right continuous and $L$ is continuous with
$L_0=0$. On the other hand, if $S$ is not deterministic, then $\nu \ne 0$, and $S_r$ exceeds $T-a$ with
positive probability for every $r>0$. Hence the strictly positive random variable $L_{T-a}$ takes values in
$(0,r]$ with positive probability for every $r>0$. So neither $L_{T-a}$ nor
$p_0=-e^{-\la_0 L_{T-a}}(x_0-x^\star )$ is almost surely constant. Since $\bar x$ is $\sP'$-measurable,
$$
\wt p_2=-\big(\bar x-x^\star \big)\,
\EE_{\mu_2}\big[e^{-\la_0 (L_{T-a}-L_{(\cdot -a)^+})}\,\big|\,\sP'\big] .
$$

\item[(iii)] When $\ka =0$, the drift $\al_0 u_t\,dL_{(t-a)^+}$ in \eqref{e:target} is singular with respect to
$dt$. Hence \eqref{e:target} cannot be written as a state equation \eqref{e:state0} with $b_2=0$ unless
$\al_0 =0$.
\end{enumerate}
\end{remark}

\subsection{A problem with the volatility as the control}\label{S:7.3}

We now present an example in which the control is the volatility, both conditions of Theorem \ref{T:SMP} are needed, and the
optimal control depends on the undershoot process. It is a variant of
\cite[Example 4.17]{ZCH} for a quadratic terminal cost.

Let $n=d=m=1$ and $U=[\si_1,\si_2]$ for some constants $0\le \si_1<\si_2$, and let $c>0$ be a
constant. Consider the state equation and the cost functional
\begin{equation}\label{e:vol}
dx^u(t)=u_t\,dX_t \quad \hbox{with } x^u(0)=x_0, \qquad
J(u)=\EE \bigg[\int_0^Tc\,(\si_2-u_t)\,dt+\frac12\,|x^u(T)|^2\bigg].
\end{equation}
That is, $b_1=b_2=0$, $\si (t,x,u)=u$, $f_1(t,x,u)=c\,(\si_2-u)$, $f_2=0$ and $h(x)=\frac12x^2$. The controller
can reduce the volatility below $\si_2$ at a running cost with respect to $dt$ that is proportional to the reduction. Clearly, Hypothesis \ref{H:spike} holds, and every
$\{\sF^{a,\prime}_t\}$-progressively measurable $U$-valued process is an admissible control. Define
\begin{equation}\label{e:ustar}
u^\star :=\min \big\{\max \{\ka c,\si_1\},\si_2\big\} ,
\end{equation}
which is the unique minimizer over $U$ of the function
$u\mapsto \ka c\,(\si_2-u)+\frac12u^2$. Note that $u^\star =\si_1$ when $\ka =0$.

\begin{prop}\label{P:vol}
The control
\begin{equation}\label{e:volu}
\bar u_t:=\si_2\,\1_{\{C_t>0\}}+u^\star \,\1_{\{C_t=0\}} \qquad \hbox{for } t\in [0,T]
\end{equation}
is an optimal control for \eqref{e:vol}. Moreover,
\begin{equation}\label{e:volJ}
J(\bar u)=\frac12\,x_0^2+\Big(\ka c\,(\si_2-u^\star )+\frac12(u^\star )^2\Big)\,\EE \big[L_{T-a}\big].
\end{equation}
The solutions of the adjoint equations \eqref{e:adj1} and \eqref{e:adj2} are
$(p_t,q_t)=(-\bar x(t),-\bar u_t)$ and $(P_t,Q_t)=(-1,0)$, where $\bar x:=x^{\bar u}$, and the
inequalities \eqref{e:SMP1} and \eqref{e:SMP2} hold for every $(t,\om )$ with $C_t(\om )>0$ and with
$C_t(\om )=0$, respectively.
\end{prop}

\begin{proof}
By Lemma \ref{L:Gamma}(i), $\bar u$ is $\sP'$-measurable, and so $\bar u\in \sU$. Let
$u\in \sU$. Since $u$ is bounded, $x^u$ is a square-integrable martingale and
$\EE \big[|x^u(T)|^2\big]=x_0^2+\EE \int_0^Tu_t^2\,dL_{(t-a)^+}$ by Lemma \ref{L:basic}(ii). By
\eqref{e:key},
\begin{equation}\label{e:volsplit}
J(u)=\frac12\,x_0^2+\EE \int_0^T\1_{\{C_t>0\}}\,c\,(\si_2-u_t)\,dt
+\EE \int_0^T\Big(\ka c\,(\si_2-u_t)+\frac12u_t^2\Big)\,dL_{(t-a)^+} .
\end{equation}
The integrand of the first integral is non-negative and vanishes when $u_t=\si_2$, while the
integrand of the second integral is minimized over $U$ at $u_t=u^\star$. Since
$\mu_2(\{C>0\})=0$, both lower bounds are attained by $\bar u$. Hence $\bar u$ is optimal and
\eqref{e:volJ} holds.

For this example, $H(t,x,u,p)=-c\,(\si_2-u)$ and $G(t,x,u,p,q)=qu$, and so the adjoint equations
\eqref{e:adj1} and \eqref{e:adj2} read
$$
dp_t=q_t\,dX_t \quad \hbox{with } p_T=-\bar x(T) \qquad \hbox{and} \qquad
dP_t=Q_t\,dX_t \quad \hbox{with } P_T=-1.
$$
Since $d\bar x(t)=\bar u_t\,dX_t$ and $\bar u$ is bounded, the pairs $(-\bar x,-\bar u)$ and
$(-1,0)$ are solutions in $\sM_\be [0,T]$ for every $\be \ge 0$, and so they are the solutions
given by Proposition \ref{P:adjoint}. As these processes are $\sP'$-measurable, they coincide
with their projections in \eqref{e:proj}. For $u\in U$, we have on $\{C>0\}$ that
$\De_uH(t,\wt p_1(t))=c\,(u-\si_2)\le 0$, which is \eqref{e:SMP1}, and on $\{C=0\}$ that
$$
\ka \,\De_uH(t,\wt p_2(t))+\wt q_t\,\De_u\si (t)+\frac12\wt P_t\,|\De_u\si (t)|^2
=\ka c\,(u-u^\star )-u^\star (u-u^\star )-\frac12(u-u^\star )^2 ,
$$
which is the value at $u^\star$ minus the value at $u$ of the function
$u\mapsto \ka c\,(\si_2-u)+\frac12u^2$ and hence is non-positive. This is \eqref{e:SMP2}.
\end{proof}

\begin{remark}\label{R:vol} \rm
\begin{enumerate}
\item[(i)] The optimal control \eqref{e:volu} keeps the volatility at its maximal value $\si_2$,
at no cost, while the sub-diffusion is inactive, and it reduces the volatility to $u^\star$ while
the sub-diffusion is active. It is a function of the undershoot process and is adapted to
$\{\sF^{a,\prime}_t\}_{t\in [0,T]}$. When $\ka =0$, the set $\{t\in [0,T]:C_t=0\}$ has zero Lebesgue measure, so the
reduction of the volatility to its minimal value $\si_1$ incurs no running cost, and
$J(\bar u)=\frac12x_0^2+\frac12\si_1^2\,\EE [L_{T-a}]$; compare \cite[Example 4.17]{ZCH}. If
$\ka >0$, the running cost and the volatility on $\{C=0\}$ have to be balanced, and the optimal
value is given by \eqref{e:ustar}.

\item[(ii)] In this example, condition \eqref{e:SMP1} determines the optimal control on
$\{C>0\}$ and condition \eqref{e:SMP2} determines it on $\{C=0\}$. The convexity of the control domain
plays no role. Indeed, let $U$ be any compact subset of $[0,\infty )$ with largest element
$\si_2$, and let $u^\star$ be a minimizer over $U$ of the function
$u\mapsto \ka c\,(\si_2-u)+\frac12u^2$. Then Proposition \ref{P:vol} holds with the same proof.
For a non-convex control domain, the term containing the second-order adjoint process in
\eqref{e:SMP2} cannot be dropped. As an example, let $U=\{\si_1,\si_2\}$ and suppose that
$\frac12(\si_1+\si_2)<\ka c<\si_2$. Then $u^\star =\si_2$, while the first-order expression
$\ka \,\De_uH(t,\wt p_2(t))+\wt q_t\,\De_u\si (t)=(\ka c-u^\star )(u-u^\star )$ is strictly
positive at $u=\si_1$.
\end{enumerate}
\end{remark}

\appendix
\section{Second-order expansion for convex control domains}\label{S:A}

In this appendix, we assume that Hypothesis \ref{H:convex2} holds. Let $\bar u,w\in \sU$ and
$v:=w-\bar u$. We assume in addition that
\begin{equation}\label{e:v4}
\EE \bigg[\Big(\int_0^T|v_t|^4\,dA_t\Big)^k\bigg]<\infty \qquad \hbox{for every integer }
k\ge 1,
\end{equation}
which is the case when $\bar u$ and $w$ are bounded. Let $\bar x$, $x^\va$, $x^{1,\va}$ and
$x^{(1)}$ be as in Subsection \ref{S:5.2}, and define
$x^{2,\va}:=(x^{1,\va}-x^{(1)})/\va$. For $\varphi \in \{b_1,b_2,\si^1,\dots ,\si^d,f_1,f_2\}$,
$y\in \RR^n$ and $e\in \RR^m$, define
\begin{equation}\label{e:D2}
D^2\varphi (t)[y,e]:=\frac12\varphi_{xx}(t)(y,y)+\varphi_{xu}(t)(y,e)
+\frac12\varphi_{uu}(t)(e,e),
\end{equation}
where the second-order derivatives of $\varphi$ are evaluated at
$(t,\bar x(t),\bar u_t)$. We define $D^2H(t)[y,e]$ and $D^2G(t)[y,e]$ in the same way, with the
second-order derivatives of $H$ and $G$ evaluated at $(t,\bar x(t),\bar u_t,p_t)$ and
$(t,\bar x(t),\bar u_t,p_t,q_t)$, respectively. Denote by $x^{(2)}$ the unique solution (see
Remark \ref{R:linear}) of the second-order variational equation
\begin{align}
dx^{(2)}_t=&\ \Big(b_{1,x}(t)x^{(2)}_t+D^2b_1(t)\big[x^{(1)}_t,v_t\big]\Big)\,dt
+\Big(b_{2,x}(t)x^{(2)}_t+D^2b_2(t)\big[x^{(1)}_t,v_t\big]\Big)\,dL_{(t-a)^+} \notag \\
&+\sum_{j=1}^d\Big(\si^j_x(t)x^{(2)}_t+D^2\si^j(t)\big[x^{(1)}_t,v_t\big]\Big)\,dX^j_t \label{e:x2}
\end{align}
with $x^{(2)}_0=0$.

\begin{lemma}\label{L:x2}
For every $\la \ge 0$,
\begin{equation}\label{e:x2bound}
\EE \Big[e^{\la A_T}\norm{x^{(2)}}^2\Big]<\infty \qquad \hbox{and} \qquad
\lim_{\va \to 0}\EE \Big[e^{\la A_T}\norm{x^{2,\va}-x^{(2)}}^2\Big]=0.
\end{equation}
\end{lemma}

\begin{proof}
By Hypothesis \ref{H:convex2}, the second-order derivatives of $b_1$, $b_2$ and $\si$ with respect to
$(x,u)$ are bounded by $K$ and are continuous. Thus the inhomogeneous terms in \eqref{e:x2} are
bounded by $K\big(|x^{(1)}_t|+|v_t|\big)^2$, and so the first assertion in \eqref{e:x2bound}
follows from \eqref{e:moment2}, \eqref{e:x1bound} and \eqref{e:v4}.

For the second assertion, let $b^\va_{1,x}$, $b^\va_{1,u}$, $b^\va_{2,x}$, $b^\va_{2,u}$, $\si^{j,\va}_x$ and $\si^{j,\va}_u$ be defined
by \eqref{e:average}, and let $g^\va_1$, $g^\va_2$ and $\psi^{j,\va}$ be as in the proof of Lemma
\ref{L:x1}. Then
$$
dx^{2,\va}_t=\big(b^\va_{1,x}(t)x^{2,\va}_t+\va^{-1}g^\va_1(t)\big)\,dt
+\big(b^\va_{2,x}(t)x^{2,\va}_t+\va^{-1}g^\va_2(t)\big)\,dL_{(t-a)^+}
+\sum_{j=1}^d\big(\si^{j,\va}_x(t)x^{2,\va}_t+\va^{-1}\psi^{j,\va}_t\big)\,dX^j_t
$$
with $x^{2,\va}_0=0$.
By the fundamental theorem of calculus, for every $y\in \RR^n$,
$$
\frac1\va \big(b^\va_{1,x}(t)-b_{1,x}(t)\big)y=\int_0^1\!\!\int_0^1\th \Big(b_{1,xx}(\cdot )(x^{1,\va}_t,y)
+b_{1,xu}(\cdot )(y,v_t)\Big)\,d\th'\,d\th ,
$$
where $\th ,\th'\in [0,1]$ are integration variables and the second-order derivatives of $b_1$
are evaluated at $\big(t,\bar x(t)+\th \th'\va x^{1,\va}_t,\bar u_t+\th \th'\va v_t\big)$. Analogous formulas
hold for $b^\va_{1,u}$, $b^\va_{2,x}$, $b^\va_{2,u}$, $\si^{j,\va}_x$ and $\si^{j,\va}_u$. Consequently,
\begin{equation}\label{e:gbound}
\frac1\va \big(|g^\va_1(t)|+|g^\va_2(t)|+|\psi^\va_t|\big)
\le 3K\big(|x^{1,\va}_t|+|v_t|\big)\big(|x^{(1)}_t|+|v_t|\big).
\end{equation}
Moreover, by the continuity of the second-order derivatives, along every sequence
$\{\va_i;i\ge 1\}$ decreasing to $0$ for which
$\lim_{i\to \infty}\big(\norm{x^{\va_i}-\bar x}+\norm{x^{1,\va_i}-x^{(1)}}\big)=0$
$\PP$-almost surely, we have $\PP$-almost surely that for every $t\in [0,T]$,
\begin{equation}\label{e:glimit}
\lim_{i\to \infty}\frac{1}{\va_i}\,g^{\va_i}_l(t)=D^2b_l(t)\big[x^{(1)}_t,v_t\big] \qquad \hbox{and} \qquad
\lim_{i\to \infty}\frac{1}{\va_i}\,\psi^{j,\va_i}_t=D^2\si^j(t)\big[x^{(1)}_t,v_t\big]
\end{equation}
for $l=1,2$ and $1\le j\le d$.
The process $x^{2,\va}-x^{(2)}$ satisfies \eqref{e:linear} with initial value $0$,
$\Pi_1=b^\va_{1,x}$, $\Pi_2=b^\va_{2,x}$, $\Psi^j=\si^{j,\va}_x$ and the inhomogeneous terms
$$
\big(b^\va_{1,x}(t)-b_{1,x}(t)\big)x^{(2)}_t+\frac1\va g^\va_1(t)-D^2b_1(t)\big[x^{(1)}_t,v_t\big]
\ \ \hbox{and} \ \
\big(\si^{j,\va}_x(t)-\si^j_x(t)\big)x^{(2)}_t+\frac1\va \psi^{j,\va}_t
-D^2\si^j(t)\big[x^{(1)}_t,v_t\big],
$$
and the inhomogeneous term with respect to $dL_{(t-a)^+}$ is given by the first expression with $b_2$ and
$g^\va_2$ in place of $b_1$ and $g^\va_1$.
In view of \eqref{e:moment2} with $k=1$, it suffices to show that the right-hand side of
\eqref{e:moment2} for these inhomogeneous terms converges to $0$ as $\va \to 0$. To this end,
we use $|x^{1,\va}_t|\le |x^{(1)}_t|+|x^{1,\va}_t-x^{(1)}_t|$ in \eqref{e:gbound}. The
contribution of the terms containing $|x^{1,\va}-x^{(1)}|$ converges to $0$ as $\va \to 0$ by
\eqref{e:x1bound}, \eqref{e:v4} and the Cauchy--Schwarz inequality. The remaining terms are
dominated by a random variable that does not depend on $\va$ and is integrable by
\eqref{e:x1bound}, the first assertion in \eqref{e:x2bound} and \eqref{e:v4}, and by
\eqref{e:glimit} they converge to $0$ along a suitable subsequence of any sequence decreasing
to $0$. Hence the second assertion in \eqref{e:x2bound} follows from the dominated convergence
theorem in the same way as in the proof of Lemma \ref{L:x1}.
\end{proof}

Define
\begin{align}
J^{(2)}(\bar u;v):=\EE \bigg[&\int_0^T\Big(\<f_{1,x}(t),x^{(2)}_t\>
+D^2f_1(t)\big[x^{(1)}_t,v_t\big]\Big)\,dt \notag \\
&+\int_0^T\Big(\<f_{2,x}(t),x^{(2)}_t\>+D^2f_2(t)\big[x^{(1)}_t,v_t\big]\Big)\,dL_{(t-a)^+} \notag \\
&+\<h_x(\bar x(T)),x^{(2)}_T\>+\frac12\big\<h_{xx}(\bar x(T))x^{(1)}_T,x^{(1)}_T\big\>\bigg]. \label{e:J2}
\end{align}

\begin{theorem}\label{T:second}
Suppose that Hypothesis \ref{H:convex2} holds. Let $\bar u,w\in \sU$ be such that
$v:=w-\bar u$ satisfies \eqref{e:v4}, and let $(p,q)$ and $(P,Q)$ be the solutions of
\eqref{e:adj1} and \eqref{e:adj2}, respectively. Then
\begin{equation}\label{e:second}
\lim_{\va \to 0}\frac{1}{\va^2}\Big|J(\bar u+\va v)-J(\bar u)-\va J^{(1)}(\bar u;v)
-\va^2J^{(2)}(\bar u;v)\Big|=0,
\end{equation}
where $J^{(1)}(\bar u;v)$ is given by \eqref{e:J1a} and \eqref{e:J1b}. Moreover,
\begin{align}
J^{(2)}(\bar u;v)=&-\EE \int_0^T\Big(H_{xu}(t)\big(x^{(1)}_t,v_t\big)
+\frac12H_{uu}(t)(v_t,v_t)+\big\<P_tx^{(1)}_t,b_{1,u}(t)v_t\big\>\Big)\,dt \notag \\
&-\EE \int_0^T\Big(G_{xu}(t)\big(x^{(1)}_t,v_t\big)+\frac12G_{uu}(t)(v_t,v_t)
+\big\<P_tx^{(1)}_t,b_{2,u}(t)v_t\big\>\Big)\,dL_{(t-a)^+}
\notag \\
&-\EE \int_0^T\sum_{j=1}^d\Big(\big\<P_t\si^j_x(t)x^{(1)}_t+Q^j_tx^{(1)}_t,\si^j_u(t)v_t\big\>
+\frac12\big\<P_t\si^j_u(t)v_t,\si^j_u(t)v_t\big\>\Big)\,dL_{(t-a)^+} . \label{e:J2b}
\end{align}
\end{theorem}

\begin{proof}
For $\varphi \in \{f_1,f_2,h\}$, let $D^2\varphi^\va (t)[y,e]$ be defined as in \eqref{e:D2} but with
each second-order derivative of $\varphi$ at $(t,\bar x(t),\bar u_t)$ replaced by its weighted
average
$2\int_0^1(1-\th )\,\partial^2\varphi \big(t,\bar x(t)+\th \va x^{1,\va}_t,
\bar u_t+\th \va v_t\big)\,d\th$, where $\partial^2\varphi$ stands for the corresponding
second-order derivative; for $\varphi =h$, only the derivative $h_{xx}$ at
$\bar x(T)+\th \va x^{1,\va}_T$ is involved. By Taylor's formula with integral remainder and
the identity $x^{1,\va}=x^{(1)}+\va x^{2,\va}$,
\begin{align*}
\frac{J(\bar u+\va v)-J(\bar u)-\va J^{(1)}(\bar u;v)}{\va^2}
=&\ \EE \int_0^T\Big(\<f_{1,x}(t),x^{2,\va}_t\>+D^2f^\va_1 (t)\big[x^{1,\va}_t,v_t\big]\Big)\,dt \\
&+\EE \int_0^T\Big(\<f_{2,x}(t),x^{2,\va}_t\>+D^2f^\va_2(t)\big[x^{1,\va}_t,v_t\big]\Big)\,dL_{(t-a)^+} \\
&+\EE \Big[\<h_x(\bar x(T)),x^{2,\va}_T\>+D^2h^\va (T)\big[x^{1,\va}_T,0\big]\Big].
\end{align*}
The second-order derivatives of $f_1$, $f_2$ and $h$ are bounded and continuous. Hence by
\eqref{e:x1bound}, \eqref{e:x2bound}, \eqref{e:v4} and the Cauchy--Schwarz inequality, and by
the same subsequence argument as in the proofs of Lemmas \ref{L:x1} and \ref{L:J1}, the
right-hand side converges to $J^{(2)}(\bar u;v)$ as $\va \to 0$. This proves
\eqref{e:second}.

We next show \eqref{e:J2b}. By \eqref{e:x2bound}, \eqref{e:x1bound} and \eqref{e:v4}, Lemma
\ref{L:dual1} is applicable to $Y=x^{(2)}$, and Lemma \ref{L:dual2} is applicable to
$y=x^{(1)}$ with $g_1=b_{1,u}v$, $g_2=b_{2,u}v$ and $\psi^j=\si^j_uv$. Since $p_T=-h_x(\bar x(T))$ and
$P_T=-h_{xx}(\bar x(T))$, we have by \eqref{e:dual1} and \eqref{e:dual2} that
\begin{align*}
-\EE \big[\<h_x(\bar x(T)),x^{(2)}_T\>\big]=&\ \EE \int_0^T\Big(\<f_{1,x}(t),x^{(2)}_t\>
+\big\<p_t,D^2b_1(t)\big[x^{(1)}_t,v_t\big]\big\>\Big)\,dt\\
&+\EE \int_0^T\Big(\<f_{2,x}(t),x^{(2)}_t\>+D^2f_2(t)\big[x^{(1)}_t,v_t\big]
+D^2G(t)\big[x^{(1)}_t,v_t\big]\Big)\,dL_{(t-a)^+} 
\end{align*}
and
\begin{align*}
&-\EE \big[\big\<h_{xx}(\bar x(T))x^{(1)}_T,x^{(1)}_T\big\>\big] \\
&\quad =\EE \int_0^T\Big(2\big\<P_tx^{(1)}_t,b_{1,u}(t)v_t\big\>
-\big\<H_{xx}(t)x^{(1)}_t,x^{(1)}_t\big\>\Big)\,dt \\
&\qquad +\EE \int_0^T\Big(2\big\<P_tx^{(1)}_t,b_{2,u}(t)v_t\big\>
-\big\<G_{xx}(t)x^{(1)}_t,x^{(1)}_t\big\>\Big)\,dL_{(t-a)^+} \\
&\qquad +\EE \int_0^T\sum_{j=1}^d\Big(2\big\<P_t\si^j_x(t)x^{(1)}_t+Q^j_tx^{(1)}_t,
\si^j_u(t)v_t\big\>+\big\<P_t\si^j_u(t)v_t,\si^j_u(t)v_t\big\>\Big)\,dL_{(t-a)^+} .
\end{align*}
Note that $\<p_t,D^2b_1(t)[y,e]\>-D^2f_1(t)[y,e]=D^2H(t)[y,e]$. We substitute these two identities into
\eqref{e:J2}. The terms with $H_{xx}(t)$ and $G_{xx}(t)$ cancel out, and \eqref{e:J2b} follows.
\end{proof}

\begin{theorem}\label{T:strict}
Suppose that Hypothesis \ref{H:convex2} holds. Let $\bar u,w\in \sU$ be such that
$v:=w-\bar u$ satisfies \eqref{e:v4}. If either $J^{(1)}(\bar u;v)>0$, or
$J^{(1)}(\bar u;v)=0$ and $J^{(2)}(\bar u;v)>0$, then there is some $\va_0\in (0,1]$ so that
$J(\bar u+\va v)>J(\bar u)$ for every $\va \in (0,\va_0]$.
\end{theorem}

\begin{proof}
If $J^{(1)}(\bar u;v)>0$, then
$\lim_{\va \to 0}\va^{-1}\big(J(\bar u+\va v)-J(\bar u)\big)=J^{(1)}(\bar u;v)>0$ by Lemma
\ref{L:J1}. In the other case, \eqref{e:second} yields
$\lim_{\va \to 0}\va^{-2}\big(J(\bar u+\va v)-J(\bar u)\big)=J^{(2)}(\bar u;v)>0$. The
conclusion follows in both cases.
\end{proof}

\medskip

{\bf Statement on  AI use.}  The main ideas   of this paper were developed by the authors.  
During the preparation of the manuscript,  the authors used AI tools (Claude)  to discuss and check the mathematical arguments,   
 and   polish the presentation. Both authors have reviewed the final manuscript and take full responsibility for its content.

\vskip 0.2truein

{\small
{\bf Shuaiqi Zhang}

\smallskip

School of Mathematics, China University of Mining and Technology,
Xuzhou, Jiangsu, 221116, China.

\smallskip

Email: \texttt{shuaiqiz@hotmail.com}

\bigskip

{\bf Zhen-Qing Chen}

\smallskip

Department of Mathematics, University of Washington, Seattle,
WA 98195, USA.

\smallskip

Email: \texttt{zqchen@uw.edu}

}

\end{document}